\documentclass[reqno]{amsart}
\usepackage[utf8]{inputenc}
\usepackage{mathrsfs}
\usepackage{mathtools}
\usepackage{amsmath}
\usepackage{amsthm}
\numberwithin{equation}{section}

\usepackage[left=2.5cm, right=2.5cm]{geometry}
\usepackage{subcaption}
\usepackage{multicol}
\usepackage{tikz,pgf}
\usepackage{tikz-cd}
\usepackage{float}
\usepackage[all,knot,arc,color,web]{xy}
\usepackage{graphicx}
\xyoption{curve}
\usepackage{bbold}
\usepackage{fancyhdr}
\usepackage{todonotes}
\theoremstyle{plain}
\newtheorem{theorem}{Theorem}[section]
\newtheorem{proposition}[theorem]{Proposition}
\newtheorem{corollary}[theorem]{Corollary}
\newtheorem{lemma}[theorem]{Lemma}
\newtheorem{definition}[theorem]{Definition}

\DeclareMathOperator{\sech}{sech}
\DeclareMathOperator{\arctanh}{arctanh}

\theoremstyle{definition}
\long\def\comment#1{}
\newtheorem{remark}[theorem]{Remark}

\newtheorem{assumption}[theorem]{Assumption}

\newcommand{\alessandra}[1]{\todo[size=\tiny, backgroundcolor=yellow, linecolor=yellow]{ALESSANDRA: #1}}
\title{Meanders in Rossby waves}
\author{Illya Koval, Alessandra Nardi}
\address{IST Austria}
\email{illya.koval@ist.ac.at, alessandra.nardi@ist.ac.at}
\date{}

\begin{document}

  \maketitle
\begin{abstract}
A Rossby waves Hamiltonian $H$, that depends on the parameters $(\beta,\varepsilon)$, describes the motion of a fluid in a rotating frame and models the dynamics of Earth’s atmosphere and oceans. This preprint aims to analytically find meandering invariant tori for such a Hamiltonian. We show that in a neighbourhood of a resonance $(k_1,k_2)\in\mathbb{Z}^2\setminus\{(0,0)\}$: $(a)$ if $k_1+k_2$ is odd, then there exist parameters $(\beta,\varepsilon)$ such that $H$ admits a polynomially wide meander in $\varepsilon$; $(b)$ if $k_1+k_2$ is even, then $H$ does not admit polynomially wide meanders in $\varepsilon$.
\end{abstract}

    
\section{Summary}
\subsection{Meanders in $2$ degrees of freedom}
Consider a \emph{nearly integrable} Hamiltonian system, 
\begin{equation}
    H(\varphi, I)=h(I)+\varepsilon f(\varphi, I,\varepsilon),\qquad (\varphi, I)\in\mathbb{T}^n \times \mathbb{R}^n,
\end{equation}
with a perturbative parameter $0\le\varepsilon\ll1$, and a small perturbation $\varepsilon f(\varphi, I,\varepsilon)$, that depends on the angle variables. In the present work, we will consider $H$ to be real analytic.

By KAM theory, under suitable \emph{non-degeneracy} assumptions on the integrable Hamiltonian $h(I)$, sufficiently small perturbations preserve a large set of Lagrangian invariant tori. More precisely, the tori that persist are those whose associated frequency vectors $\omega=\omega(I_0)$ satisfy a Diophantine condition. Moreover, the perturbed tori are Lagrangian graphs of the form
\[\{(\varphi,I_0+\nabla u(\varphi)):\varphi\in\mathbb{T}^n\},\]
where $u:\mathbb{T}^n\to\mathbb{R}$ is nearly constant.

\begin{figure}[H]
     \centering
     \includegraphics[width=0.5\linewidth]{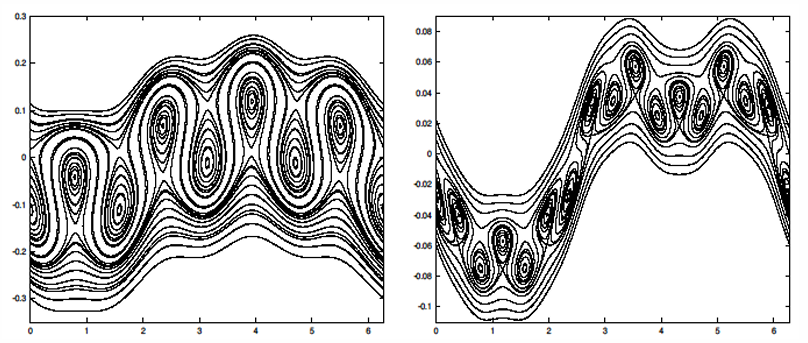}
     \caption{Example of meandering curves numerically detected by C.\ Simó in \cite{Simo}}
     \label{FigureMeanders}
 \end{figure}

When this non-degeneracy condition fails, interesting invariant tori may appear; see Figure \ref{FigureMeanders}. These invariant manifolds are called \emph{meanders} and are defined as follows (see also \cite{KKP}[Theorem A]).
\begin{definition}\label{meander} Let $H(\varphi, I)=h(I)+p(\varphi, I)$ be an analytic nearly integrable Hamiltonian in $2$ degrees of freedom, $\|p\|\le \varepsilon$. An analyitic embedded minimal invariant Lagrangian torus $\mathcal{MT}$ that is Hamiltonianly isotopic to the zero section, is a meander for $H$ if:
\begin{itemize}
    \item[$(i)$] the $I$-projection $\pi_I(\mathcal{MT})$ lies in a $O(\varepsilon^{1/3})$-neighbourhood of some $I^*$;
    \item[$(ii)$] the $\varphi$-projection $\pi_{\varphi}(\mathcal{MT})$, outside two strips of width $O(\varepsilon^{3/4})$ in $\mathbb{T}^2$, is a three-to-one cover.
    \end{itemize}
    \end{definition}
These invariant Lagrangian tori have been observed with numerical methods in many Hamiltonian systems: correction to Keplerian motion due to oblateness of planets; laser-plasma coupling; breathing billiards; relativistic dynamics of periodically driven oscillators; Rossby waves, etc, (\cite{DCNM1}, \cite{MW}, \cite{Simo}, \cite{SS00}). \\

Given a bounded open set $D\subset\mathbb{R}^2$, and $r,s>0$, we define $V_{r}D=\{I\in\mathbb{C}^2: \|I-D\|<r\}$ to be the complex $r$-neighbourhood of $D$ and $W_s\mathbb{T}^2=\{\varphi\in\mathbb{T}^2\times i\mathbb{R}^2:|\Im\varphi|<s\}$ to be a complex strip around the torus. We denote by $C^\omega_r(D)$ the set of analytic functions $h(I)$ on $V_r D$. A function $h\in C^\omega_r(D)$ is said to be \emph{isoenergetically degenerate} at a point $I^*\in D$ if
\begin{equation}
\gamma(I^*):=\nabla h(I^*)^\perp\text{Hess}h(I^*)(\nabla h(I^*)^\perp)^T=0.
\end{equation} 
\begin{definition} \label{def.gid}
    An integrable Hamiltonian $h(I)$ in two degrees of freedom is called \emph{generic isoenergetically degenerate} at $I^*$ if the following conditions hold:
    \begin{enumerate}
        \item $\gamma(I^*)=0$;
        \item $\nabla h(I^*)\ne (0,0)$;
        \item $\nabla\gamma(I^*)\cdot\nabla h(I^*)^\perp\ne0$;
        \item $\det \mathrm{Hess}\, h(I^*)<0$;
        \item $\nabla h(I^*)\cdot k=0$ for some $k\in\mathbb{Z}^2\setminus\{(0,0)\}$
    \end{enumerate}
\end{definition}
For generic isonergetically degenerate Hamiltonians, a first rigorous result on the existence of meanders was recently given by V.\ Kaloshin, I.\ Koval and Y.\ Pan in \cite{KKP}. For other rigorous results on meanders we refer to \cite{H92}, \cite{DMS00}, \cite{DL00}, \cite{GHL13}, and \cite{GHL22}.
\begin{theorem}[Kaloshin, Koval, Pan 2026]\label{kkp}
Let $h(I)\in C^\omega_{r}$ be a generic isoenergetically degenerate Hamiltonian. Then for a cusp-generic $p(\varphi,I)\in C^\omega(W_s\mathbb{T}^2\times V_r(D))$ with $\|p(\varepsilon)\| <\varepsilon$, $H=h+p$ admits a meander $\mathcal{MT}$ for small enough $\varepsilon$ at some energy $H(\varepsilon)$.
\end{theorem}
 \noindent We refer to \cite{KKP}[Theorem D] for a precise statement. While this theorem detects the existence of meanders in a general setting, the present work aims to investigate it in a specific setting that originates in fluid dynamics: \emph{Rossby waves}. This specific setting is too degenerate and fails Definition \ref{def.gid}, hence Theorem \ref{kkp} cannot be applied. In fact, we show that for $k_1+k_2$ even, Rossby waves system has no wide meanders, and so the result of Theorem \ref{kkp} fails.
\subsection{Rossby waves} 
\begin{figure}[H]
    \centering
    \includegraphics[width=0.36\linewidth]{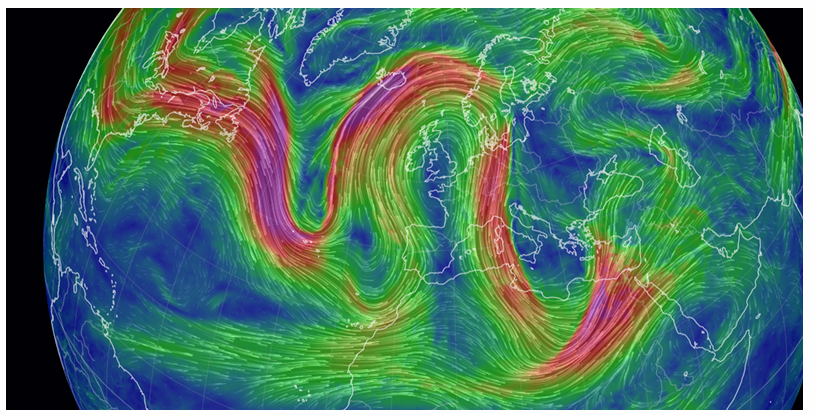}
    \caption{Wind map of April 1st 2025, by Nullschool}
    \label{Wind}
\end{figure}

\begin{figure}[h]
     \centering
     \begin{subfigure}[b]{0.33\textwidth}
    \includegraphics[width=0.7\linewidth]{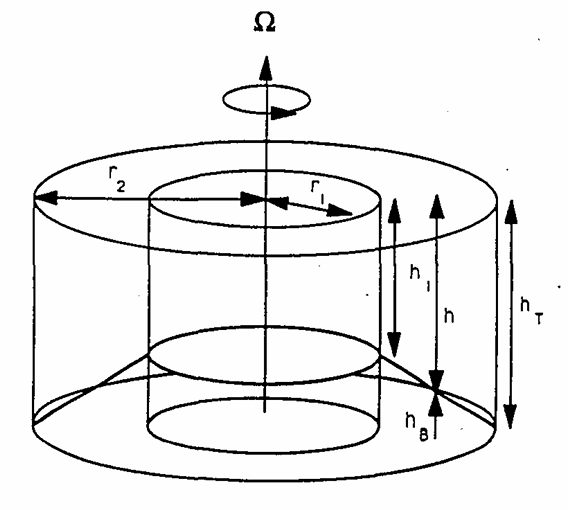}
    \caption{Rotating tank, \cite{DCNM2}.}
         \label{tank}
     \end{subfigure}
     \begin{subfigure}[b]{0.3\textwidth}
         \centering
        \includegraphics[width=0.8\textwidth]{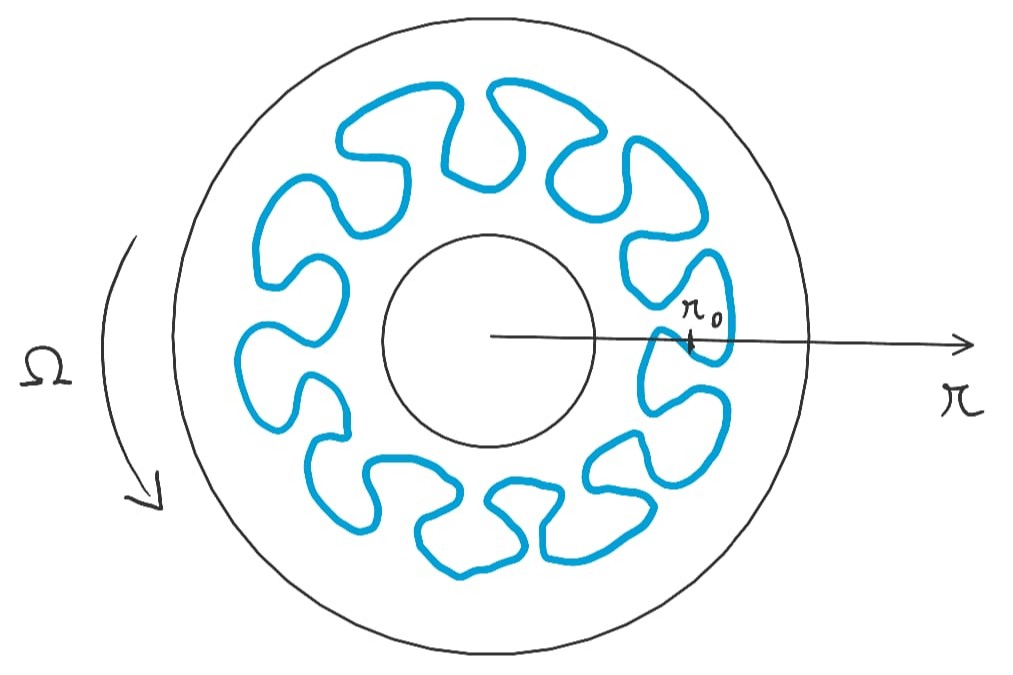}
         \caption{Expected meanders, view of the fluid in the tank from above}
         \label{expected}
     \end{subfigure}
     \end{figure}

Rossby waves are created by the motion of a fluid in a rotating frame. In particular, they appear in Earth's atmosphere and oceans, and are driven by the planet's rotation and changes in the Coriolis effect with latitude. Looking at a jet stream map, Figure \ref{Wind}, it is possible to see that, since the jet stream is strongest in the mid-latitudes, meanders seem to arise, carrying cold air to the south.\\
The physical model for the derivation of the Rossby wave Hamiltonian is described in \cite{DCNM2} as follows. Consider a fluid in a tank that has a conical bottom, and that rotates with constant angular velocity $\Omega$, see Figure \ref{tank}. 
Let $V(x,y,z,t) = (u,v,w)$ be the velocity field at any point 
$(x, y, z)$ at all times $t$. To model the system, one starts with Navier-Stokes equations for an inviscid, incompressible fluid, 
\begin{equation}
    \begin{cases}
        \frac{\partial V}{\partial t}+(V\cdot \nabla)V=-\frac{1}{\rho}\nabla P+2V\times \Omega\\
        \nabla\cdot V=0, \quad V \cdot \mathbf{n} = 0.
    \end{cases}
\end{equation}
Let $\omega$ be the scalar vorticity and $h$ be the height function. Then, as explained in \cite{DCNM2}[Section $2$], the \emph{potential vorticity} is conserved,
\[q:=\frac{2\Omega+\omega}{h}, \qquad \frac{d q}{d t}=0.\]
By introducing a stream function $\psi(r,\varphi,t)$, $r\in [r_{min},R]$, 
after a linear approximation of the bottom topography of the tank, conservation of potential vorticity implies \emph{quasigeostrophic equation}, 
\begin{equation}\label{qge}\frac{\partial}{\partial t}\nabla^2\psi+\{\psi, \nabla^2\psi-\beta r\}=0,\qquad  (0,2/3)\ni\beta\sim\Omega.\end{equation} 
An approximate solution for this PDE gives the \emph{Rossby waves Hamiltonian} of \eqref{originalsystem}. 
For a detailed explanation of how to derive $\psi$, we refer to \cite{DCNM1} and \cite{DCNM2}.
 \subsection{The result}  
\begin{figure}[H]
    \centering
    \includegraphics[width=0.28\linewidth]{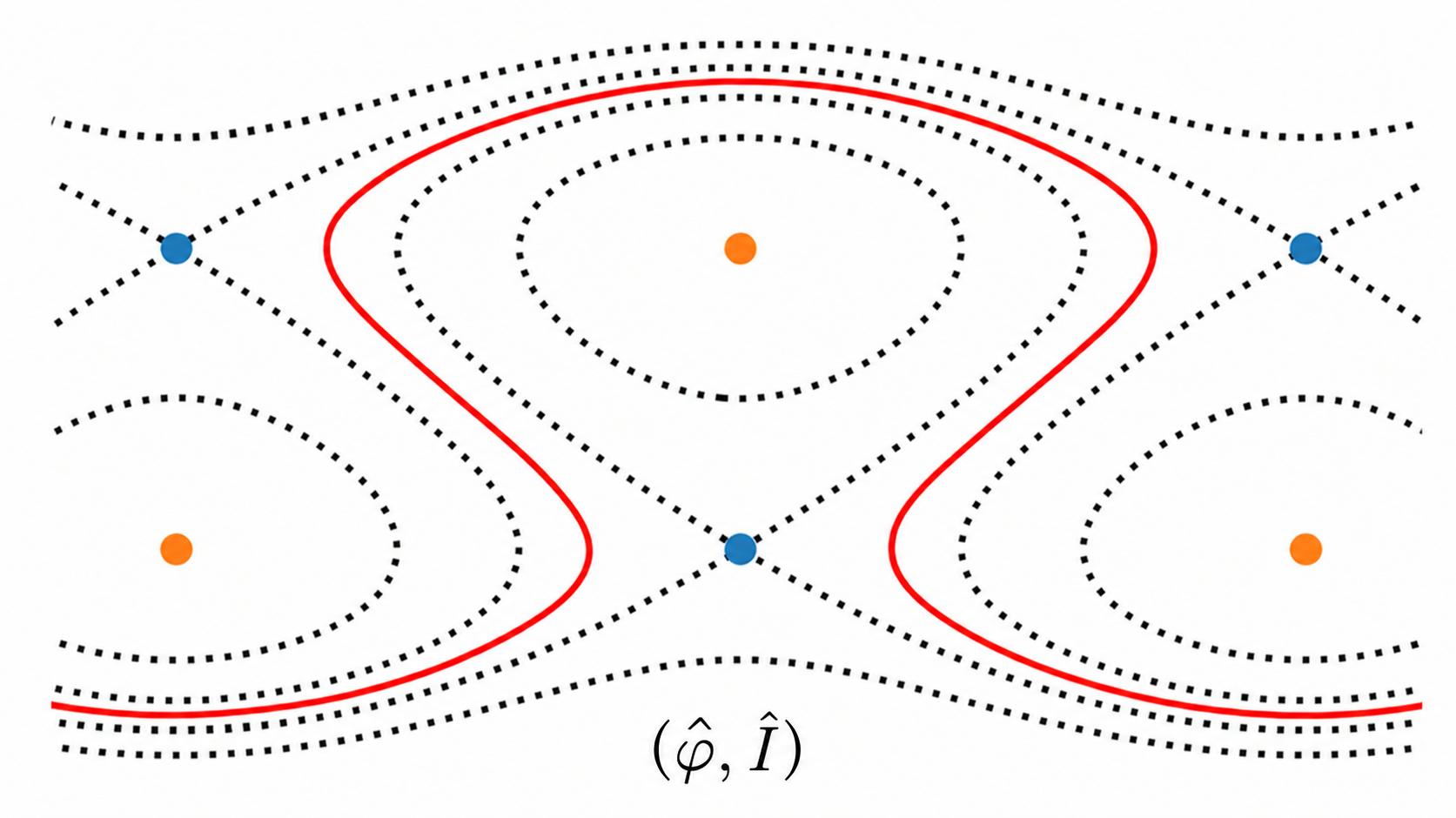}
    \caption{Example of a wide meander}
    \label{widemeander}
\end{figure}

We set $I:=(r-r_0)/L$, $I\in D\subset\mathbb{R}$ bounded. The Rossby waves Hamiltonian $\psi$ has one and a half degrees of freedom, so we introduce a second action variable $T$, so that $\psi$ can be written as a Hamiltonian in $2$ degrees of freedom. Moreover, it is nearly integrable when the perturbative parameters $\varepsilon_1$ and $\varepsilon_2$ are small. Therefore, we are in a similar setting to Theorem \ref{kkp} and it is possible to investigate the existence of meanders. However, $\psi$ originally had one and a half degrees of freedom, so the Hessian of its integrable part $h(I,T)$ will be degenerate on the whole plane, representing an obstruction to Theorem \ref{kkp}, as explained in Section \ref{S-System}. The question of the existence of meanders thus requires a more detailed study. The main results of this paper are related to the existence of \emph{$l$-wide} meanders; see Figure \ref{widemeander}.
\begin{definition}\label{Meand} Given $H(\varphi, I)=h(I)+p(\varphi, I)$ an analytic nearly integrable Hamiltonian in $2$ degrees of freedom, $\|p\|\le\varepsilon$, and $\mathcal{MT}$ a meander for $H$, we say that $\mathcal{MT}$ is an $l$-wide meander if there exists a cylinder 
    \[
        \mathcal{C}_{\varphi_0}:=\{(\varphi, I)\in\mathbb{T}^2\times\mathbb{R}^2:\|\varphi-\varphi_0\|<\varepsilon^{1/2}\}
    \]
    such that $\mathcal{C}_{\varphi_0}\cap\mathcal{M}$ consists of at least three connected components $\mathcal{M}_i$, $i=1,\dots$, such that for every $i$ the $\varphi$-projection $\pi_\varphi(\mathcal{M}_i)$ is surjective and    \begin{equation}\label{cylinder}\min_{(x,y)\in\mathcal{M}_i\times\mathcal{M}_j} \|x-y\|\ge l, \qquad \forall i\ne j.\end{equation}
\end{definition}
We are interested in the case of $l$ not exponentially small in $\varepsilon_1$ and $\varepsilon_2$. Let $H(\varphi, t,I,T)=h(I,T)+f(\varphi, t,I,T;\varepsilon_1,\varepsilon_2)$ be the Rossby waves Hamiltonian written in $2$ degrees of freedom, and $\omega:=\nabla h$. We stress that the perturbation $f$ depends not only on $\varepsilon_1,\varepsilon_2$, but also on the parameter $\beta$ in the quasigeostrophic equation \eqref{qge}. The main results of the paper can be summarized in the following Theorem.
\begin{theorem}\label{introthm}
Assume the Rossby wave Hamiltonian
\[\tilde{H}(\tilde{\varphi},\tilde{t};\tilde{I},\tilde{T})=-\tanh{(a_1\tilde{I}+a_2\tilde{T})}-c_1a_1\tilde{I}-c_2a_2\tilde{T}+\mathrm{sech}^2(a_1\tilde{I}+a_2\tilde{T})\left(\varepsilon_1\cos{\tilde{\varphi}}+\varepsilon_2\cos{\tilde{t}}\right),\]
to be close to a resonance $(k_1,k_2)$ in $(\tilde I,\tilde T)=(0,0)$, that is there exists $m\in(0,1)$ such that $\omega\cdot(k_1,k_2)= o(\max\{\varepsilon_1^m,\varepsilon_2^m\})$. Then, under some non-degeneracy assumptions, given $n\in\mathbb{N}_{>0}$, 
\begin{itemize}
    \item[$(a)$] if $k_1+k_2=2n+1$, there exist $r,s\in\mathbb{N}$, $r<k_1,s<k_2$, $\beta(\varepsilon_1, \varepsilon_2)\in(0,2/3)$, and a graph $\varepsilon_2=\tilde{p}(\varepsilon_1)$ such that, for $\varepsilon_2$ in a given neighbourhood of $\tilde{p}(\varepsilon_1)$, $\tilde H$ admits a $\varepsilon_1^{\frac{|k_1|+r}{3}}\varepsilon_2^{\frac{|k_2|+s}{3}}$-wide meander;
    \item[$(b)$] if $k_1+k_2=2n$, $\tilde H$ does not admit a $l$-wide meander, for any $l$ polynomial in $\max\{\varepsilon_1,\varepsilon_2\}$.
\end{itemize}
\end{theorem}
In other words, given a resonance $(k_1,k_2)\in\mathbb{Z}^2\setminus\{(0,0)\}$, if $k_1+k_2$ is \emph{odd}, there exists a choice of $\beta$, such that for $\varepsilon_1,\varepsilon_2$ close to a given ratio, $\tilde H$ admits a polynomially wide meander.  If $k_1+k_2$ is \emph{even}, $\tilde H$ does not admit polynomially wide meanders, for any choice of $\beta$ and of small parameters $\varepsilon_1,\varepsilon_2$. The precise statements of Theorem \ref{introthm} are given in Theorem \ref{odd} and Theorem \ref{even}, for $k_1+k_2$ odd and even, respectively.

The proof is organised as follows. In Section \ref{S-System}, we present the system and analyse its symmetries. After a symplectic coordinate change, in fact, we see that the Hamiltonian admits both a symmetry in the angle variables and an involution $J$. Section \ref{S-NormalForm} is devoted to the study of $\tilde H$ at a resonance $(k_1,k_2)\in\mathbb{Z}^2\setminus\{(0,0)\}$. The aim is to apply the Normal Form Lemma to $\tilde H$ and to study its properties. The first marker of the different behaviour of the system according to the parity of $k_1+k_2$, comes from the different forms of the involution $J$ in these two cases. Finally, in Section \ref{S-Odd} and \ref{S-Even}, we investigate the existence of meanders for $\tilde H$, for $k_1+k_2$ odd and even, respectively.

\section{The system}\label{S-System}
As discussed in \cite{DCNM1}, a good candidate approximate solution of the quasigeostrophic equation \eqref{qge} is  the Rossby waves Hamiltonian:
\begin{equation}\label{originalsystem}H(\varphi,I,t):=-\tanh{I}+\text{sech}^2{I}\sum_{i=1}^2\varepsilon_i\cos{a_i(\varphi-c_it)},\qquad (\varphi, I,t)\in\mathbb{R}^3,\end{equation}
with
\begin{equation}\label{ciai}c_i=\frac{1}{3}\left(1\pm\sqrt{1-\frac{3}{2}\beta}\right),\qquad \beta\in(0,2/3), \quad \text{and} \quad a_i^2=6c_i.\end{equation}
\begin{remark}\label{Ibound}
    From the physical model described in the previous section, $I=(r-r_0)/L$, where $r\in[r_{min}, R]$ is the radius of the tank. Therefore, $I\in D\subset\mathbb{R}$, bounded.
\end{remark}
Introducing a new action variable, $T\in\mathbb{R}$, the Hamiltonian $H$ can be written as an autonomous Hamiltonian in $2$ degrees of freedom:
\begin{equation}\label{rw}
  H(\varphi,t;I,T):=-\tanh{I}+T+\text{sech}^2{I}\sum_{i=1}^2\varepsilon_i\cos{a_i(\varphi-c_it)}.
\end{equation}
Considering $\varepsilon_1,\varepsilon_2$ as perturbative parameters, the Hamiltonian $H$ is nearly integrable:
\begin{equation}
  H(\varphi,t;I,T):=-\tanh{I}+T+\text{sech}^2{I}\sum_{i=1}^2\varepsilon_i\cos{a_i(\varphi-c_it)}=h(I,T)+\text{sech}^2{I}\sum_{i=1}^2\varepsilon_i\cos{a_i(\varphi-c_it)}.
\end{equation}
In order to investigate the existence of meanders, the first natural question is whether it is possible to apply to $H$ the result by Kaloshin, Koval, and Pan. The hypothesis of Theorem \ref{kkp}, is that integrable contribution $h$ is generic isoenergetically degenerate. Computing $\gamma(I,T)$,
\begin{equation}
    \gamma(I,T):=\det\begin{pmatrix}
        h_{II} & h_{IT} & h_I\\
         h_{IT} & h_{TT} & h_T\\
         h_I& h_T &0
    \end{pmatrix}=\det\begin{pmatrix}
        2\tanh I\sech^2I & 0 & -\sech^2I\\
        0 & 0 & 1\\
         -\sech^2I& 1 &0
    \end{pmatrix}
\end{equation}
we can easily see that $\gamma(0,T)=0$, for every $T\in\mathbb{R}$, that is $h$ is isoenergetically degenerate at $\{I=0\}$. Thus, we should focus on a neighbourhood of $\{I=0\}$. However, the Hessian of the integrable contribution $h$,
\begin{equation}
   \text{Hess}\, h(I,T)= \begin{pmatrix}
        h_{II} & h_{IT} \\
         h_{IT} & h_{TT} 
    \end{pmatrix}=\begin{pmatrix}
        2\tanh I\sech^2I & 0 \\
        0 & 0 
    \end{pmatrix}
\end{equation}
is degenerate for every $(I, T)\in\mathbb{R}^2$. Then $h$ is not generic isoenergetically degenerate, and Theorem \ref{kkp} does not apply.
\begin{remark}
    Notice that Theorem \ref{kkp} would not apply even to the Hamiltonian $\exp{H}$. In fact, for $\exp{h}$, $\gamma(0,T)=0$, but $\det\text{Hess}\, \exp{h(0,T)}=0$. 
\end{remark}
To get a clearer description of resonances, we apply the following symplectic coordinate change: 
\[(\varphi,t;I,T)\mapsto(\tilde{\varphi},\tilde{t};\tilde{I},\tilde{T}):=\begin{pmatrix}
    a_1(\varphi-c_1t)\\
    a_2(\varphi-c_2t)\\
    -\frac{c_2I+T}{a_1(c_1-c_2)}\\
    \frac{c_1I+T}{a_2(c_1-c_2)}
\end{pmatrix}, \qquad d\varphi\wedge dI+dt\wedge dT=d\tilde{\varphi}\wedge d\tilde{I}+d\tilde{t}\wedge d\tilde{T}.\]
In the new coordinates $(\tilde{\varphi},\tilde{t};\tilde{I},\tilde{T})\in\mathbb{T}^2\times\mathbb{R}^2$, the Hamiltonian $H$ is
\begin{equation}
\begin{split}
\tilde{H}(\tilde{\varphi},\tilde{t};\tilde{I},\tilde{T})&=-\tanh{(a_1\tilde{I}+a_2\tilde{T})}-c_1a_1\tilde{I}-c_2a_2\tilde{T}+\text{sech}^2(a_1\tilde{I}+a_2\tilde{T})\left(\varepsilon_1\cos{\tilde{\varphi}}+\varepsilon_2\cos{\tilde{t}}\right).
    \end{split}
\end{equation}
\begin{remark}
    Notice that, while in the coordinates $(\varphi, t;I,T)$, $H$ does not depend on the signs of $a_1,a_2$, (see \eqref{ciai}), the coordinate change depends on the signs of the coefficients $a_1,a_2$. This will be relevant in description the admissible resonances for $\tilde{H}(\tilde{\varphi},\tilde{t};\tilde{I},\tilde{T})$. 
\end{remark}
\subsection{Symmetries}\label{symm} Let us define the involution \[J:(\tilde{\varphi},\tilde{t};\tilde{I},\tilde{T})\mapsto(\pi-\tilde{\varphi},\pi-\tilde{t};-\tilde{I},-\tilde{T}).\] 
Since $\tilde{H}(\pi-\tilde{\varphi},\pi-\tilde{t};-\tilde{I},-\tilde{T})=-\tilde{H}(\tilde{\varphi},\tilde{t};\tilde{I},\tilde{T})$, the Hamiltonian $\tilde{H}$ admits the following symmetries:
\begin{enumerate}
    \item $\tilde{H}(\tilde{\varphi},\tilde{t};\tilde{I},\tilde{T})=\tilde{H}(-\tilde{\varphi},-\tilde{t};\tilde{I},\tilde{T})$;
    \item  $\tilde{H}\circ J=-\tilde{H}$.
\end{enumerate}
Given $\Phi$ the coordinate change
\[\Phi:(\tilde{\varphi},\tilde{t};\tilde{I},\tilde{T})\mapsto(\varphi,t;I,T),\]
and $c\in\mathbb{R}$, we define $L_c$ to be the $T$-variable translation \[L_c:(\varphi,t;I,T)\to (\varphi,t;I,T+c).\]
The composition of $H$ with $L_c$ gives
\[H\circ L_c(\varphi,t;I,T)=\tanh{I}+T+c+\text{sech}^2{I}\sum_{i=1}^2\varepsilon_i\cos{a_i(\varphi-c_it)}.\]
Therefore, it is clear that the flows of $H$ and of $H\circ L$, coincide. In the coordinates $(
    \tilde{\varphi},\tilde{t};\tilde{I}, \tilde{T})$ the translation map $\tilde{L}_c$ reads
\[\tilde{L}_c:=\Phi^{-1}\circ L_c\circ \Phi:(
    \tilde{\varphi},\tilde{t};\tilde{I}, \tilde{T})\mapsto\left(
    \tilde{\varphi},\tilde{t};\tilde{I}-\frac{c}{a_1(c_1-c_2)}, \tilde{T}+\frac{c}{a_2(c_1-c_2)}\right)\]
and since $a_1\tilde{I}+a_2\tilde{T}$ does not depend on the choice of $c\in\mathbb{R}$, the flow of
\[H\circ L_c\circ \Phi( \tilde{\varphi},\tilde{t};\tilde{I}, \tilde{T})=H\circ \Phi( \tilde{\varphi},\tilde{t};\tilde{I}, \tilde{T})+c\]
is not affected by the $T$-variable translation. 
This also implies that, for the detection of meanders, we can choose $T$ and focus on a neighbourhood of $(I,T)=(0,0)=(\tilde{I},\tilde{T})$.
\section{Normal form}\label{S-NormalForm} 
Consider the Rossby waves Hamiltonian $\tilde{H}$ in variables $(\tilde{\varphi},\tilde{t};\tilde{I},\tilde{T})$:
\begin{equation}
\begin{split}
    \tilde{H}(\tilde{\varphi},\tilde{t};\tilde{I},\tilde{T})&=-\tanh{(a_1\tilde{I}+a_2\tilde{T})}-c_1a_1\tilde{I}-c_2a_2\tilde{T}+\varepsilon_1\sech^2(a_1\tilde{I}+a_2\tilde{T})\left(\cos{\tilde{\varphi}}+\frac{\varepsilon_2}{\varepsilon_1}\cos{\tilde{t}}\right)\\
   &=h(\tilde{I}, \tilde{T})+\varepsilon_1 f(\tilde{\varphi}, \tilde{t};\tilde{I}, \tilde{T}).
    \end{split}
\end{equation}
In this section, we are assuming without loss of generality $|\varepsilon_1|\le |\varepsilon_2|$.
The frequency $\omega(\tilde{I},\tilde{T})=\nabla h(\tilde{I}, \tilde{T})$ is  
\[
    \omega(\tilde{I},\tilde{T})=\begin{pmatrix}
        \omega_1(\tilde{I},\tilde{T})\\
\omega_2(\tilde{I},\tilde{T})\end{pmatrix}=\begin{pmatrix}
        \frac{\partial h}{\partial\tilde{I}}\\
        \frac{\partial h}{\partial \tilde{T}}\end{pmatrix}=\begin{pmatrix}-a_1(c_1+\sech^2(a_1\tilde{I}+a_2\tilde{T}))\\
        -a_2(c_2+\sech^2(a_1\tilde{I}+a_2\tilde{T}))
    \end{pmatrix},
\]
and we set
\begin{equation}
    \omega=\begin{pmatrix}
        \omega_1\\
        \omega_2
    \end{pmatrix}:=\omega(0,0)=\begin{pmatrix}
        -a_1(c_1+1)\\
        -a_2(c_2+1)
    \end{pmatrix}.
\end{equation}
Suppose the system is close to a resonance in $(\tilde{I},\tilde{T})=(0,0)$, i.e.\ there exists $(k_1,k_2)\in\mathbb{Z}^2\setminus\{(0,0)\}$ such that 
\begin{equation}\label{res}
   \omega\cdot(k_1,k_2)=p(\varepsilon_1,\varepsilon_2), 
\end{equation}
with $\|p(\varepsilon_1,\varepsilon_2)\|<<1$. Since both $\omega_1$ and $\omega_2$ are non-zero, see \eqref{ciai}, in what follows, it is natural to assume $k_1\ne0$ and $k_2\ne0$. According to the choice of the parameter $\beta$, different resonances can appear. Recalling that
\[c_i=\frac{1}{3}\left(1\pm\sqrt{1-\frac{3}{2}\beta}\right),\qquad \beta\in(0,2/3), \quad \text{and} \quad a_i^2=6c_i,\]
\begin{itemize}
    \item[$(i)$] if $\beta\sim0$, $(c_1=2/3, c_2=0)$ and $(a_1^2=4,a_2=0)$, implying $(\omega_1\sim\pm 10/3,\omega_2\sim0)$;
     \item[$(ii)$] if $\beta\sim2/3$, $(c_1=1/3, c_2=1/3)$ and $(a_1^2=2,a_2^2=2)$, implying $(\omega_1\sim\pm 4\sqrt{2}/3, \omega_2\sim\pm 4\sqrt{2}/3)$.
\end{itemize}
The choice of the signs of $\omega_1$ and $\omega_2$, depends on those of $a_1,a_2$. In particular, for $\beta=0$, the possible resonances are $(0,\pm1)$, while for $\beta=2/3$, if $a_1a_2>0$, the possible resonances are $(1,1)$ and $(-1,-1)$; if $a_1a_2<0$, the possible resonances are $(1,-1)$ and $(-1,1)$. 
Varying the parameter $\beta$ and the signs of $a_1,a_2$, the system $\tilde{H}(\tilde{\varphi},\tilde{t};\tilde{I},\tilde{T})$, can display any resonance $(k_1,k_2)$ satisfying $0<|k_1|<|k_2|$, since $\beta\in(0,2/3)$.
\begin{remark} Notice that the symmetric choice of $c_1,c_2$, would provide also resonances with $0<|k_2|<|k_1|$. Moreover, we stress that $\beta$ determines the resonance $(k_1,k_2)$, and vice versa.  \end{remark}
\subsection{Normal form} To guarantee the analyticity of the integrable component
\[h(\tilde{I},\tilde{T})=-\tanh(a_1\tilde{I}+a_2\tilde{T})-c_1a_1\tilde{I}-c_2a_2\tilde{T},\]
since we are interested in a neighbourhood of $(\tilde{I},\tilde{T})=(0,0)$, it is sufficient to choose $r_0:=\pi/12$, and consider $B_{r_0}(0,0)\subset\mathbb{C}^2$. In fact, recalling that  $|a_i|\le2$, on $B_{r_0}(0,0)$, $|a_1\tilde{I}+a_2\tilde{T}|\le \pi/3$, which guarantees the analyticity of $\tanh(a_1\tilde{I}+a_2\tilde{T})$. \\
Notice that the Hessian $Q(\tilde{I},\tilde{T})$ of $h(\tilde{I},\tilde{T})$, satisfies
\[Q(\tilde{I},\tilde{T})=2\sech^2(a_1\tilde{I}+a_2\tilde{T})\tanh(a_1\tilde{I}+a_2\tilde{T})\begin{pmatrix}
    a_1^2 &a_1a_2\\
    a_1a_2& a_2^2
\end{pmatrix}
\]
\[\|Q\|\le8\max_{x\in B_{\pi/3}(0)}|\sech^2x\tanh x|<M<\infty, \qquad  M>8.\]
Let us now define 
\[\Lambda:=\{(mk_1,mk_2):m\in\mathbb{Z}\}\]
and set $\alpha,K>0$, such that the point $(0,0)$ is $\alpha,K$-non resonant for $h$ on $\mathbb{Z}^2\setminus\Lambda$, that is
\[|\omega\cdot k|\ge \alpha,\qquad \forall k\in\mathbb{Z}^2\setminus\Lambda,\,\text{with }|k|\le K.\]
 \begin{lemma}\label{K-nr}
     Consider $D=\{(0,0)\}$, and $\Lambda$ as above. Suppose $\nu$ and $K$ satisfy $|\nu|<|\omega_1/(2K)|$. Then there exists $\alpha>0$, such that $D$ is $\alpha,K$-non resonant for $h(\tilde{I},\tilde{T})$ on $\mathbb{Z}^2\setminus\Lambda$.
 \end{lemma}
 \begin{proof}
 Since $\omega=\omega(0,0)$ satisfies $\omega\cdot(k_1,k_2)=\nu$ with $|\nu|<<1$, given $(n_1,n_2)\in\mathbb{Z}^2\setminus\{m(k_1,k_2),m\in\mathbb{Z}\}$,
 \[\omega\cdot(n_1,n_2)=n_1\omega_1+n_2\omega_2=n_1\omega_1-\frac{n_2}{k_2}\left(k_1\omega_1+\nu\right)=\omega_1\left(n_1-\frac{n_2k_1}{k_2}\right)-\frac{n_2}{k_2}\nu,\]
 \[n_1-\frac{n_2k_1}{k_2}=\frac{N}{k_2}\ne0\qquad \implies\qquad  |\omega\cdot(n_1,n_2)|\ge\left|\frac{\omega_1}{k_2}\right|-\bigg|\frac{K}{k_2}\nu\bigg|\ge\left|\frac{\omega_1}{2k_2}\right|:=\alpha.\]
 
 \end{proof}
 Let us define $q=9$, $p=9/8$, and set $\mu$ and $\gamma\in(0,1/2)$, such that
 \begin{equation}\label{Fgamma}
(2\varepsilon_1^{|k_1|/3}\varepsilon_2^{|k_2|/3})^{1/2}\le \mu^{\gamma}\le\min\{\frac{\alpha}{pM},\sqrt{r_0}\},
 \end{equation}
and
 \begin{equation}
     r:= \mu^{2\gamma}, \qquad K:=\mu^{-\gamma}.
 \end{equation}
 Then inequalities \eqref{Fgamma} guarantee that
 \begin{equation}    2\varepsilon_1^{|k_1|/3}\varepsilon_2^{|k_2|/3}\le r\le\min\{\frac{\alpha}{pMK},r_0\}.
 \end{equation}
 Let us now fix $s=1$, and assume $\mu^\gamma\le1/6$. We can then define the domain $V_{r,s}:=B_r(0,0)\times W_{s}\mathbb{T}^2\subset\mathbb{C}^4$, equipped with the norm
\[\|u\|_{r,s}:=\sup_{(\tilde{I},\tilde{T})\in B_r(0,0)}\sum_{k\in\mathbb{Z}^2}|u_k(\tilde{I},\tilde{T})|e^{|k|s}.\]
We finally require the perturbation $\varepsilon_1f$ to satisfy
\begin{equation}\label{sizef}\|\varepsilon_1 f\|_{r,s}=\sup_{(\tilde{I},\tilde{T})\in B_{r}(0,0)}\left[\sech^2(a_1\tilde{I}+a_2\tilde{T})e(|\varepsilon_1|+|\varepsilon_2|)\right]\le 2e(|\varepsilon_1|+|\varepsilon_2|)\le \frac{1}{2^7 q}\frac{\alpha r}{K},\end{equation}
recalling that for $r\le \pi/12$, $\sech^2(a_1\tilde{I}+a_2\tilde{T})\le 2$. Inequality \eqref{sizef}, leads to the bounds  \[|\varepsilon_1|,|\varepsilon_2|\le \eta,\] where \[\mu<\eta=\frac{\alpha r}{2^9 qeK}.\]
 \begin{lemma}\label{nf}
     Under the previous assumptions on the involved parameters, Normal Form Lemma in \cite{Poschel} applies. That is, there exists a symplectic transformation $\Psi:V_{r/2,s/6}\to V_{r,s}$ such that
     \begin{equation}
         \tilde{H}\circ \Psi=h+Z+g_{res}+R
     \end{equation}
     with
     \begin{equation}\label{bound1}
         \|Z+g_{res}\|_{r/2,s/6}\le(16e)^2c\eta^2, \qquad \|R\|_{r/2,s/6}\le 4\eta e^{-Ks/6+1}.
     \end{equation}
 \end{lemma}
\begin{corollary}
     For $|\varepsilon_1|,|\varepsilon_2|<\eta$, and $(\tilde{\varphi},\tilde{t};\tilde{I},\tilde{T})\in V_{r/2,s/6}$, 
     \begin{equation}
Z(\varepsilon_1,\varepsilon_2;\tilde{I},\tilde{T})\qquad and \qquad g_{res}(\varepsilon_1,\varepsilon_2;\tilde{\varphi},\tilde{t};\tilde{I},\tilde{T})
     \end{equation}
     are analytic functions bounded by \begin{equation}\label{cor}
         \sup_{B_{\eta}(0,0)\times V_{r/2,s/6}}[|Z|+|g_{res}|]\le(16e)^2c\eta^2.
     \end{equation}
 \end{corollary}
 \begin{remark}\label{split}
     The resonant part $g_{res}$ can be split as follows: 
     \[g_{res}(\tilde{\varphi},\tilde{t};\tilde{I},\tilde{T})=g_{k_1,k_2}(\tilde{I},\tilde{T})\cos{(k_1\tilde{\varphi}+k_2\tilde{t})}+g_{ho}(\tilde{\varphi},\tilde{t};\tilde{I},\tilde{T}),\]
     where $g_{k_1,k_2}$ is the $(k_1,k_2)$ Fourier coefficient of $g_{res}$.
 \end{remark}
 \subsection{Bounds and Fourier grading}
To get estimates on the norms of $Z$ and $g_{res}$ respectively, it is necessary to better understand the symplectic transformation $\Psi$ defined in the proof of Normal Form Lemma by P\"oschel, see \cite{Poschel}. For any $(\tilde{\varphi},\tilde {t};\tilde{I},\tilde{T})\in V_{r/2,s/6}$, consider the expansions
\begin{equation}\label{expgres}
    g_{res}(\varepsilon_1,\varepsilon_2)=\sum_{j_1}^{\infty}\sum_{j_2}^{\infty}\partial_{\varepsilon_1}^{j_1}\partial_{\varepsilon_2}^{j_2}g_{res}(0,0)\frac{\varepsilon_1^{j_1}\varepsilon_2^{j_2}}{j_1!j_2!}\end{equation}
\begin{equation}\label{expz0}
Z(\varepsilon_1,\varepsilon_2)=\sum_{j_1}^{\infty}\sum_{j_2}^{\infty}\partial_{\varepsilon_1}^{j_1}\partial_{\varepsilon_2}^{j_2}Z(0,0)\frac{\varepsilon_1^{j_1}\varepsilon_2^{j_2}}{j_1!j_2!}.    
\end{equation}
Fixing $\delta=(\delta_\varphi,\delta_t;\delta_I,\delta_T)\in V_{r/2,s/6}$, Cauchy estimates on the norm of the derivatives give 
\begin{equation}
    \biggl|\frac{\partial^{j_1}\partial^{j_2} g_{res}(\delta)}{\partial\varepsilon_1^{j_1}\partial\varepsilon_2^{j_2}}(0,0)\biggr|\le \frac{j_1!j_2!}{\eta^{j_1+j_2}}\|g_{res}(\delta)\|_{\eta},
\end{equation}
where $\|g_{res}(\delta)\|_{\eta}$ is bounded as in \eqref{cor}, and similarly for $Z$.To obtain a more precise bound on $g_{res}$, we premise the next technical lemma.
\begin{lemma}
    Consider $\tilde{H}_m=h+g_m+f_m$ at some step $0<m\le N$, as in \cite[Appendix $A$]{Poschel}, where $g_m$ contains only resonant terms and $f_m$ is a general term. Then the Fourier coefficients of $g_m$ and $f_m$ satisfy respectively
\begin{equation}\frac{\partial^{l_1}\partial^{l_2}}{\partial \varepsilon_1^{l_1}\partial\varepsilon_2^{l_2}}\hat{g}_{m,j_1,j_2}(0,0)=0, \qquad  \forall (l_1,l_2):\, l_1<|j_1| \text{ or }l_2<|j_2|,\end{equation}
and 
\begin{equation}\frac{\partial^{l_1}\partial^{l_2}}{\partial \varepsilon_1^{l_1}\partial\varepsilon_2^{l_2}}\hat{f}_{m,j_1,j_2}(0,0)=0\qquad\forall (l_1,l_2):\, l_1<|j_1|\text{ or }l_2<|j_2|,\text{ or }l_1+l_2<m+1.\end{equation}
\end{lemma}
\begin{proof} We prove the lemma by induction in $m$.

\textit{Step 1.} In the very first step, 
$\tilde{H}=h+g_0+f_0$, where $g_0=0$ and $f_0=\varepsilon_1f$.
The first transformation, $\Phi_1=X^1_{\varepsilon_1\chi_1}$, is constructed by means of a function $\chi_1$ such that
\[\{h,\varepsilon_1\chi_1\}=-\varepsilon_1f.\]
In particular, since $\varepsilon_1f$ just involves Fourier modes $(\pm1,0)$ and $(0,\pm1)$, with coefficients of order $O(\varepsilon_1)$ and $O(\varepsilon_2)$ respectively, $\varepsilon_1\chi_1$ has also the same structure. Considering $\Phi_1$ in a suitable domain of analyticity, we get
\begin{align}
\tilde{H}_1:=\tilde{H}\circ\Phi_1&=h(\tilde{I},\tilde{T})+\frac{\varepsilon_1^2}{2}\{f,\chi_1\}+\frac{\varepsilon_1^3}{3}\{\{f,\chi_1\},\chi_1\}+\frac{\varepsilon_1^4}{8}\{\{\{f,\chi_1\},\chi_1\},\chi_1\}+\dots\\&=h+Z_0^{(1)}+g_1+f_1,
\end{align}
where $Z^{(1)}$ is the integrable contribution of the Poisson brackets. It is remarkable to notice that, since the Fourier modes involved in $f$ and $\chi_1$ are only $(\pm1,0)$ and $(0,\pm 1)$, each Fourier mode $(j_1,j_2)$ in the composition $\tilde{H}\circ\Phi_1$, comes from at least $|j_1|+|j_2|$ Poisson brackets. Moreover, its order will be  $O(\varepsilon_1^{|j_1|}\varepsilon_2^{|j_2|})$. In particular $g_1$ comes from at least $|k_1|+|k_2|$ Poisson brackets and for every $(l_1,l_2)$ with $l_1<|k_1|$ or $l_2<|k_2|$,
\[\frac{\partial^{l_1}\partial^{l_2}}{\partial \varepsilon_1^{l_1}\partial\varepsilon_2^{l_2}}g_1(0,0)=0.\]
\indent \textit{Inductive step.} After the $m$-th step, given $\tilde{H}=h+Z_0^{(m)}+g_m+f_m$, suppose that 
\begin{equation}\label{gm}\frac{\partial^{l_1}\partial^{l_2}}{\partial \varepsilon_1^{l_1}\partial\varepsilon_2^{l_2}}\hat{g}_{m,j_1,j_2}(0,0)=0\qquad \forall(l_1,l_2):l_1<|j_1|\text{ or } l_2<|j_2|,\end{equation}
and 
\begin{equation}\label{fm}\frac{\partial^{l_1}\partial^{l_2}}{\partial \varepsilon_1^{l_1}\partial\varepsilon_2^{l_2}}\hat{f}_{m,j_1,j_2}(0,0)=0\qquad \forall (l_1,l_2): l_1<|j_1|\text{ or }l_2<|j_2|,\,\text{ or }l_1+l_2<m+1.\end{equation}
Let us now define $\chi_{m+1}$ such that 
\[\{h,\chi_{m+1}\}=-(T_K f_m-P_\Lambda T_K f_m)\]
where $K$ is given in Lemma \ref{nf}, and  $T_K$ and $P_\Lambda$ are the projections of the Fourier series onto their partial sums containing only terms $k\in\mathbb{Z}^2$ with $|k|<K$, and with $k\in\Lambda$ respectively. As for $T_K f_m-P_\Lambda T_K f_m$, each Fourier mode $(j_1,j_2)$ involved in $\chi_{m+1}$ satisfies
\begin{equation}\label{chi2}
\frac{\partial^{l_1}\partial^{l_2}}{\partial \varepsilon_1^{l_1}\partial\varepsilon_2^{l_2}}\hat{\chi}_{m+1,j_1,j_2}(0,0)=0\end{equation}
for every $(l_1,l_2)$ such that $l_1<|j_1|$ or $l_2<|j_2|$, or $l_1+l_2<m+1$. Defining $\Phi_{m+1}:=X^1_{\chi_{m+1}}$, we get
\[\tilde{H}_{m+1}:=\tilde{H}_m\circ\Phi_{m+1}=h+Z_0^{(m+1)}+g_{m+1}+f_{m+1}.\]
Since $g_{m+1}=g_m+P_{\Lambda}T_K f_m$, it satisfies equalities \eqref{gm}. The terms of $f_m$ having the smallest possible powers of $\varepsilon_1,\varepsilon_2$, come from Poisson brackets of $\chi_{m+1}$ with $P_\Lambda T_K f_m$ and $g_m$ respectively. In particular $f_{m+1}$ satisfies \eqref{fm} for $l_1<|j_1|$ or $l_2<|j_2|$, or $l_1+l_2<m+2$.

\end{proof}
\begin{corollary}\label{lemmagres}
    For every $(j_1,j_2)$ with $j_1<|k_1|$ or $j_2<|k_2|$, and for every $\delta\in V_{r/2,s/6}$,
    \[\frac{\partial^{j_1}\partial^{j_2} g_{res}(\delta)}{\partial\varepsilon_1^{j_1}\partial\varepsilon_2^{j_2}}(0,0)=0.\]
\end{corollary}
Analogously, we can conclude the following estimate for the size of the integrable component $Z$.
\begin{corollary}
    For every $\delta\in V_{r/2}$ the function $Z$ satisfies
    \[\partial_{\varepsilon_i}Z(\delta)(0,0)=0,\qquad and \qquad \partial^2_{\varepsilon_1\varepsilon_2}Z(\delta)(0,0)=0,\quad i=1,2.\]
\end{corollary} 
\begin{proof}
    As in the proof of Lemma \ref{lemmagres}, consider $\Phi_1=X^1_{\varepsilon_1\chi_1}$ in a suitable domain of analyticity. Then
\begin{align*}
\tilde{H}\circ\Phi_1&=h(\tilde{I},\tilde{T})+\frac{\varepsilon_1^2}{2}\{f,\chi_1\}+\frac{\varepsilon_1^3}{3}\{\{f,\chi_1\},\chi_1\}+\frac{\varepsilon_1^4}{8}\{\{\{f,\chi_1\},\chi_1\},\chi_1\}+\dots \\&=h+Z_0^{(1)}+(resonant)_1+(non\,\,resonant)_1+R_1.
\end{align*}
The function $Z^{(1)}$ collects the $(0,0)$ Fourier modes coming from the Poisson brackets. The first contribution of $(0,0)$ Fourier mode, can come from the first Poisson bracket,
\[\frac{\varepsilon_1^2}{2}\{f,\chi_1\}\]
combining $(\pm1,0)$ modes for both $f$ and $\chi_1$, or $(0,\pm 1)$ modes for both $f$ and $\chi_1$. In particular,  
\[Z^{(1)}=O(\varepsilon_1^2+\varepsilon_2^2)\]
since every other contribution comes from successive Poisson brackets, and consequently $\varepsilon_1,\varepsilon_2$ present higher power. On the second step, the leading term of the new integrable contribution $Z^{(2)}$, is the same of those of $Z^{(1)}$. In fact, because every other integrable term, have order $\varepsilon_1^{n_1}\varepsilon_2^{n_2}$ with $n_1+n_2\ge4$. \\
The statement follows from the analogous argument for the following steps.
\end{proof}
Finally, we can conclude that for $|\varepsilon_1|,|\varepsilon_2|\le \mu$, the following estimates hold:
\begin{enumerate}
    \item $\|Z\|_{r/2}=O(\varepsilon_1^2+\varepsilon_2^2)$;
    \item $\|g_{res}\|_{r/2,s/6}=O(\varepsilon_1^{|k_1|}\varepsilon_2^{|k_2|})$;
    \item $\|R\|_{r/2,s/6}\le 4\eta e\exp{\left(-\frac{\mu^{-\gamma}}{6}\right)}.$
\end{enumerate}
\subsection{Symmetries consequences} As displayed in Section \ref{symm}, the Hamiltonian $\tilde{H}$ admits two symmetries: 
\begin{enumerate}
    \item $\tilde{H}(\tilde{\varphi},\tilde{t};\tilde{I},\tilde{T})=\tilde{H}(-\tilde{\varphi},-\tilde{t};\tilde{I},\tilde{T})$;
    \item  $\tilde{H}\circ J=-\tilde{H}$.
\end{enumerate}
Since we are interested in studying the Hamiltonian given by the normal form coordinate change $\tilde{H}\circ\Psi$, we now investigate its properties. 
\begin{lemma}
    The normal form coordinate change $\tilde{H}\circ\Psi=h+Z_0+g_{res}+R$ preserves the symmetries of $\tilde{H}$.
\end{lemma}
\begin{proof}
    As in the proof of Lemma \ref{lemmagres}, let us recall that 
    \[\Psi=\Phi_1\circ\dots\circ\Phi_N\]
   where \begin{equation}\label{chij}\Phi_j=X^1_{\chi_j},\qquad \chi_j=\sum_{k\in\mathbb{Z}^2}(ik\cdot\omega(\tilde{I},\tilde{T}))^{-1}(non\,\,resonant)_{j-1,k}(\tilde{I},\tilde{T}),\quad\forall j=1,\dots N\end{equation}
    with $\omega=\nabla h$, $(non\,\,resonant)_0=\varepsilon_1f$, and  $N\ge[\log_2(|k_1|+|k_2|)]$.\\
    Notice that $\varepsilon_1f$ satisfies:
    \begin{enumerate}
    \item $f(\tilde{\varphi},\tilde{t};\tilde{I},\tilde{T})=f(-\tilde{\varphi},-\tilde{t};\tilde{I},\tilde{T})$;
    \item $\varepsilon_1f\circ J=-\varepsilon_1f$.
    \end{enumerate} 
    We now separately analyse the behaviuor of each of the two symmetries of $H$, after the normal form coordinate change $H\circ\Psi$.
    \begin{enumerate}
        \item Let us start by the parity in the angle variables, and first focus on $\chi_1$. Notice that since $\chi_1$ is obtained as in \eqref{chij}, by the non resonant term $f$ involving only cosines, $\chi_1$ involves only sines. Therefore the Poisson brackets $\{f,\chi_1\}$ give only cosine terms. The same argument holds for all the successive Poisson brackets. As a consequence, each $\chi_j$ involves only sines terms, and in particular
        \[[\tilde{H}\circ\Psi](\tilde{\varphi},\tilde{t};\tilde{I},\tilde{T})=[\tilde{H}\circ\Psi](-\tilde{\varphi},-\tilde{t};\tilde{I},\tilde{T})\]
    \item For the involution $J$, as in the previous case, by definition of $\chi_1$ we can see that 
    \[\chi_1\circ J=\chi_1,\]
    and therefore,
    \[\{f\circ J, \chi_1\circ J\}=\{f,\chi_1\}\circ J=-\{f,\chi_1\}\implies [\tilde{H}\circ\Phi_1]\circ J=-\tilde{H}\circ\Phi_1.\]
    Since the analog holds for each transformation $\Phi_j$, 
    we can conclude that
    \[[\tilde{H}\circ\Psi]\circ J=-\tilde{H}\circ\Psi.\]
    \end{enumerate}
\end{proof}
\subsection{Invariance under $\tilde{L}_c$}
We now aim to prove that after the normal form coordinate change,
\begin{equation*}
         \tilde{H}\circ \Psi=h+Z+g_{res}+R,
     \end{equation*}
the translation $\tilde{L}_c$, does not affect the flow. In particular, we show the following lemma.
\begin{lemma}
    Given $\Phi_j$, $\Psi=\Phi_1\circ\dots\circ\Phi_N$, $j=1, \dots N$, for every $c\in\mathbb{R}$ and for every $j\in\{1,\dots,N\}$,
\[\Phi_j\circ \tilde{L}_c=\tilde{L}_c\circ \Phi_j.\]
Moreover, 
\begin{equation}\label{+c}
         \tilde{H}\circ \Psi\circ \tilde{L}_c=h+ c+Z+g_{res}+R.
     \end{equation}
\end{lemma}
\begin{proof} We prove the lemma by induction on $j$.\\

\textit{Base step:} Given $\Phi_1:=X^1_{\chi_1}$, the translation $\tilde{L}_c$ con be written as $\tilde{L}_c=X^1_{l_c}$ where 
\[l_c(\tilde{\varphi},\tilde{t};\tilde{I},\tilde{T}):=\frac{c}{a_1(c_1-c_2)}\tilde{\varphi}-\frac{c}{a_2(c_1-c_2)}\tilde{t}.\]
Notice that $l_c$ and $\chi_1$ commute, that is $\{l_c,\chi_1\}=0$. In fact, 
\begin{align}
    \{\chi_1,l_c\}=\partial_{\tilde{I}}\chi_1\partial_{\tilde{\varphi}}l_c+\partial_{\tilde{T}}\chi_1\partial_{\tilde{t}}l_c=\frac{c}{a_1a_2(c_1-c_2)}[a_2\partial_{\tilde{I}}\chi_1-a_1\partial_{\tilde{T}}\chi_1]=0
\end{align}
since $\chi_1=\chi_1(a_1\tilde{I}+a_2\tilde{T}, \tilde{\varphi},\tilde{t})$. In particular, $\Phi_1\circ \tilde{L}_c=\tilde{L}_c\circ \Phi_1$ and since $\tilde{H}\circ\tilde{L}_c=\tilde{H}+c$, 
\[\tilde{H}\circ\Phi_1\circ\tilde{L}_c=\tilde{H}\circ \tilde{L}_c\circ\Phi_1=\tilde{H}\circ\Phi_1+c.\]
\textit{Inductive step:} Denoting $\tilde{H}_j:=\tilde{H}\circ\Phi_1\circ\dots\circ\Phi_{j-1}$, we assume that
\[\tilde{H}_{j}\circ \tilde{L}_c=\tilde{H}_{j}+c,\qquad and \qquad \Phi_{j-1}\circ\tilde{L}_c=\tilde{L}_c\circ\Phi_{j-1}.\]
Notice that \[\Phi_j=X^1_{\chi_j},\qquad \chi_j=\sum_{k\in\mathbb{Z}^2}(ik\cdot\omega(\tilde{I},\tilde{T}))^{-1}(\tilde{H}_{j, nr})_{k}(\tilde{I},\tilde{T}),\quad\forall j=1,\dots N\]
where $H_{j, nr}$ is the non-resonant contribution of $\tilde{H}_j$. To prove $\Phi_{j}\circ\tilde{L}_c=\tilde{L}_c\circ\Phi_{j}$, it is sufficient to show that both $\omega$ and $\tilde{H}_{j, nr}$ are independent from $c$. In fact
\[\partial_{c}(\omega\circ\tilde{L}_c)=\nabla(\partial_c(h+c))=0,\qquad  and \qquad \partial_c (\tilde{H}_{j, nr}\circ\tilde{L}_c)=\partial_c \tilde{H}_{j,nr}=0.\]
Then $\partial_c(\chi_j\circ \tilde{L}_c)=0$ implies $\{\chi_j, l_c\}=0$, and therefore
\[\Phi_{j}\circ\tilde{L}_c=\tilde{L}_c\circ\Phi_{j}.\]
Moreover,
\[\tilde{H}_{j+1}\circ\tilde{L}_c=\tilde{H}_j\circ\Phi_j\circ\tilde{L}_c=\tilde{H}_j\circ\tilde{L}_c\circ\Phi_j=(\tilde{H}_j+c)\circ\Phi_j=\tilde{H}_{j+1}+c.\]
By induction, \eqref{+c} holds.
\end{proof}
\subsection{Slow-fast action-angles}\label{sfaa}
The close proximity to the resonance $(k_1,k_2)$, allows us to introduce the symplectic coordinate change
\[\hat\Phi:(\hat{\varphi},\hat{t};\hat{I},\hat{T})\to(\tilde{\varphi},\tilde{t};\tilde{I},\tilde{T})\]
\[\begin{pmatrix}
\hat{\varphi}\\ \hat{t}    
\end{pmatrix}=\begin{pmatrix}
k_1& k_2\\ l_1 &l_2    
\end{pmatrix}\begin{pmatrix}
\tilde{\varphi}\\ \tilde{t}    
\end{pmatrix}, \qquad \begin{pmatrix}
\hat{I}\\ \hat{T}    
\end{pmatrix}=\begin{pmatrix}
l_2& -l_1\\ -k_2 &k_1    
\end{pmatrix}\begin{pmatrix}
\tilde{I}\\ \tilde{T}    
\end{pmatrix}
\]
with $k_1l_2-k_2l_1=1$,
where $\hat{\varphi}$ is the slow angle, $\hat{t}$ is the fast angle, and $\hat{I}$, $\hat{T}$ are the corresponding action variables. Since the coordinate change is symplectic,
\[\dot{\hat{\varphi}}=k_1\dot{\tilde{\varphi}}+k_2\dot{\tilde{t}}=\left[k_1\frac{\partial}{\partial\tilde{I}}+k_2\frac{\partial}{\partial\tilde{T}}\right]h=\frac{\partial h}{\partial \hat{I}}.\]
In particular, the partial derivative in $\hat{I}$, is 
\begin{equation}\label{derivative}
\partial_{\hat{I}}=k_1\partial_{\tilde{I}}+k_2\partial_{\tilde{T}}.
\end{equation}
Applying the coordinate change to the normal form Hamiltonian, we define
\[\mathcal{ H}:=[\tilde{H}\circ\Psi]\circ\hat\Phi.\]
It is remarkable that in this coordinates set, the involution $J$ acts differently according to the value of the sum $k_1+k_2$. In fact, \begin{enumerate}
    \item if $k_1+k_2=2n$, $n\in\mathbb{Z}$, $J(\hat{\varphi},\hat{t};\hat{I},\hat{T})=(-\hat{\varphi},\pi-\hat{t};-\hat{I},-\hat{T})$;
    \item if $k_1+k_2=2n+1$, $n\in\mathbb{Z}$, $J(\hat{\varphi},\hat{t};\hat{I},\hat{T})=(\pi-\hat{\varphi},-\hat{t};-\hat{I},-\hat{T})$.
\end{enumerate}
In what follows, we will discuss the existence of meanders in the two cases separately, and we will see how the different symmetries will lead to diverse outcomes. From now on, we denote a resonance $(k_1,k_2)$ as: \begin{enumerate}
    \item an \emph{even resonance} if $k_1+k_2=2n$, $n\in\mathbb{Z}$;
    \item an \emph{odd resonance} if $k_1+k_2=2n+1$, $n\in\mathbb{Z}$.
\end{enumerate}
The invariance of the flow of $\tilde{H}\circ\Psi$ under the translation $\tilde{L}_c$ in the coordinates $(\hat\varphi,\hat t; \hat I,\hat T)$ acts as follows. Defining
\[\hat L_c:=\hat \Phi^{-1}\circ \tilde{L}_c\circ\hat \Phi,\]
and recalling that 
\[\begin{pmatrix}
\tilde{\varphi}\\ \tilde{t}    
\end{pmatrix}=\begin{pmatrix}
l_2& -k_2\\ -l_1 & k_1    
\end{pmatrix}\begin{pmatrix}
\hat{\varphi}\\ \hat{t}    
\end{pmatrix}, \qquad \begin{pmatrix}
\tilde{I}\\ \tilde{T}    
\end{pmatrix}=\begin{pmatrix}
k_1& l_1\\ k_2 & l_2    
\end{pmatrix}\begin{pmatrix}
\hat{I}\\ \hat{T}    
\end{pmatrix},
\]
\[\tilde{L}_c:(
    \tilde{\varphi},\tilde{t};\tilde{I}, \tilde{T})\mapsto\left(
    \tilde{\varphi},\tilde{t};\tilde{I}-\frac{c}{a_1(c_1-c_2)}, \tilde{T}+\frac{c}{a_2(c_1-c_2)}\right). \]
Then in the slow fast action-angle coordinates $\hat L_c$ behaves as follows:
\begin{equation}\label{Lchat}\hat{L}_c:(
    \hat{\varphi},\hat{t};\hat{I}, \tilde{T})\mapsto\left(
    \hat{\varphi},\hat{t};\hat{I}-\frac{c(l_1a_1+l_2a_2)}{a_1a_2(c_1-c_2)}, \hat{T}+\frac{c(k_1a_1+k_2a_2)}{a_1a_2(c_1-c_2)}\right), \end{equation}
Moreover, since $\tilde{H}\circ\tilde{L}_c=\tilde{H}+c$,  
\begin{equation}\label{alphabetagamma}\tilde{H}\circ\tilde{L}_c\circ\hat{\Phi}=\tilde{H}\circ\hat{\Phi}+c=\mathcal{H}+c=\tilde{H}\circ\hat{\Phi}\circ\hat{\Phi}^{-1}\tilde{L}_c\circ\hat{\Phi}=\mathcal{H}\circ\hat{L}_c,\end{equation}
that is $\mathcal{H}+c=\mathcal{H}\circ\hat{L}_c$. This also implies that $\partial_c(\mathcal{H}\circ\hat{L}_c)=1$, that is
\[\partial_{\hat{I}}\mathcal{H}\partial_c\hat{I}+\partial_{\hat{T}}\mathcal{H}\partial_c\hat{T}=1\]
\[-\frac{l_1a_1+l_2a_2}{a_1a_2(c_1-c_2)}\partial_{\hat{I}}\mathcal{ H}+\frac{k_1a_1+k_2a_2}{a_1a_2(c_1-c_2)}\partial_{\hat{T}}\mathcal{H}=1\]
\begin{equation}
-(l_1a_1+l_2a_2)\partial_{\hat{I}}\mathcal{H}+(k_1a_1+k_2a_2)\partial_{\hat{T}}\mathcal{H}=a_1a_2(c_1-c_2).\end{equation}
In particular, the same holds for $\hat{H}:=h+Z+g_{res}$.
\begin{remark}\label{dTH}
Notice that if $\partial_{\hat{I}}\hat{H}(\hat{x})=0$, then 
\[(k_1a_1+k_2a_2)\partial_{\hat{T}}\hat{H}(\hat{x})=a_1a_2(c_1-c_2)\implies\partial_{\hat{T}}\hat{H}(\hat{x})=\frac{a_1a_2(c_1-c_2)}{k_1a_1+k_2a_2}\ne0.\]
The analogue holds for $\mathcal{H}$.
\end{remark}
\section{Odd Resonances}\label{S-Odd}
This section aims to investigate the existence of $l$-wide meanders in the case of odd resonances, with $l$  that under  non-exponentially small. The main result of the section is the following theorem. 
\begin{theorem}\label{odd}
    Suppose $\tilde H$ to be close to a resonance $(k_1,k_2)$ in $(\tilde I,\tilde T)=(0,0)$, that is $\omega\cdot(k_1,k_2)=p(\varepsilon_1,\varepsilon_2),$ with $|k_1|+|k_2|=2n+1$, for some $n\in\mathbb{N}_{>0}$. Assume also that \begin{itemize}
        \item[$(a)$] $|g_{k_1,k_2}(0,0)|=C\varepsilon_1^{|k_1|+r}\varepsilon_2^{|k_2|+s}+o(\varepsilon_1^{|k_1|+r}\varepsilon_2^{|k_2|+s})$, for some $C\ne0$, $0\le r<|k_1|$, and $0\le s<|k_2|$;
        \item[$(b)$] $p(\varepsilon_1,\varepsilon_2)\in \mathcal{F}$, \[\mathcal{F}:=\biggl\{p(\varepsilon_1,\varepsilon_2)=(k_1a_1+k_2a_2)\left(\frac{\varepsilon_1^2}{c_1+1}+\frac{\varepsilon_2^2}{c_2+1}\right)-\partial_{\hat{I}}Z^*(0)-c\varepsilon_1^a\varepsilon_2^b: \, c>0, [3b-2(|k_2|+s)][3a-2(|k_1|+r)]<0\biggr\}.\]
        
    \end{itemize} Then there exists a graph $\varepsilon_2=\tilde{p}(\varepsilon_1)$, such that in a suitable neighbourhood of $\varepsilon_2=\tilde{p}(\varepsilon_1)$, $\tilde{H}$ admits $l$-wide meanders with $l=\varepsilon_1^{(|k_1|+r)/3}\varepsilon_2^{(|k_2|+s)/3}$.
\end{theorem}
\subsection{Study of $H_0$}\label{H0odd}
Suppose $\tilde{H}$ to be close to an odd resonance in $(0,0)$, that is 
\[\omega\cdot(k_1,k_2)=p(\varepsilon_1,\varepsilon_2)\]
with $p(\varepsilon_1,\varepsilon_2)$ polynomial in $\varepsilon_1,\varepsilon_2$, and $k_1+k_2$ is odd. Applying Lemma \ref{nf}, in the normal form domain $V_{r/2,s/6}$, we can write $\tilde{H}$ as
\[\tilde{H}\circ\Psi(\tilde{\varphi},\tilde{t};\tilde{I},\tilde{T})=h(\tilde{I},\tilde{T})+Z(\tilde{I},\tilde{T})+g_{res}(\tilde{\varphi},\tilde{t};\tilde{I},\tilde{T})+R(\tilde{\varphi},\tilde{t};\tilde{I},\tilde{T})\]
with $\|Z\|_{r/2}=O(\varepsilon_1^2+\varepsilon_2^2)$ and $\|g_{res}\|_{r/2,s/6}=O(\varepsilon_1^{|k_1|}\varepsilon_2^{|k_2|})$. By closeness to the resonance, it is possible to introduce the slow-fast action-angle coordinates change defined in Section \ref{sfaa}:
\[(\tilde{\varphi},\tilde{t};\tilde{I},\tilde{T})\mapsto(\hat{\varphi},\hat{t};\hat{I},\hat{T}),\qquad \hat{\varphi}:=k_1\tilde{\varphi}+k_2\tilde{t}.\]
Let us now split the integrable contribution $Z=Z_0+Z^*$, where $Z_0$ contains only the order $\varepsilon_1^2+\varepsilon_2^2$ terms, and $Z^*$ the higher-order ones. Since we are interested in the behaviour of $\tilde{H}$ close to $(\tilde{I},\tilde{T})=(0,0)$, that is $(\hat{I}, \hat{T})=(0,0)$, we look at the Taylor expansion of $h+Z_0$ in $(0,0)$, and set
\begin{align}
    K_1&:=\partial_{\hat{I}}[h+Z]_{(0,0)}=p(\varepsilon_1,\varepsilon_2)-(k_1a_1+k_2a_2)\left(\frac{\varepsilon_1^2}{c_1+1}+\frac{\varepsilon_2^2}{c_2+1}\right)+\partial_{\hat{I}}Z^*(0,0)\\
    K_2&:=\partial^2_{\hat{I}}[h+Z]_{(0,0)}=0\\
    K_3&:=\partial^3_{\hat{I}}h_{(0,0)}=2(k_1a_1+k_2a_2)^3,
\end{align}
where $|\partial_{\hat{I}}Z^*(0,0)|=O((\varepsilon_1+\varepsilon_2)^4)$. We now focus on the study of the approximate Hamiltonian
\begin{equation}\label{H0(k1,k2)}
H_0(\hat{\varphi},\hat{I}):=K_1\hat{I}+\frac{K_3}{6}\hat{I}^3+G_{k}(0)\cos{\hat\varphi} 
\end{equation}
where $G_k(\hat{I},\hat{T})$ is the coefficient of $\cos{\hat\varphi}$ in $g_{res}(\hat{\varphi},\hat{I},\hat{T})$. Since $\hat{T}$ is constant along the motion for $H_0$, the invariance of the flow of $\mathcal{H}$ under the translation $\hat{L}_c$, ensures that without loss of generality we can assume $\hat{T}=0$. We then denote $G_k(\hat{I}):=G_k(\hat{I},0)$. 
\begin{assumption} The non-degeneracy assumption for the detection of wide meanders for odd resonances is
    \[G_k(0)\ne0.\]
\end{assumption} 
Under this assumption, hypothesis $(a)$ in Theorem \ref{odd} is satisfied.
\begin{remark}
    Notice that $k_1a_1+k_2a_2>0$, and assuming $p(\varepsilon_1,\varepsilon_2)<<1$ small enough, $K_1<0$.
\end{remark}
Since $G_k(0)\ne0$, the equilibria of $H_0$,
\begin{equation}
    \begin{cases}
        \partial_{\hat{I}} H_0=K_1+\frac{K_3}{2}\hat{I}^2=0\\
    \partial_{\hat{\varphi}} H_0=-G_k(0)\sin{\hat{\varphi}}=0
    \end{cases}
\end{equation}
are given by
\[(k\pi,\hat{I}^\pm), \qquad \hat{I}^\pm=\pm\sqrt{-\frac{2K_1}{K_3}},k\in\mathbb{Z}.\]
We denote $I:=|\hat{I}^\pm|$.
Moreover, assuming $G_k(0)>0$, the points $(\pi,\hat{I}^-)$ and $(0, \hat{I}^+)$ satisfy 
\[Hess\, H_0(\pi,\hat{I}^-)=\begin{pmatrix}
    K_3\hat{I}^- & 0\\
    0 & G_k(0)
\end{pmatrix}\qquad Hess\, H_0(0,\hat{I}^+)=\begin{pmatrix}
    K_3\hat{I}^+ & 0\\
    0 & -G_k(0)
\end{pmatrix} 
\]
and therefore $(\pi, \hat{I}^-), (0,\hat{I}^+)$ are hyperbolic points. 
The corresponding energy levels 
\begin{align*}
    H_0(\pi,\hat{I}^-)&=-K_1I-\frac{K_3}{6}I^3-G_k(0)\\
    H_0(0,\hat{I}^+)&=+K_1I+\frac{K_3}{6}I^3+G_k(0)
\end{align*}
are such that $H_0(\pi,\hat{I}^-)=-H_0(0,\hat{I}^+)$. In particular, a reconnection happens if and only if \[H_0(\pi,\hat{I}^-)=-H_0(0,\hat{I}^+)=0, \qquad i.e. \qquad K_1I+\frac{K_3}{6}I^3=-G_k(0) \] that is
\begin{equation}\label{e0} \frac{2}{3}K_1\sqrt{-\frac{2K_1}{K_3}}=-G_k(0).\end{equation}
\begin{remark}
    If $p(\varepsilon_1, \varepsilon_2)=0$, then the left hand side of equation \eqref{e0} is of order $(\varepsilon_1^2+\varepsilon_2^2)^{3/2}$, while the right hand one is of order $\varepsilon_1^{|k_1|}\varepsilon_2^{|k_2|}$. The choice of $p(\varepsilon_1,\varepsilon_2)$ must ensure that the two sizes are compatible. 
\end{remark}

\begin{lemma}\label{p}
Suppose $G_k(0)=C\varepsilon_1^{|k_1|+r}\varepsilon_2^{|k_2|+s}+o(\varepsilon_1^{|k_1|+r}\varepsilon_2^{|k_2|+s})$, for some $r,s\ge0$ and $C>0$. Consider 
\[p(\varepsilon_1,\varepsilon_2)=(k_1a_1+k_2a_2)\left(\frac{\varepsilon_1^2}{c_1+1}+\frac{\varepsilon_2^2}{c_2+1}\right)-\partial_{\hat{I}}Z^*(0)-c\varepsilon_1^a\varepsilon_2^b,\]for some $c>0$, $a,b\in\mathbb{N}$ $(a,b)\ne(0,0)$. Moreover, suppose $[3b-2(|k_2|+s)][3a-2(|k_1|+r)]<0$. Then there exists a graph, $\tilde{p}$, such that for $\varepsilon_2=\tilde{p}(\varepsilon_1)$ equation \eqref{e0} is satisfied. 
\end{lemma}
\begin{proof} Equation \eqref{e0} gives
    \[\frac{2}{3}\left(-\frac{p(\varepsilon_1,\varepsilon_2)+\partial_{\hat{I}}Z^*(0)}{k_1a_1+k_2a_2}+\frac{\varepsilon_1^2}{c_1+1}+\frac{\varepsilon_2^2}{c_2+1}\right)^{3}=G_k(0)^2.\]
    Substituting $p(\varepsilon_1,\varepsilon_2)$ we get 
    \begin{equation}\label{ab}\frac{2}{3}\frac{c^3}{(k_1a_1+k_2a_2)^3}\varepsilon_1^{3a}\varepsilon_2^{3b}=G_k(0)^2
    .\end{equation}
    Since $G_k(0)\sim C\varepsilon_1^{|k_1|+r}\varepsilon_2^{|k_2|+s}$, and $(\varepsilon_1,\varepsilon_2)\in B_\mu(0,0)$, if $[3b-2(|k_2|+s)][3a-2(|k_1|+r)]<0$, equation \eqref{ab}, admits a solution $\varepsilon_2=\tilde{p}(\varepsilon_1)$.
\end{proof}
Lemma \ref{p} guarantees the existence of a \emph{saddle reconnection}. A small perturbation of $\varepsilon_2$, $\varepsilon_2\ne\tilde{p}(\varepsilon_1)$, gives $H_0(\pi,\hat{I}^-)=h_-<0$ and $H_0(0,\hat{I}^+)=h_+>0$. 
\begin{remark}\label{rko}
    To ensure that the $\varepsilon_2$-deformation does not change the structure of the Hamiltonian $H_0$, we will require 
    \begin{equation}
    \frac{2}{3}\frac{c^3}{(k_1a_1+k_2a_2)^3}\varepsilon_1^{3a}\varepsilon_2^{3b}G_k(0)^{-2}=1+o(1),
    \end{equation}
    and $h_-<h_+$. These assumptions give the restrictions on the choice of $\varepsilon_2$ in Theorem \ref{odd}. 
\end{remark}
Let us now study the structure of the level sets of $H_0$, for $\varepsilon_2$ satisfying the hypotheses of the previous remark.
\begin{lemma}
    The level sets $H_0^{-1}(h_\pm)$ are connected.
\end{lemma} 
\begin{proof}
Let us define the lines $L_\pm=\{(\hat \varphi, I^\pm):\hat \varphi\in\mathbb{T}\}$, and $V_{\bar\varphi}:=\{(\bar\varphi, \hat I): \hat I\in\mathbb{R}\}$. On $L_\pm$ $H_0$ is respectively given by
\[H_0(\hat\varphi, I^-)=h_-+G_k(0)(\cos{\hat\varphi}+1),\qquad 
H_0(\hat\varphi, I^+)=h_++G_k(0)(\cos{\varphi}-1).\]
Notice then that $H_0(\hat\varphi, I^-)\ge h_-$, with equality iff $\varphi=(2n+1)\pi$. Consider a vertical line $V_{\bar\varphi}$, since $H_0\in C^0$ and
\[\lim_{\hat I\to\pm\infty}H_0(\bar\varphi, \hat I )=\pm\infty,\] there exists $\hat I\le I^{-}$, depending continuously on the choice of $\bar \varphi,$ such that $H_0(\bar\varphi, \hat I)=h_-$. So for $I\le I^-$, $H_0^{-1}(h_-)$ is connected. Notice now that $h_+=-h_-$, consider the line $L_+$ and compare \[H_0(\hat \varphi, I^+)=h_++G_k(0)(\cos{\hat\varphi}-1),\]
with $h_-$. In particular, studying $H_0(\hat\varphi, I^+)-h_-$,
\begin{itemize}
    \item[-] if $\varphi=0$, $H_0(\hat\varphi, I^+)-h_-=h_+-h_->0$;
    \item[-] if $\varphi=\pi$, \[H_0(\varphi, I^+)-h_-=h_+-h_--2G_k(0)=2h_+-2G_k(0)=2K_1I^++(K_3/3) (I^+)^3=I^+4K_1/3<0.\]
\end{itemize}
Let us now analyse the region between $L_-$ and $L_+$. Considering $V_{\bar\varphi}$ such that $H_0(\bar\varphi, I^+)\le h_-$,  there exists a $I\in\mathbb{R}$ such that $H_0(\varphi,I)=h_-$. \\
In the region above $L_+$, since $H_0(\bar\varphi,\hat I)\to+\infty$ as $\hat I\to+\infty$ and $H_0$ is monotone in $\hat I$, if $H_0(I^+,\bar\varphi)<h_-$, there exists a unique $I>I^+$ such that $H_0(\bar \varphi, I)=h_-$, otherwise such $I$ does not exists. \\ 
This proves that $H_0^{-1}(h_\pm)$ are connected. \end{proof}
\begin{lemma}
    For every $h\in(h_-,h_+)$, $H_0^{-1}(h)$ is connected.
\end{lemma}
\begin{proof}
    Consider the level set 
    \[H_0(\hat \varphi,\hat I)=K_1\hat I+\frac{K_3}{6}\hat{I}^3+G_k(0)\cos{\hat{\varphi}}=h,\]
    and an horizontal line $L_I=\{(\hat{\varphi},I):\hat{\varphi}\in \mathbb{T}\}$. Then the intersection $H_0^{-1}(h)\cap L_I$ is given by
    \begin{equation}\label{arcos}\hat{\varphi}=\arccos{\left(-\frac{K_1I+K_3I^3/6-h}{G_k(0)}\right)}.\end{equation}
    This equation presents: 
    \begin{itemize}
        \item[$(a)$] $2$ solutions if \[\frac{K_1I+K_3I^3/6-h}{G_k(0)}\in(-1,1);\]
        \item[$(b)$]  $1$ solution if 
        \[\left|\frac{K_1I+K_3I^3/6-h}{G_k(0)}\right|=1;\]
        \item[$(c)$]  $0$ solutions otherwise.
    \end{itemize}
    In order to prove that $H_0^{-1}(h)$ is connected, we just need to make sure that, increasing $I$, we cannot have $2-0-2$ solutions for \eqref{arcos}. In other words, given 
    \[\bar{I}_\pm:\left|\frac{K_1\bar{I}+K_3\bar{I}^3/6-h}{G_k(0)}\right|=1,\]
    for $I<\bar{I}_-$ and $I>\bar{I}_+$, 
    \[\left|\frac{K_1\bar{I}+K_3\bar{I}^3/6-h}{G_k(0)}\right|>1.\]
    Defining
    \[F(\hat I)=\frac{1}{|G_k(0)|}\left(K_1\hat I+K_3\hat I^3/6-h\right)\]
    $F$ admits a maximum at $I_-=-\sqrt{-2K_1/K_3}$ and a minimum at $I_+=\sqrt{-2K_1/K_3}$. 
    If $|F(I_\pm)|\le1$, then we are done, in fact 
    \[\left|h+\frac{2}{3}K_1\sqrt{-\frac{2K_1}{K_3}}\right|\le|G_k(0)|, \qquad for\, \, I=I_-,\]
    \[\left|h-\frac{2}{3}K_1\sqrt{-\frac{2K_1}{K_3}}\right|\le|G_k(0)|, \qquad for\, \, I=I_+,\]
    Notice that from equation \eqref{e0}, for $\varepsilon_2=\tilde{p}(\varepsilon_1)$, 
    \[-\frac{2}{3}K_1\sqrt{-\frac{2K_1}{K_3}}=|G_k(0)|.\]
    Moreover, moving $\varepsilon_2$ as in Remark \ref{rko}, we get 
    \[-\frac{2}{3}K_1\sqrt{-\frac{2K_1}{K_3}}<|G_k(0)|.\]
    In particular, since 
    \[h_+=\frac{2}{3}K_1\sqrt{-\frac{2K_1}{K_3}}+G_k(0)=H_0(0,I_+),\qquad h_-=-\frac{2}{3}K_1\sqrt{-\frac{2K_1}{K_3}}-G_k(0)=H_0(\pi,I_-),\]
    for every $h\in(h_-,h_+)$, $|F(I_\pm)|\le1$.  
\end{proof}
The region between the level sets $H_0^{-1}(h_-)$ and $H_0^{-1}(h_+)$, is a channel, that is filled by meanders for $H_0$. In fact, for $H_0^{-1}(h)$, $h\in(h_-,h_+)$, $H_0$ behaves like an order three polynomial  w.r.t.\ $\hat{I}$, and for the majority of $\hat{\varphi}$ we get three intersections in $\hat{I}$, while for small intervals of $\hat{\varphi}$ we have just one.
\begin{remark}
    Under the hypotheses of Lemma \ref{p}, the action component of hyperbolic points satisfies
    \[|\hat{I}^\pm|=I\sim  \sqrt{-K_1}=O(\varepsilon_1^{a/2}\varepsilon_2^{b/2})\]
\end{remark}

\subsection{Study of truncated $\hat{H}$}
To prove the existence of meanders for our initial Hamiltonian $\tilde{H}$, let us do a further intermediate step, and consider 
\begin{equation}\hat{H}(\hat{\varphi},\hat{I},\hat{T})=h(\hat{I,\hat{T}})+Z(\hat{I},\hat{T})+g_{res}(\hat{\varphi},\hat{I},\hat{T}).\end{equation}
Our aim now, is to prove the existence of meanders for $\hat{H}$. To do that, we start by proving the persistence of hyperbolic points for $\hat H$.
 \begin{remark}
Notice that $\hat{T}$ is constant along the motion of $\hat{H}$. Therefore, by the invariance of its flow under translations $\hat{L}_c$, we can assume, without loss of generality, $\hat{T}\equiv0$, and denote
\[\hat{H}(\hat{\varphi},\hat{I}):=\hat{H}(\hat{\varphi},\hat{I},0).\]
\end{remark}
\begin{lemma}\label{ifthyp}
    If $H_0$ admits a hyperbolic point $x_0$, then $\hat{H}$ admits a hyperbolic point $\delta$-close to $x_0$, with
    \[\delta=I(\varepsilon_1+\varepsilon_2).\]
\end{lemma}
\begin{proof}
    The idea of the proof is to apply Implicit Function Theorem as in \cite[Appendix B]{Liverani} to $(\partial_{\hat{\varphi}} \hat{H},\varepsilon\partial_{\hat{I}} \hat{H})$ where \[\varepsilon:=\left(|\varepsilon_1^{|k_1|+r}\varepsilon_2^{|k_2|+s}|\right)^{2/3}.\]
    Let us define the function
    \[F(x,\lambda):=\begin{pmatrix} 
    \partial_{\hat{\varphi}}\hat{H}(\hat{\varphi
      },\hat{I} )\\\varepsilon\partial_{\hat{I}}\hat{H}(\hat{\varphi
      },\hat{I} )     \end{pmatrix}-\begin{pmatrix}
        \lambda_1\\
        \lambda_2
    \end{pmatrix}\]
    where $x=(\hat{\varphi},\hat{I})$,
    \[x_0=(\pi,\hat{I}^-)\qquad and \qquad \lambda_0=\begin{pmatrix} 
    \partial_{\hat{\varphi}}\hat{H}(x_0)\\\varepsilon\partial_{\hat{I}}\hat{H}(x_0)     \end{pmatrix}.\]
    Suppose hypotheses of Lemma \ref{p} hold, and $0\le r<|k_1|,0\le s<|k_2|$. Notice that
    \[\nabla_xF(x_0,\lambda_0)=\begin{pmatrix}
        \partial_{\hat{\varphi}\hat{\varphi}}\hat{H}(x_0) &\partial_{\hat{I}\hat{\varphi}}\hat{H}(x_0)\\
        \varepsilon\partial_{\hat{I}\hat{\varphi}}\hat{H}(x_0) &\varepsilon\partial_{\hat{I}\hat{I}}\hat{H}(x_0)
    \end{pmatrix}\]
    is invertible. In fact, since from equation \eqref{ab}, perturbing $\varepsilon_2$, we get that 
    $\varepsilon_1^{a/2}\varepsilon_2^{b/2}\sim G_k(0)^{1/3}+o(G_k(0)^{1/3})$,
    \[\partial_{\hat{I}\hat{\varphi}}\hat{H}(x_0)=-\partial_{\hat{\varphi}\hat{I}}g_{res}(x_0)=0,\qquad\partial_{\hat{\varphi}\hat{\varphi}}\hat{H}(x_0)=\partial_{\hat{\varphi}\hat{\varphi}}g_{res}(x_0)\sim\varepsilon_1^{|k_1|+r}\varepsilon_2^{|k_2|+s},\]
    \[\partial_{\hat{I}\hat{I}}\hat{H}(x_0)=\partial_{\hat{I}\hat{I}}h(\hat{I}^-)+\partial_{\hat{I}\hat{I}}Z(\hat{I}^-)+\partial_{\hat{I}\hat{I}}g_{res}(\pi,\hat{I}^-)\sim K_3\hat{I}^--\partial_{\hat{I}\hat{I}}G_k(\hat{I}^-)=\sqrt{-2K_1K_3}\sim \varepsilon_1^{a/2}\varepsilon_2^{b/2}.\]
    Moreover $\|\nabla_x F(x_0,\lambda_0)\|\le\varepsilon_1^{|k_1|+r}\varepsilon_2^{|k_2|+s}$. We now define
    \[\|(\nabla_x F(x_0,\lambda_0))^{-1}\|\sim\varepsilon_1^{-|k_1|-r}\varepsilon_2^{-|k_2|-s}:=M,\]
    and choose $\delta>0$, such that 
    \[\sup_{(x,\lambda)\in V_\delta}\|\mathbb{1}-(\nabla_x F(x_0,\lambda_0))^{-1}\nabla_x F(x,\lambda)\|\le\frac{1}{2},\]
    \[\|\nabla_x F(x_0,\lambda_0))^{-1}\|\|\nabla_x F(x_0,\lambda_0)-\nabla_x F(x,\lambda)\|\le\|\nabla_x F(x_0,\lambda_0))^{-1}\|\|x-x_0\|\|\partial_x^2 F(\bar{x},\bar{\lambda})\|\le \delta M \varepsilon\le \frac{1}{2}\]
    \[\implies \delta\le \frac{\varepsilon^{1/2}}{2}=\frac{\left(\varepsilon_1^{|k_1|+r}\varepsilon_2^{|k_2|+s}\right)^{1/3}}{2}.\]
    Setting 
    \[\delta:=\frac{(\varepsilon_1+\varepsilon_2)\varepsilon^{1/2}}{2}\]
    and $B_\delta:=\sup_{(x,\lambda)\in V_\delta}\|\partial_\lambda F(x,\lambda)\|=1$, we define
    \[\delta_1:=(2MB_\delta)^{-1}\delta=\frac{1}{4}\varepsilon^{2}(\varepsilon_1+\varepsilon_2).\]
    Notice that, since by the symmetry in $\hat{\varphi}$-variable $\partial_{\hat{\varphi}}\hat{H}=0$,
    \[\lambda_0=\begin{pmatrix}
        \partial_{\hat{\varphi}}(\hat{H}-H_0)(x_0)\\
        \varepsilon\partial_{\hat{I}}(\hat{H}-H_0)(x_0)
    \end{pmatrix}=\begin{pmatrix}
        0\\
        \varepsilon\partial_{\hat{I}}(\hat{H}-H_0)(x_0)
    \end{pmatrix}\]
    and, considering the parity of $G_k$ and $G_{2k}$ w.r.t.\ the involution $J$, we get
    \[\partial_{\hat{I}}(\hat{H}-H_0)\sim\partial_{\hat{I}}^5 h(0)\frac{\hat{I}^4}{4!}+\partial_{\hat{I}}^3 Z_0(0)\frac{\hat{I}^2}{2}+\partial_{\hat{I}}^3Z_*(0)\frac{\hat{I}^2}{2}+\partial_{\hat{I}}^2 G_k(0)\hat{I}\cos{\hat{\varphi}}+\partial_{\hat{I}}G_{2k}(0)\cos{(2\hat{\varphi})}.\]
    The inequality $\|\lambda_0\|<\delta_1$,
    \[\varepsilon^2(\varepsilon_1+\varepsilon_2)^2<\varepsilon^2(\varepsilon_1+\varepsilon_2)\]
    is always verified. Therefore, Theorem B.1.1 in \cite{Liverani} applies. 
    \end{proof}
    \begin{remark}
        For $\hat{H}$, symmetries act as follows:
        \[\partial_{\hat{\varphi}}\hat{H}(-\hat{\varphi},\hat{I})=-\partial_{\hat{\varphi}}\hat{H}(\hat{\varphi},\hat{I}),\qquad \partial_{\hat{\varphi}}\hat{H}(\pi-\hat{\varphi},-\hat{I})=\partial_{\hat{\varphi}}\hat{H}(\hat{\varphi},\hat{I}).\]
        In particular, if $(\varphi_0,I_0)$ is an hyperbolic point for $\hat{H}$, so are $(-\varphi_0,I_0)$ and $(\pi-\varphi_0,-I_0)$, and
        \[\hat{H}(\varphi_0,I_0)=-\hat{H}(\pi-\varphi_0,-I_0).\]
         Since the existence of hyperbolic points for $\hat{H}$ is guaranteed by the previous proposition, up to $2\pi$-periodicity $(\pm\varphi_0,I_0)$ coincide. 
    \end{remark}
Given $x_0^+=(0,\hat{I}^+)$ and $x_0^-=(\pi,\hat{I}^-)$ hyperbolic points for $H_0$, from previous discussion we know that perturbing $\varepsilon_2\ne\tilde{p}(\varepsilon_1)$,
\[H_0(x_0^+)>0, \quad H_0(x_0^-)<0.\]
Notice that $\hat{I}^\pm=\hat{I}^\pm(\varepsilon_1,\varepsilon_2)$, depend on $\varepsilon_1,\varepsilon_2$. Given $\hat{x}_0^\pm$ hyperbolic points for $\hat{H}$, respectively close to $x^\pm_0$, $\hat{H}(\hat{x}^+_0)>0$ and $\hat{H}(\hat{x}^-_0)<0$. For simplicity, we now consider the level set $H_0^{-1}(0)$. 
We first want to prove that away from hyperbolic points for $\hat{H}$, $\hat{H}^{-1}(0)$ is close to $H_0^{-1}(0)$.\\
Consider the vertical line $V_\varphi$, with $|\varphi-\pi k|>\nu$ for some small $\nu$. Then the following lemma holds.
    \begin{lemma}\label{hypclose}
    Consider $x_0\in H_0^{-1}(0)\cap V_\varphi$, and $\hat{\mu}$ such that $c(\varepsilon_1+\varepsilon_2)<|\hat{\mu}|<1$ for some $c>0$. Then there exists \[\hat{x}_0\in \hat{H}^{-1}(0)\cap V_\varphi,\qquad \|\hat{x}_0-x_0\|<\delta\]
    where $\delta=\varepsilon_1^{|k_1|/3}\varepsilon_2^{|k_2|/3}\hat{\mu}$
    \end{lemma}
    \begin{proof} 
    Consider a point $x_0\in H_0^{-1}(0)\cap V_\varphi$.
    From the previous section, we know that this intersection contains at least one point, and at most three. We now apply the Implicit Function Theorem to $\hat{H}(\varphi,\hat{I})$.\\
    Let us define  
    \[F(\hat{I},\lambda):=\hat{H}(\varphi,\hat{I})-\lambda,\]
    $I_0$ such that $H_0(\varphi,I_0)=0$ and $\lambda_0=\hat{H}(\varphi, I_0)$, so that $F(I_0,\lambda_0)=0$. We now study the invertibility of $\partial_{\hat{I}} F(I_0,\lambda_0)$. By computation
    \[\partial_{\hat{I}}\hat{H}\sim \partial_{\hat{I}}H_0+\partial_{\hat{I}}^5 h(0)\frac{\hat{I}^4}{4!}+\partial_{\hat{I}}^3 Z_0(0)\frac{\hat{I}^2}{2}+\partial_{\hat{I}}^3Z_*(0)\frac{\hat{I}^2}{2}+\partial_{\hat{I}}^2 G_k(0)\hat{I}\cos{\hat{\varphi}}+\partial_{\hat{I}}G_{2k}(0)\cos{(2\hat{\varphi})}\]
    \[\|\partial_{\hat{I}}(\hat{H}-H_0)(\varphi,\hat{I})\|\sim |\hat{I}|^2(\varepsilon_1+\varepsilon_2)^2\]
    \begin{equation}\partial_{\hat{I}}H_0\sim K_1+\frac{K_3}{2}\hat{I}^2\implies \partial_{\hat{I}}\hat{H}(I_0,\lambda_0)\sim K_1+\frac{K_3}{2}\hat{I}^2(1+(\varepsilon_1+\varepsilon_2)^2)\end{equation}
    Notice that
\[K_1+\frac{K_3}{2}\hat{I}^2=0 \quad and \quad \hat \varphi=k\pi\]
when $\varepsilon_2=\tilde{p}(\varepsilon_1)$, is a hyperbolic point for $H_0$ belonging to the energy level $H_0^{-1}(0)$. Moreover, from \eqref{e0} and by moving $\varepsilon_2\ne\tilde{p}(\varepsilon_1)$
\[h_-+\frac{2}{3}K_1\sqrt{-\frac{2K_1}{K_3}}=-G_k(0)\implies I\left(K_1+\frac{K_3}{6}I^2\right)=\left(\frac{2}{3}K_1\sqrt{-\frac{2K_1}{K_3}}+h_-\right)\cos{\varphi}.\]
By the constraints on $\varepsilon_2$, \[H_0(\pi,\hat{I}^-)=h_-=-G_k(0)-\frac{2}{3}K_1\sqrt{-\frac{2K_1}{K_3}}=o(G_k(0)).\]
If $H_0(\varphi,\hat I)=0$, and $|\varphi-k\pi|>\nu$, we now want to prove that
\[\left|K_1+\frac{K_3}{2}\hat{I}^2\right|>\mu,\]
for some positive $\mu$. Recalling that the zero energy level is given by
\[ I\left(1+\frac{K_3}{6K_1}I^2\right)=\left(\frac{2}{3}\sqrt{-\frac{2K_1}{K_3}}+\frac{h_-}{K_1}\right)\cos{\varphi},\]
and setting
\[1+\frac{K_3}{2K_1}I^2:=\hat{\mu},\]
we obtain
\[\frac{2}{3}+\frac{\hat{
\mu}}{3}=\pm\left(\frac{2}{3}\sqrt{-\frac{2K_1}{K_3I^2}}+\frac{h_-}{IK_1}\right)\cos\varphi
\iff 2+\hat{
\mu}=\pm\left(2\sqrt{\frac{1}{1-\hat{\mu}}}+\frac{3h_-\sqrt{-K_3}}{\sqrt{2}K_1^{3/2}}\sqrt{\frac{1}{1-\hat{\mu}}}\right)\cos\varphi.
\]
If $\hat{\mu}\sim0$, 
\[\pm\cos\varphi=\frac{1}{2}(2+\hat{\mu})\sqrt{1-\hat{\mu}}\left(1+\frac{3}{2}\sqrt{\frac{K_3}{2K_1^3}}h_-\right)^{-1},\]
\[\pm\cos\varphi\sim 1-\frac{\nu^2}{2}\sim \frac{1}{2}(2+\hat{\mu})\sqrt{1-\hat{\mu}}\left(1+\frac{3}{2}\sqrt{-\frac{K_3}{2K_1^3}}h_-\right)^{-1}.\]
Then if $\hat{\mu}<<1$ the right hand side behaves as $1-\nu^2/2\sim\left(1+\frac{3}{2}\sqrt{-\frac{K_3}{2K_1^3}}h_-\right)^{-1}$. From the assumptions on $\varepsilon_2$, $h_-=o(K_1^{3/2})$, and therefore $\nu<<1$. To guarantee $\partial_{\hat{I}}\hat{H}(I_0,\lambda_0)\ne0$, we require
\[K_1+\frac{K_3}{2}\hat{I}^2(1+(\varepsilon_1+\varepsilon_2)^2)\ne 0\]
or, in other words 
\[\left|K_1+\frac{K_3}{2}\hat{I}^2\right|>\frac{|K_3|}{2}\hat{I}^2(\varepsilon_1+\varepsilon_2)^2\qquad i.e.\qquad
|\hat{\mu}|>-\frac{K_3}{2K_1}I^2(\varepsilon_1+\varepsilon_2)^2.\]
If $\hat{\mu}=O((\varepsilon_1+\varepsilon_2)^a)$, $a<2$, we can ensure $\partial_{\hat{I}}\hat{H}(I_0,\lambda_0)\ne0$. Looking at $\nu$, this means, 
\[\nu^2\sim1-\sqrt{1-\hat{\mu}}-\frac{1}{2}\hat{\mu}\sqrt{1-\hat{\mu}}\iff \nu\sim\hat{\mu}.\]
Finally we can say that
\[\partial_{\hat{I}}\hat{H}(I_0,\lambda_0)\sim K_1\hat{\mu}\]
so in particular it is non-zero. Its inverse satisfies
\[|\partial_{\hat{I}}\hat{H}^{-1}(I_0,\lambda_0)|\sim \frac{1}{K_1\hat{\mu}}:=M.\]
Notice that, since we care about the channel, we can look at $|\hat{I}|<\varepsilon_1^{|k_1|/3}\varepsilon_2^{|k_2|/3}$. Choosing $\delta>0$, such that 
    \[\sup_{(\hat I,\lambda)\in V_\delta}\|\mathbb{1}-(\nabla_{\hat I} F(I_0,\lambda_0))^{-1}\nabla_{\hat{I}} F(\hat{I},\lambda)\|\le\frac{1}{2},\]
    as in Lemma \ref{ifthyp}, we get
    \[\|\nabla_{\hat{I}} F^{-1}(I_0,\lambda_0)\|\|\hat{I}-I_0\|\|\partial_{\hat{I}}^2 F(\bar{I},\bar{\lambda})\|\le \delta M \varepsilon_1^{|k_1|/3}\varepsilon_2^{|k_2|/3}\le \frac{1}{2}\]
    \[\implies \delta\le \frac{\left(\varepsilon_1^{|k_1|}\varepsilon_2^{|k_2|}\right)^{-1/3}}{2M}.\]
    Setting $B_\delta:=\sup_{(x,\lambda)\in V_\delta}\|\partial_\lambda F(x,\lambda)\|=1$, and
    \[\delta_1:=(2MB_\delta)^{-1}\delta\le\frac{\left(\varepsilon_1^{|k_1|}\varepsilon_2^{|k_2|}\right)^{-1/3}}{4M^2}.\]
    considering the the parity of $G_k$, $G_{2k}$ and $G_{3k}$ w.r.t.\ the involution $J$, $\lambda_0=\hat{H}(\varphi, I_0)=(\hat{H}-H_0)(\varphi, I_0)$ satisfies
        \[(\hat{H}-H_0)(\varphi, I_0)\sim\partial_{\hat{I}}^5 h(0)\frac{I_0^5}{5!}+\partial_{\hat{I}}^3 Z_0(0)\frac{I_0^3}{3!}+\partial_{\hat{I}}^3Z_*(0)\frac{I_0^3}{3!}+\partial_{\hat{I}}^2 G_k(0)\frac{I_0^2}{2}\cos{\hat{\varphi}}+\partial_{\hat{I}}G_{2k}(0)I_0\cos{(2\hat{\varphi})}+G_{3k}(0)\cos{(3\hat{\varphi})}.\]
    The inequality $|\lambda_0|<\delta_1$ gives
    \[I^3(\varepsilon_1+\varepsilon_2)^2<\frac{\left(\varepsilon_1^{|k_1|}\varepsilon_2^{|k_2|}\right)^{-1/3}}{4M^2}\]
    that is
    \[I^4(\varepsilon_1+\varepsilon_2)^2<\frac{1}{4M^2}\]
    and by choosing $\hat{\mu}>\varepsilon_1+\varepsilon$, we can guarantee the hypotheses of Implicit Function Theorem.
\end{proof}
This Lemma ensures that sufficiently away from hyperbolic points, $\Gamma_0:=H_0^{-1}(0)$ and $\hat{\Gamma}_0:=\hat{H}^{-1}(0)$ are $\delta$-close. 
\begin{lemma}
    The level set $\hat{\Gamma}_0$ is connected
\end{lemma}
\begin{proof}
Knowing that $\Gamma_0$ is connected and that the hyperbolic points $x_j$ of $H_0$ are close to the ones of $\hat{H}$, $\hat{x}_j$, by the previous lemma, we can say that outside the balls $B_{\delta}(x_j)$, $\hat{\Gamma}_0$ behaves like $\Gamma_0$. The balls $B_{\delta}(x_j)$ contain the hyperbolic points of both $H_0$ and $\hat{H}$, and on $B_{\delta}(x_j)$, $\Gamma_0$ is connected. We now investigate what happens in the neighbourhoods of $x_j$.\\
Consider a horizontal line $L_I$, and look at 
\[\hat{H}^{-1}(0)\cap L_I \qquad i.e.\qquad  \hat{H}(\hat{\varphi},I)=0.\]
We claim that $\hat{H}(\hat{\varphi},I)$ is decreasing in the interval $(0,\pi)$. In fact,
\[\partial_{\hat{\varphi}}\hat{H}(\hat{\varphi}, I)=\partial_{\hat{\varphi}}g_{res}(\hat{\varphi}, I)=-G_k(I)\sin{\hat{\varphi}}-2 G_{2k}(I)\sin{2\hat{\varphi}}-3 G_{3k}(I)\sin{3\hat{\varphi}}+\dots\]
Knowing that $G_{nk}(I)=O(\varepsilon_1^{n|k_1|}\varepsilon_2^{n|k_2|})$, looking at 
\[|\partial_{\hat{\varphi}}g_{res}(\hat{\varphi}, I)+G_k(I)\sin{\hat{\varphi}}|\le 4\varepsilon_1^{2|k_1|}\varepsilon_2^{2|k_2|}|\sin{\hat{\varphi}}|+9\varepsilon_1^{3|k_1|}\varepsilon_2^{3|k_2|}|\sin{\hat{\varphi}}|,\]
since $|G_k(I)|/2\ge 4\varepsilon_1^{2|k_1|}\varepsilon_2^{2|k_2|}+9\varepsilon_1^{3|k_1|}\varepsilon_2^{3|k_2|}$, 
\[|\partial_{\hat{\varphi}}g_{res}(\hat{\varphi}, I)+G_k(I)\sin{\hat{\varphi}}|\le\left|\frac{G_k(I)}{2}\sin{\hat{\varphi}}\right|\]
\begin{equation}\label{partialphi}|\partial_{\hat{\varphi}}g_{res}(\hat{\varphi}, I)|\ge|G_k(I)\sin{\hat{\varphi}}|-\left|\frac{G_k(I)}{2}\sin{\hat{\varphi}}\right|=\left|\frac{G_k(I)}{2}\sin{\hat{\varphi}}\right|.\end{equation}
Since $\sin{\hat{\varphi}}\ne0$ if $\hat{\varphi}\ne n\pi$, $n\in\mathbb{Z}$, $|\partial_{\hat{\varphi}}g_{res}(\hat{\varphi}, I)|\ne0$ for $\hat{\varphi}\ne n\pi$.
By symmetries, $\hat{H}(\hat{\varphi},I)$ decreases in $(0,\pi)$ and increases in $(\pi,2\pi)$. In particular $\hat{H}^{-1}(0)\cap L_I$ contains at most two points.\\

Consider the vertical line $V_j$ passing through the hyperbolic point $x_j$. We now want to show that in $B_{\delta}(x_j)$, $\hat{H}^{-1}(0)\cap V_j=\emptyset$. Notice that
\[\hat{H}(\varphi_j,\hat{I})=0, \qquad \hat{H}(x_j)=\bar{h}>0,\]
and $\|\hat{H}-H_0\|<|h_\pm|$. Let $\bar{h}$ be a local minimum of $\hat{H}(\varphi_j,\hat{I})$ on the vertical line $V_{\varphi_j}$. Looking at the second derivative in $\hat{I}$, $\partial_{\hat I\hat I}^2\hat{H}(\varphi_j,I)\sim K_3I$. If $\hat I>0$, $\partial_{\hat I\hat I}^2\hat{H}(\varphi_j,\hat I)>0$. Since $(\varphi_j,I_j)$ is a critical point, it must be a minimum. In particular $\hat{H}^{-1}(0)\cap V_j=\emptyset$ in the neighbourhood of $x_j$, and $\hat{H}^{-1}(0)$ cannot cross this vertical line. \\

Consider a horizontal line $L_I$. We know that there are at most two intersections of $L_I$ and $\hat H^{-1}(0)$, and that one is on the left of the vertical line  $V_{\varphi}$, and the other on its right. Since the level set is made of connected components, they must connect to the branches of $\hat{\Gamma}_0$ outside the ball. 
\end{proof}
\subsection{Estimates on the gradient of $\hat{H}$}\label{est}
Given $\hat{H}(\hat{x}_-)=\hat{h}_-,\hat{H}(\hat{x}_+)=\hat{h}_+$, consider $h_0>\hat{h}_-$ such that $|\hat{h}_--h_0|:=d(\varepsilon_1,\varepsilon_2)<<1$. We now want to estimate the size of the gradient on $\hat{H}^{-1}(h_0)$, that is 
\[\|\nabla\hat{H}\|:=\inf_{x\in\hat{H}^{-1}(h_0)}\|\nabla\hat{H}(x)\|.\]
\begin{proposition}
    The norm $\|\nabla\hat{H}\|$ is bounded.
\end{proposition}

To prove the Proposition, we investigate separately two cases: first, we look for a bound away from the vertical lines $\hat{\varphi}=k\pi$, and then find an estimate in the neighbourhood of those lines.
\begin{lemma}
    Let $\delta>0$. Then, $\delta$-away from the vertical lines $V_{n\pi}:=\{\hat{\varphi}=n\pi\}$, the gradient of $\hat{H}$ satisfies the following estimate,
    \[\|\nabla\hat{H}(x)\|\ge \frac{\delta}{4}\varepsilon_1^{|k_1|+r}\varepsilon_2^{k_2+s}.\]
\end{lemma}
\begin{proof}
 Recall that from equation \eqref{partialphi}, 
\[|\partial_{\hat{\varphi}}\hat{H}(\hat{\varphi},\hat{I})|\ge\left|\frac{G_k(\hat{I})}{2}\sin{\hat{\varphi}}\right|.\]
Since we are $\delta$-away from $\hat{\varphi}=n\pi$, we can bound $\sin{\hat{\varphi}}$ as
\[\left|\frac{G_k(\hat{I})}{2}\sin{\hat{\varphi}}\right|\ge\left|\frac{G_k(\hat{I})}{2}\right|\frac{\delta}{2},\]
and moreover 
\[|\partial_{\hat{\varphi}}\hat{H}(\hat{\varphi},\hat{I})|\ge\frac{\delta}{4}\varepsilon_1^{|k_1|+r}\varepsilon_2^{k_2+s}.\]
\end{proof}
The remaining region in which we need to bound $\|\nabla\hat{H}\|$ is the $\delta$-neighbourhood of $V_{n\pi}$. 

\begin{lemma}
    In a neighbourhood of the vertical lines $V_{k\pi}$, the gradient of $\hat{H}$ satisfies the following estimate, 
    \[\|\nabla\hat{H}(x)\|>C I_+^{5/2}K_3,\]
    for some constant $C>0$.
\end{lemma}
\begin{proof}
The proof of the Lemma is divided into two cases: in the first one we consider $\delta$-neighbourhoods of hyperbolic points; in the second case we look at the remaining neighbourhood of vertical lines.\\

\textit{Case 1.} Notice that, from Lemma \ref{ifthyp}, in the $\delta$-neighbourhood to the hyperbolic point $\hat{x}_-=(\hat\varphi_0^-,-I)$, $V_\delta$, for $\|\lambda-\lambda_0\|<\delta_1$,
\begin{equation}\label{lambda}\begin{pmatrix} 
\partial_{\hat{\varphi}}\hat{H}(\hat{\varphi},\hat{I} )\\
\varepsilon\partial_{\hat{I}}\hat{H}(\hat{\varphi},\hat{I} )\end{pmatrix}=\lambda,\end{equation}
$x=g(\lambda)$. Consider $\lambda=0$, then the above condition is precisely $\nabla\hat{H}(x)=0$, that is \[x=g(0)=\hat{x}_-.\]
Since we are interested on the energy level $\hat{H}(x)=h_0$, if there exist $x\in \hat{H}^{-1}(h_0)$, $\|\hat{x}_--x\|\le \delta$ and $\nabla\hat{H}(x)=0$, then $x=\hat{x}_-$. \\
Consider 
\[0<\|\lambda\|\le\|\nabla\hat{H}(x)\|<\frac{1}{2M}\sqrt{\frac{d(\varepsilon_1,\varepsilon_2)}{\sup_{y}\|\text{Hess}\hat{H}(y)\|}},\]then if equation \eqref{lambda} holds, $x=g(\lambda)$. Since $x-\hat{x}_-=g(\lambda)-g(0)$, 
\[\|x-\hat{x}_-\|\le \|\lambda\|\max_{\|\lambda-\lambda_0\|<\delta_1}\|\partial_\lambda g(\lambda)\|\le 2\|\lambda\|M:=\epsilon.\]
In particular, $x$ is $\epsilon$-close to $\hat{x}_-$, and moreover $|\hat{H}(x)-\hat{H}(\hat{x}_-)|\le\epsilon^2\sup_{y}\|\text{Hess}\hat{H}(y)\|$. This ensures that, in the $\delta$-neighbourhood, 
\[\|\nabla\hat{H}(x)\|>\frac{1}{2M}\sqrt{\frac{d(\varepsilon_1,\varepsilon_2)}{\sup_{y}\|\text{Hess}\hat{H}(y)\|}}.\]
Considering $\hat{x}_+=(\hat\varphi_0^+,I)$, since $Kd(\varepsilon_1,\varepsilon_2)<|\hat{h}_+-\hat h_-|<\varepsilon_1^{|k_1|/3}\varepsilon_2^{|k_2|/3}$, then in a $\delta$-neighbourhood of $\hat{x}_+$,
\[\|\nabla\hat{H}(x)\|>\frac{1}{2M}\sqrt{\frac{|\hat h_+-\hat{h}_-|-d(\varepsilon_1,\varepsilon_2)}{\sup_{y}\|\text{Hess}\hat{H}(y)\|}}>\frac{1}{2M}\sqrt{\frac{d(\varepsilon_1,\varepsilon_2)}{\sup_{y}\|\text{Hess}\hat{H}(y)\|}}.\]
\textit{Case $2.$} Now we need to bound $\|\nabla\hat{H}\|$ outside the $\delta$-neighbourhood of the hyperbolic points. 
In order to do that, let us study
\[\partial_{\hat{I}}\hat{H}(\hat{\varphi},\hat{I})=\partial_{\hat{I}}h(\hat{\varphi},\hat{I})+\partial_{\hat{I}}Z(\hat{\varphi},\hat{I})+\partial_{\hat{I}}g_{res}(\hat{\varphi},\hat{I}).\]
Notice that, from the proof of Lemma \ref{hypclose}, 
 \[\|\partial_{\hat{I}}(\hat{H}-H_0)(\hat{\varphi},\hat{I})\|\sim |\hat{I}|^2(\varepsilon_1+\varepsilon_2)^2\]
\[|\partial_{\hat{I}}\hat{H}(\hat{\varphi},\hat{I})|\ge \left|K_1+\frac{K_3}{2}\hat
I^2\right|-|\hat{I}|^2(\varepsilon_1+\varepsilon_2)^2\ge\left|K_1+\frac{K_3}{2}\hat
I^2\right|-(\varepsilon_1+\varepsilon_2)^2\varepsilon_1^{2|k_1|/3}\varepsilon_2^{2|k_2|/3}.\]
Assuming 
\[|\partial_{\hat{I}}\hat{H}(\hat{\varphi},\hat{I})|<(\varepsilon_1+\varepsilon_2)^2\varepsilon_1^{2|k_1|/3}\varepsilon_2^{2|k_2|/3},\]
then 
\[\left|K_1+\frac{K_3}{2}\hat
I^2\right|<2(\varepsilon_1+\varepsilon_2)^2\varepsilon_1^{2|k_1|/3}\varepsilon_2^{2|k_2|/3}.\]
Since \[K_1+\frac{K_3}{2}
I_\pm^2=0,\]
\[\left|\hat
I^2 - I_+^2\right|<4(\varepsilon_1+\varepsilon_2)^2\varepsilon_1^{2|k_1|/3}\varepsilon_2^{2|k_2|/3}/K_3\]

\[\implies \left|(\hat
I - I_+)(\hat{I}+I_+)\right|<4(\varepsilon_1+\varepsilon_2)^2\varepsilon_1^{2|k_1|/3}\varepsilon_2^{2|k_2|/3}/K_3\]
If $\hat{I}>0$, we get
\[\left|(\hat
I - I_+)\right|<4(\varepsilon_1+\varepsilon_2)^2\varepsilon_1^{2|k_1|/3}\varepsilon_2^{2|k_2|/3}/(\sqrt{-2K_1K_3}) < \delta\] 
We now aim to show that $(\varphi,\hat{I})$, with $\hat{I}$ satisfying the above inequality and $\varphi$ $\delta$-close to $k\pi$, cannot belong to $\hat{H}^{-1}(h_0)$, away from hyperbolic points.\\

Notice that $\partial_{\hat I\hat I}\hat{H}\sim K_3\hat{I}.$ Then if $\hat{I}>I_+/2$, for some constant $c>0$, 
\[\partial_{\hat I\hat I}\hat{H}\ge cK_3I_+\]
because the ratio between $\partial^2_{\hat I \hat I}(\hat{H}-H_0)$ and $K_3\hat{I}$ is very small for $|\hat{I}|\le \varepsilon_1^{|k_1|/3}\varepsilon_2^{|k_2|/3}$. In particular, we can bound the energy at hyperbolic and elliptic points, respectively,
\[\partial_{\hat I \hat I}^2\hat{H}(\pi,\hat I)\ge cK_3 I_+\]
\[\hat{H}(\pi,I_+/2)-\hat{H}(\pi,I_+)\le \hat H(\pi, I_-)-\hat H(\pi, I_+).\]
Since by Taylor expansion $\hat{H}(\pi,I_+/2)-\hat{H}(\pi,I_+)\ge cK_3 I_+^3/8$, the same bound holds for 
\[\hat{H}(\pi,I_-)-\hat{H}(\pi,I_+)\ge cK_3 I_+^3/8,\]
\[\hat{h}_--\hat{H}(\pi,I_+)\ge cK_3 I_+^3/8\]
\[|\hat{h}_--h_0|\le |\hat{h}_--\hat h_+|\qquad |\hat{h}_+-h_0|\le |\hat{h}_--\hat h_+|.\]
Assuming \[|\hat{h}_--\hat h_+|<cK_3\frac{I_+^3}{16},\]
\[|h_0-\hat{H}(\pi, I_+)|\ge |\hat{H}(\pi, I_+)-\hat h_-|-|h_0-\hat{h}_-|\ge cK_3\frac{I_+^3}{16}.\]
Now, if by contradiction $|\partial_{\hat I}\hat{H}(\pi, \hat I)|:=\mu<<1$, since $\partial_{\hat I \hat I}^2\hat{H}\ge cK_3I_+$, \[|I_+-\hat I|<\frac{\mu}{cK_3 I_+},\] 
and in particular
\[|\hat{H}(\pi,\hat{I})-\hat{H}(\pi, I_+)|\le \partial_{\hat I \hat I}^2\hat{H}(\pi, I)\frac{\mu^2}{(cK_3 I_+)^2}\le \bar{c}K_3 I\frac{\mu^2}{(cK_3 I_+)^2}. \]
Since 
\[|h_0-\hat{H}(\pi, I_+)|\ge cK_3\frac{I_+^3}{16}, \]
if $(\pi, I)\in\hat H^{-1}(h_0)$, we need
\[cK_3\frac{I_+^3}{16}\le \bar{c}K_3 I\frac{\mu^2}{(cK_3 I_+)^2}.\]
Assuming
\[\mu<C I_+^{5/2}K_3,\] 
for some constant $C$, we get the contradiction.\\
\end{proof}

\subsection{Action-angle coordinates for $\hat{H}$}\label{oddAA} In this section, we define the action-angle coordinate change in a suitable neighbourhood of $\hat{H}^{-1}(h_0)$. Our aim is to construct a map \[F:(J_1,J_2, \alpha_1,\alpha_2)\to(\hat{I},\hat T; \hat \varphi,\hat{t})\]
such that $\hat{T}=J_2$ and $\hat{H}=\hat{H}(J_1,J_2)$. In particular $\alpha_2=\alpha_2(\hat{\varphi},\hat{t}, \hat{I},\hat{T})$, and we choose $(\varphi_0,t_0,I_0,0)$ as the base point for our coordinate change. In action-angle coordinates, it corresponds to $(\alpha_{1,0},\alpha_{2,0},0,0)$. Since $\hat{H}$ does not depend on $\hat{t}$, 
\[\alpha_{2,0}=\alpha_2(\varphi_0,0,I_0,0)+t_0.\]

Consider $r>0$, as in Lemma \ref{nf}, and let $M:=|k_1|+|k_2|+|l_1|+|l_2|$, where $l_i$, $i=1,2$, are defined by the $\hat{\Phi}$ coordinate change in Section \ref{sfaa}, $\rho:=r/(2M)$, and
\[C:= \max_{V_{\rho,1/6}}\bigr\{\hat{H}(\hat{\varphi};\hat{I},\hat{T}),1\bigl\}.\]
Finally, we denote $\mathcal{T}$ as the period of $\hat{H}^{-1}(h_0)$. Notice that $\rho<1, C\ge1,\mathcal{T}>1$ and \[w(\alpha_{1,0}):=\|(\partial_{\hat{\varphi}}\hat{H}(\varphi_0,I_0),\partial_{\hat{I}}\hat{H}(\varphi_0,I_0))\|<1.\] Then, as in \cite{KKP}[Theorem $8.1$], the following Lemma holds.
\begin{lemma}
    Let $\alpha_{1,0}\in\mathbb{R}$, $\alpha_{2,0}\in \mathbb{R}$. Then there exist $D_j>0$, $j=1,2,3$, constants such that if $\mathcal{T}>D_{1}\rho^2/C$, then $\hat{\varphi},\hat{t}, \hat{I}$, and $\hat{T}$ are analytic functions of $\alpha_1,\alpha_2, J_1$, and $J_2$ on 
    \[\|(\alpha_1,\alpha_2,J_1,J_2)-(\alpha_{1,0}, \alpha_{2,0},0,0)\|\le D_2 \frac{ w(\alpha_{1,0})^4 w_{min}^2\rho^{11}}{\mathcal{T}^2C^8}
    ,\] with
    \[\|(\hat{\varphi},\hat{t},\hat{I})-(\varphi_0,t_0,I_0)\|\le D_3 \frac{w(\alpha_{1,0})^2\rho^3}{C^2}
    ,\]
    \[J_2=\hat{T},\]
    where $w_{min}=\min_{\alpha_{1,0}\in\mathbb{R}}w(\alpha_{1,0})$.
\end{lemma}
The proof of this Lemma can be found in \cite{KKP}[Section $8$ and Appendix B].\\


We define
\begin{equation}\label{b}
     b:=D_2 \frac{ w_{min}^6\rho^{11}}{\mathcal{T}^2C^8}.
\end{equation}
\noindent Denoting $J_1=J$, in the given neighbourhood of $\hat{H}^{-1}(h_0)$, we can now express $\hat{H}$ in action-angle coordinates, $\hat{H}(\alpha_1,\alpha_2;J,\hat{T})$. In particular, we can compute the derivative of $\hat{H}$ in the second action variable at the hyperbolic point $\hat{x}_0^-$, $\partial_{\hat{T}}\hat{H}(\hat{x}_0^-)$. Since by Remark \ref{dTH}, if $\partial_{\hat{I}}\hat{H}(\hat{x})=0$, 
\[\partial_{\hat{T}}\hat{H}(\hat{x})=\frac{a_1a_2(c_1-c_2)}{k_1a_1+k_2a_2},\]
we get \begin{equation}\partial_{\hat{T}}\hat{H}(\hat{x}_0^-)\ne0.\end{equation}

\subsection{Isoenergetic KAM}\label{oddIK} In order to conclude the proof of Theorem \ref{odd}, we aim to apply the isoenergetic KAM Theorem, and in particular to verify isoenergetic non-degeneracy, that is
\[\det\begin{pmatrix}
    \hat H_{JJ} & \hat H_{J\hat{T}} & \hat H_J\\
    \hat H_{\hat TJ} & \hat H_{\hat T\hat{T}} & \hat H_{\hat{T}}\\
   \hat H_J & \hat H_{\hat{T}} &0
\end{pmatrix}(x)\ne 0\iff J_{\hat T\hat T}(x)\ne0\]
for $x\in \hat{H}^{-1}(h_0)$. By Lemma $9.1$ in \cite{KKP}, 
\[Q(\hat H):=-\nabla \hat H\, \nabla^2\hat H(\nabla \hat H)^T+(\nabla \hat H)^\perp \nabla^2\hat H((\nabla \hat H)^\perp)^T,\]
\begin{equation}\label{JTT}
    J_{\hat{T}\hat{T}}=\int_0^\mathcal{T}-\hat{H}_{\hat{T}\hat{T}}+\frac{2\nabla_1\hat{H}_{\hat{T}}(\nabla \hat{H})^T\hat{H}_{\hat{T}}}{w(t)^2}+\frac{(\hat{H}_{\hat{T}})^2}{w(t)^4}Q(\hat H)\, dt.
\end{equation}
Recall that $|h_0-\hat h_-|\le d(\varepsilon_1,\varepsilon_2)$, which also means that $\|x-\hat{x}_-\|\le d(\varepsilon_1,\varepsilon_2)$ for some $x\in \hat{H}^{-1}(h_0)$. From Section \ref{est}, assuming $d(\varepsilon_1,\varepsilon_2)$ is small enough, the only substantial contribution to the integral \eqref{JTT} will be given by the neighbourhood of the hyperbolic point $\hat{x}_-$. 

In particular, choosing $M>>1$ 
\begin{equation}
d(\varepsilon_1,\varepsilon_2)\le|\hat{h}_+-\hat{h}_-|^M
\end{equation}
Proposition $9.1$ in \cite{KKP} holds, and gives the following expression for $J_{\hat{T}\hat{T}}$
\begin{equation}
J_{\hat{T}\hat{T}}=\frac{\hat{H}_{\hat{T}}^2(\hat{x}_+)(2+err_+)}{|\xi_-|(\hat{h}_+-h_0)}-\frac{\hat{H}_{\hat{T}}^2(\hat{x}_-)(2+err_-)}{|\xi_-|(h_0-\hat{h}_-)},
\end{equation}
where $|err_\pm|<|\hat{h}_+-\hat{h}_-|^{\bar{M}}$, for some $1<<\bar{M}<M$,
 and $\xi_\pm=\det Hess\hat{H}(\hat{x}_\pm)$. Since $|h_--h_0|<<|h_+-h_0|$, then 
\begin{equation}\label{JTTexpr}
|J_{\hat T\hat T}(x)|\sim\frac{\hat{H}_{\hat{T}}^2(\hat{x}_-)(2+err_-)}{|\xi_-|(h_0-\hat{h}_-)} \ne0,    
\end{equation}
and isoenergetic non-degeneracy holds. In order to apply the isoenergetic KAM Theorem \cite[Theorem $E$]{DG}, we need to prove the following technical lemma. 
\begin{lemma}\label{1-1}
   Consider $h(I_1,I_2)$ an analytic hamiltonian on $\mathcal{U}$, a complex neighbourhood of $I^*\in\mathbb{R}^2$ of radius $r>0$. Suppose $h$ to be $\mu$-isoenergetic non degenerate at $I^*$, that is $\omega(I^*)=\nabla h(I^*)$ non vanishing and
   \begin{equation}
       \bigg|\frac{\partial\omega}{\partial I}(I^*)v+\lambda\omega(I^*)\bigg|\ge \mu\|v\|,\quad \forall v\in\left \langle \omega(I^*) \right \rangle^\perp\setminus\{0\},\quad \forall\lambda\in\mathbb{R}.
   \end{equation}
   Moreover, assume
   \begin{enumerate}
       \item $\sup_{I\in\mathcal{U}}|h(I)|\le K$ for some constant $K>0$;
       \item  $\omega_2(I):=\partial h/\partial I_2 (I)$ such that $\inf_{I\in\mathcal{U}}|\omega_2(I)|\ge l$.
   \end{enumerate}
   Then, given a constant $a>0$, the map
   \begin{equation}
       \Omega_{\omega,h,a}(I):=\left(\frac{\omega_1(I)}{\omega_2(I)},ah(I)\right)
   \end{equation}
   is one-to-one on the real neighbourhood of $I^*$, $B_{\nu}(I^*)$, with $\nu=\frac{r}{4\bar{M}^2L^2C}$, where $C>0$ is a constant and $\bar M,L$ are polynomial expressions of $K$ and $l$.
\end{lemma}
\begin{proof}
    The proof is based on Implicit Function Theorem. 

    Consider the function 
    \[F(I,\lambda):= \Omega_{\omega,h,a}(I)-\lambda, \qquad \lambda\in\mathbb{R}^2,\]
    and let $I_0=I^*$, $\lambda_0:=\Omega_{\omega,h,a}(I_0)$. The derivative of $F$ in $I$ is 
    \[\nabla_I F(I,\lambda)=\nabla_I\Omega_{\omega,h,a}(I)=\begin{pmatrix}
        \frac{h_{11}\omega_2-h_{12}\omega_1}{\omega_2^2} & a\omega_1\\
        \frac{h_{12}\omega_2-h_{22}\omega_1}{\omega_2^2} & a\omega_2
    \end{pmatrix}(I).\]
    Its bound on $\mathcal{U}/2$ is given by
    \[\|\nabla_I F(I,\lambda)\|_{\mathcal{U}/2}\le\max\biggl\{\frac{8cK^2}{r^3l^2}, \frac{2aK}{r} \biggr\}:=L,\]
    where $K$ and $c$ come from Cauchy estimates on $\mathcal{U}/2$, 
    \[\|h_{ij}\|\le\frac{c K}{(r/2)^2},\qquad \|\omega_i\|\le \frac{K}{(r/2)}, \qquad K,c>0.\]
    Moreover, the determinant of $\nabla_I F(I_0,\lambda_0)$ is 
    \[\det\begin{pmatrix}
        \frac{h_{11}\omega_2-h_{12}\omega_1}{\omega_2^2} & a\omega_1\\
        \frac{h_{12}\omega_2-h_{22}\omega_1}{\omega_2^2} & a\omega_2
    \end{pmatrix}(I_0)=-\frac{a}{\omega_2^2}\det \begin{pmatrix}
        h_{11} & h_{12} &\omega_1\\
        h_{12} & h_{22} &\omega_2\\
        \omega_1 &\omega_2 &0 \end{pmatrix}(I_0):= \det A(I_0)\]
        \[| \det A(I_0)|\ge\frac{al r^2\mu}{4K^2}\ne 0 \]
        by $\mu$-isoenergetic non degeneracy.
    In particular, 
    \[\|\nabla_I F(I_0,\lambda_0)^{-1}\|\le \frac{ 4K^2L }{alr^2\mu}:=\bar M.\]
    Consider $\delta>0$ such that 
      \[\sup_{(x,\lambda)\in V_\delta}\|\mathbb{1}-(\nabla_I F(I_0,\lambda_0))^{-1}\nabla_I F(I,\lambda)\|\le\frac{1}{2},\]
    \[\|\nabla_I F(I_0,\lambda_0)^{-1}\|\|\nabla_I F(I_0,\lambda_0)-\nabla_I F(I,\lambda)\|\le\|\nabla_I F(I_0,\lambda_0)^{-1}\|\|I-I_0\|\|\text{Hess}_{I} F(\bar{I},\bar{\lambda})\|\le \delta \bar M  \|\text{Hess}_{I} F(\bar{I},\bar{\lambda})\|\le \frac{1}{2},\]
    for some point $(\bar{I},\bar{\lambda})$. Since again by Cauchy estimate on $\nabla_IF$ in $\mathcal{U}/4$
    \[\|\text{Hess}_{I}(I,\lambda)\|\le \frac{CL}{r},\quad C>0,\] we can set 
    \[ \delta \bar M  \|\text{Hess}_{I} F(\bar{I},\bar{\lambda})\|\le \delta \bar M\frac{CL}{r} \le\frac{1}{2},\]
    \[\delta\le\frac{r}{2\bar MCL}.\]
    Let us choose 
    \[ \delta :=\frac{r}{2\bar MCL}.\]
    Since $B_\delta:=\sup_{(x,\lambda)\in V_\delta}\|\nabla_\lambda F(x,\lambda)\|=1$, we set
    \[\delta_1:=(2\bar MB_\delta)^{-1}\delta=\frac{r}{4\bar M^2CL}=\frac{r^3(al\mu)^2}{16CK^4L^3}.\]
    Given $0<\nu\le\delta$ and $I\in B_\nu(I_0)$, 
\[\|\Omega_{\omega,h,a}(I)-\Omega_{\omega,h,a}(I_0)\|\le\|I-I_0\|\|\partial_I F(\bar{I},\bar{\lambda})\|\le \nu L.\]
Setting 
\[\nu\le\frac{r}{4\bar M^2L^2C},\]
$\Omega_{\omega,h,a}$ is one-to-one on $B_\nu(I_0)$.    
\end{proof}
Now, since $\Omega_{\omega,h,a}$ is one-to-one in the given neighbourhood $\mathcal{G}:=B_\nu(0,0)$ (since $J=0,\hat{T}=0$ is the base point for action-angle), we can apply the isoenergetic KAM Theorem \cite[Theorem $E$]{DG}, and get the following proposition.
\begin{proposition}\label{oddKAM}
Let $\bar\rho=(\rho_1,\rho_2):=(b/3,b/3)$, where $b$ is given by \eqref{b}. Then, for $\varepsilon_1,\varepsilon_2$ small enough, $\mathcal{H}=\hat{H}(J,\hat{T})+R(\alpha_1,\alpha_2,J,\hat{T})$ admits an invariant torus on $\mathbb{T}^2\times B_{\bar\rho}(0,0)$.
\end{proposition}
\begin{proof} In order to prove the Proposition, it is sufficient to verify the hypotheses of the isoenergetic KAM Theorem \cite[Theorem $E$]{DG}.

Let $\mathcal{G}:=B_\nu(0,0)\subset\mathbb{R}^2$, with $\nu>0$ given by Lemma \ref{1-1}. Moreover, by such a choice, given $a>0$, $\Omega_{\omega,h,a}$ is one-to-one in $B_\nu(0,0)$. Notice also that $\mathcal{H}=\hat{H}(J,\hat{T})+R(\alpha_1,\alpha_2,J,\hat{T})$ is real analytic on the complex neighbourhood $\mathcal{D}_\rho(\mathcal{G})\subset\mathbb{C}^4$. Given $\omega=\nabla \hat{H}$, $\omega$ and $\hat{H}$ satisfy inequalities:
\begin{itemize}
    \item[$(i)$] from Lemma \ref{nf}, and boundedness of the integrable $h$ on the normal form domain, \[\sup_{(J,\hat{T})\in B_{\nu+b/2}(0,0)}|\hat{H}(J,\hat{T})|\le \|h+Z+g_{res}\|_{V_{r/2}}=:K;\] 
    \item[$(ii)$] given $\omega_2:=\partial \hat{H}/\partial\hat{T}$,
    \[\inf_{I\in\mathcal{G}}|\omega_2(I)|\ge\biggl|\frac{a_1a_2(c_1-c_2)}{2(k_1a_1+k_2a_2)}\biggr|:=l,\] 
    provided $\varepsilon_1,\varepsilon_2$ small enough so that $|\partial_{\hat{I}}\hat{H}|<\biggl|\frac{a_1a_2(c_1-c_2)}{2(l_1a_1+l_2a_2)}\biggr|$, by Remark \eqref{dTH};
    \item[$(iii)$] by Cauchy estimates on $B_{\nu+b/2}(0,0)$,
    \[\|\omega\|_{\mathcal{G}}\le \frac{2K}{b}:=L,\qquad and \qquad \|\text{Hess}\hat{H}\|_{\mathcal{G},\rho_2}\le\frac{CK}{b^2}:= M,\]
    for some coefficient $C>0$.
\end{itemize}
    Notice also that, since $|h-\hat h_-|\le d(\varepsilon_1,\varepsilon_2)$ given in Lemma \ref{1-1}, by equation \eqref{JTTexpr}, $|J_{\hat{T}\hat{T}}|>1$. From $J_H=1/\mathcal{T}$, where $\mathcal{T}$ is the period of $\hat{\varphi}$, \cite[Appendix $B.1$]{KKP} gives
    \[\det\begin{pmatrix}
    \hat H_{JJ} & \hat H_{J\hat{T}} & \hat H_J\\
    \hat H_{\hat TJ} & \hat H_{\hat T\hat{T}} & \hat H_{\hat{T}}\\
   \hat H_J & \hat H_{\hat{T}} &0
\end{pmatrix}(x)= \frac{J_{\hat T\hat T}(x)}{(J_H(x))^3}=:L\mu\ge1,\]
    and $\omega$ is $\mu$-isoenergetically non degenerate on $\mathcal{G}$. \\
    Given a set $F$ and a positive real number $\bar b$, let us define the following operation
    \[F-\bar b:=\{x\in F: B_{\bar b}(x)\subset F\},\]
    where $B_{\bar b}(x)$ is the closed ball of radius $\bar b$ centred at $x$. Setting \[a=16M/l^2,\] 
    we can show that $F=\Omega_{\omega,\hat H,a}(\mathcal{G})$ is a $1$-set, that is 
    \[\text{mes}[(F-b_1)\setminus(F-b_2)]\le b_2-b_1\qquad\forall0<b_1<b_2, \]
    see the definition of $D$-set in\cite[Section $4.4$]{DG}. In fact, given $F(I, \lambda)$ defined as in Lemma \ref{1-1}, up to rescaling $\nu>0$ such that
    \[\nu<\frac{r}{\bar MCL},\]
    where $\bar M, C$ and $r$ are given in the proof of the Lemma, the matrix
    \[\mathbb{1}-(I-I_0)\cdot\nabla_IF(I,\lambda)^{-1}\text{Hess}_{I}F(I,\lambda)\]
    is positive definite, and Proposition $1.3$ in \cite{ZG} guarantees that $F$ is a convex set. This ensures that, given $b>0$, $F-b\subset F,$ is also a convex set. Then the length of the boundary of $F-b$ is smaller than the length of $\partial F$, and by the coarea formula we get 
    \[\text{mes}[(F-b_1)\setminus(F-b_2)]=\int_{b_1}^{b_2}\text{length}(\partial(F-b))db\le b_2-b_1.\]\\
    Let $\tau>1,\gamma>0$ and $0<\delta<1$. Then 
    \[\epsilon:=\|R\|_{\mathcal{G},\rho}\le \frac{\delta^2l^6\mu^2\hat{\rho}^{2\tau+2}}{2^{4\tau+32}L^6M^3}\gamma^2,\qquad \gamma\le\min\biggl\lbrace\frac{8LM\rho_2}{\delta l\hat{\rho}^{\tau+1}},l\biggr\rbrace,\]
    where $\hat\rho:=\min\{\delta\rho_1/12(\tau+2),1\}$. Notice that, up to a small enough choice of $\gamma$, the estimate on $\|R\|_{\mathcal{G},\rho}$ is guaranteed by the fact that the remainder $R$ is exponentially small, see Lemma \ref{nf}.\\
    Defining the set 
    \[\hat{G}=\hat{G}_\gamma:=\biggl\lbrace (J,\hat{T})\in\mathcal{G}-\frac{2\gamma}{\mu}:\omega(J,\hat{T}) \text{ is }\tau,\gamma-Diophantine \biggr\rbrace.\]
Then on $W_{\rho_1/4}(\mathbb{T}^2)\times\hat{G}$, Theorem $E$ in \cite{DG} applies. Moreover, 
\[\text{mes}[(\mathbb{T}^2\times\mathcal{G})\setminus(\mathbb{T}^2\times\hat G)]\le\bar C\gamma,\]
where $\bar C$ is a constant depending polynomially on $\text{diam}F,\hat{\rho},D,M,L,l,\mu$, see \cite[Formula $(81)$]{DG}. Then for small enough $\gamma$, polynomial in $\varepsilon_1,\varepsilon_2$, the set $\hat{G}$ is non empty, and this guarantees the existence of an invariant tori for $\mathcal{H}$ on $\mathcal{D}_\rho(\mathcal{G})$. 
 \end{proof}
\subsection{Example: $(2,1)$ resonance}
The condition $G_k(0)\ne0$ is crucial to prove the existence of meanders for odd resonances. In this section, we discuss it for $(2,1)$-resonance.\\ 

Suppose $\tilde H(\tilde{\varphi},\tilde{t};\tilde{I},\tilde{T})=h(\tilde{I},\tilde{T})+\varepsilon_1f(\tilde{\varphi},\tilde{t};\tilde{I},\tilde{T})$ satisfies
\[\omega\cdot(2,1)=p(\varepsilon_1,\varepsilon_2)\]
where $\omega:=\nabla h(0,0)$ and $p(\varepsilon_1,\varepsilon_2)\in\mathcal{F}$, as defined in Theorem \ref{odd}. Applying Normal Form Lemma, as explained in the previous section, we get 
\[\tilde H\circ\Psi(\tilde{\varphi},\tilde{t};\tilde{I},\tilde{T})=h(\tilde{I},\tilde{T})+Z(\tilde{I},\tilde{T})+g_{res}(\tilde{\varphi},\tilde{t};\tilde{I},\tilde{T})+R(\tilde{\varphi},\tilde{t};\tilde{I},\tilde{T})\]
where the leading term in $Z$ is
\[Z_0(\tilde{I},\tilde{T})=\sech^4{(a_1\tilde{I}+a_2\tilde{T})}\tanh{(a_1\tilde{I}+a_2\tilde{T})}\left(\frac{a_1\varepsilon_1^2}{\omega_1(\tilde{I},\tilde{T})}+\frac{a_2\varepsilon_2^2}{\omega_2(\tilde{I},\tilde{T})}\right)\]
and $\|g_{res}\|_{r/2,s/6}=O(\varepsilon_1^2\varepsilon_2)$. By closeness to the resonance, we can introduce the slow-fast action-angle coordinate change:
\[(\tilde{\varphi},\tilde{t};\tilde{I},\tilde{T})\mapsto(\hat{\varphi},\hat{t};\hat{I},\hat{T})\]
with $\hat{\varphi}:=2\tilde{\varphi}+\tilde{t}$ and $\hat{I}=\tilde{I}-\tilde{T}$.\\
Since we are interested in the behaviour of $\tilde H$ close to $(\tilde{I},\tilde{T})=(0,0)$, that is $(\hat{I}, \hat{T})=(0,0)$, as in Section \ref{H0odd}, we consider the approximate Hamiltonian
\begin{equation}\label{H0(2,1)}
 H_0(\hat{\varphi},\hat{I}):=K_1\hat{I}+\frac{K_3}{6}\hat{I}^3+G_k(\hat{I})\cos{\hat\varphi} 
\end{equation}
with $K_1,K_3$ given by
\begin{align}
    K_1&:=\partial_{\hat{I}}[h+Z]_{(0,0)}=p(\varepsilon_1,\varepsilon_2)-(2a_1+a_2)\left(\frac{\varepsilon_1^2}{c_1+1}+\frac{\varepsilon_2^2}{c_2+1}\right)+\partial_{\hat I}Z^*(0,0)\\
    K_3&:=\partial^3_{\hat{I}}h_{(0,0)}=2(2a_1+a_2)^3.
\end{align}
Choosing $p(\varepsilon_1,\varepsilon_2)\in\mathcal{F}$ to be
\begin{equation}
p(\varepsilon_1,\varepsilon_2):=\frac{2a_1+a_2}{c_2+1}\varepsilon_2^2,
\end{equation}
and computing the corresponding Poisson brackets, we can see that
\begin{equation}\label{Gk021}
G_k(0)\sim \frac{(a_1^2 (1 + c_1)^2 c_2 + a_2^2 c_1 (1 + c_2)^2 - a_1 a_2 (1 + c_1) (1 + c_2) (3 + c_1 + c_2)) \varepsilon_1^2 \varepsilon_2}{6 a_1 a_2 (1 + 
   c_1)^3 (1 + c_2)^2}\end{equation}
and, in particular, $G_k(0)\ne0$. Moreover, Theorem \ref{odd}, applies. 
\section{Even Resonances}\label{S-Even}
Consider now the even resonance case, that is 
\[\omega\cdot(k_1,k_2)=p(\varepsilon_1,\varepsilon_2)\]
for some $(k_1,k_2)\in\mathbb{Z}^2$, $k_1+k_2=2n$ for some $n\in\mathbb{Z}\setminus\{0\}$, and $\|p(\varepsilon_1,\varepsilon_2)\|<r^{1/2}$, where $r$ defines the width of the normal form domain. In this case, the role of symmetries is crucial and leads to the following result.
\begin{theorem}\label{even}  Suppose $\tilde H$ to be close to an even resonance $(k_1,k_2)$ in $(\tilde I,\tilde T)=(0,0)$, that is $\omega\cdot(k_1,k_2)=p(\varepsilon_1,\varepsilon_2),$ with $|k_1|+|k_2|=2n$, for some $n\in\mathbb{N}_{>0}$. Moreover, we assume that $p(\varepsilon_1,\varepsilon_2)$ satisfies  $\|p(\varepsilon_1,\varepsilon_2)\|\le r^{1/2}$, where $V_{r/2,1/6}$ is the normal form domain for $\tilde H$, as in Lemma \ref{nf}. Then $\tilde H$ does not admit $l$-wide meanders, for $l=\exp{(-r^{-1/3})}$.
\end{theorem}
\begin{remark}
    We stress that in the statement of Theorem \ref{even}, the size of $l$ is exponentially small in $\varepsilon_1,\varepsilon_2$.
\end{remark}

From now on, we detect the existence of meanders inside the normal form domain $V_{r/2,1/6}$, and sufficiently away from its boundary. The discussion outside the normal form domain is postponed to Proposition \ref{MC}.

\subsection{Study of $H_0$} After applying Normal form and switching to slow-fast action-angle coordinates, as in the odd resonance case, we study a first approximation of $\tilde H$, that is
\begin{equation}
    H_0(\hat{\varphi},\hat{I})=K_1\hat{I}+\frac{K_3}{6}\hat{I}^3
+G_k(\hat{I})\cos{\hat{\varphi}}.\end{equation}
\begin{remark}\label{rktanh}
    The fundamental difference from the odd resonance case is that, since $G_k(\hat{I})$ comes from an odd number of Poisson brackets involving $\tanh{\hat{I}}$, for every even resonance $(k_1,k_2)\in\mathbb{Z}^2$, 
    \begin{equation}
        G_k(0)=0.
    \end{equation}
    In particular, $G_k(\hat{I})=\tanh\hat{I}\cdot g_k(\hat{I})$, for some function $g_k(\hat{I})$.
\end{remark}
\begin{remark}
Notice that $\{\hat{I}=0\}$ is an invariant set for $H_0$.
\end{remark}
From Remark \ref{rktanh}, we can Taylor expand $G_k(\hat{I})$ in $\hat{I}=0$, and consider the linear approximation
\[G_k(\hat{I})\sim c\hat{I},\] 
for some $c\in\mathbb{R}$. 
\begin{assumption}\label{cne0}
    The non-degeneracy assumption for the detection of wide meanders for even resonances is
    \[c\ne0.\]
\end{assumption}
Let us now study
\begin{equation}
H_0(\hat{\varphi},\hat{I})=K_1\hat{I}+\frac{K_3}{6}\hat{I}^3+c\hat{I}\cos{\hat{\varphi}}.
\end{equation}
The equilibria of $H_0$ are given by
\[\begin{cases}
     K_1+\frac{K_3}{2}\hat{I}^2+c\cos{\hat{\varphi}}=0\\
     c\hat{I}\sin{\hat{\varphi}}=0
 \end{cases}\]
that gives the following fixed points:\begin{enumerate}
    \item $(\hat{\varphi}, \hat{I})=(\pm\arccos{(-K_1/c)},0)$;
    \item $(\hat{\varphi}, \hat{I})=(2k\pi, \hat{I}^\pm_e)$, where $\hat{I}_e^\pm=\pm\sqrt{-2(K_1+ c)/K_3}$;
    \item $(\hat{\varphi}, \hat{I})=((2k+1)\pi, \hat{I}^\pm_o)$, where $\hat{I}_o^\pm=\pm\sqrt{-2(K_1-c)/K_3}$.
\end{enumerate} 
Suppose $c>0$. Since 
\[\text{Hess} H_0(\hat{\varphi},\hat{I})=\begin{pmatrix}
K_3\hat{I} & -c\sin{\hat{\varphi}}\\
-c\sin{\hat{\varphi}} & -c\hat{I}\cos{\hat{\varphi}}
\end{pmatrix},\]
\begin{enumerate}
    \item if $K_1\in(-c,c)$,  $(\hat{\varphi}, \hat{I})=(\pm\arccos{(-K_1/c)},0)$ are hyperbolic points;
    \item if $K_1<-c$, $(\hat{\varphi}, \hat{I})=(2k\pi, \hat{I}^\pm)$ are hyperbolic points;
    \item if $K_1<c$, $(\hat{\varphi}, \hat{I})=((2k+1)\pi, \hat{I}^\pm)$, are elliptic points.
\end{enumerate}
\begin{remark}\label{rkc}
    If $c<0$, the behaviour is analogous, but $\hat{\varphi}$ is shifted by $\pi$.
\end{remark}
\noindent According to the value of $c>0$, $K_1$, and $K_3$, the possible phase portraits for $H_0$ are the following:\\

   \begin{center}
 \includegraphics[width=0.4\linewidth]{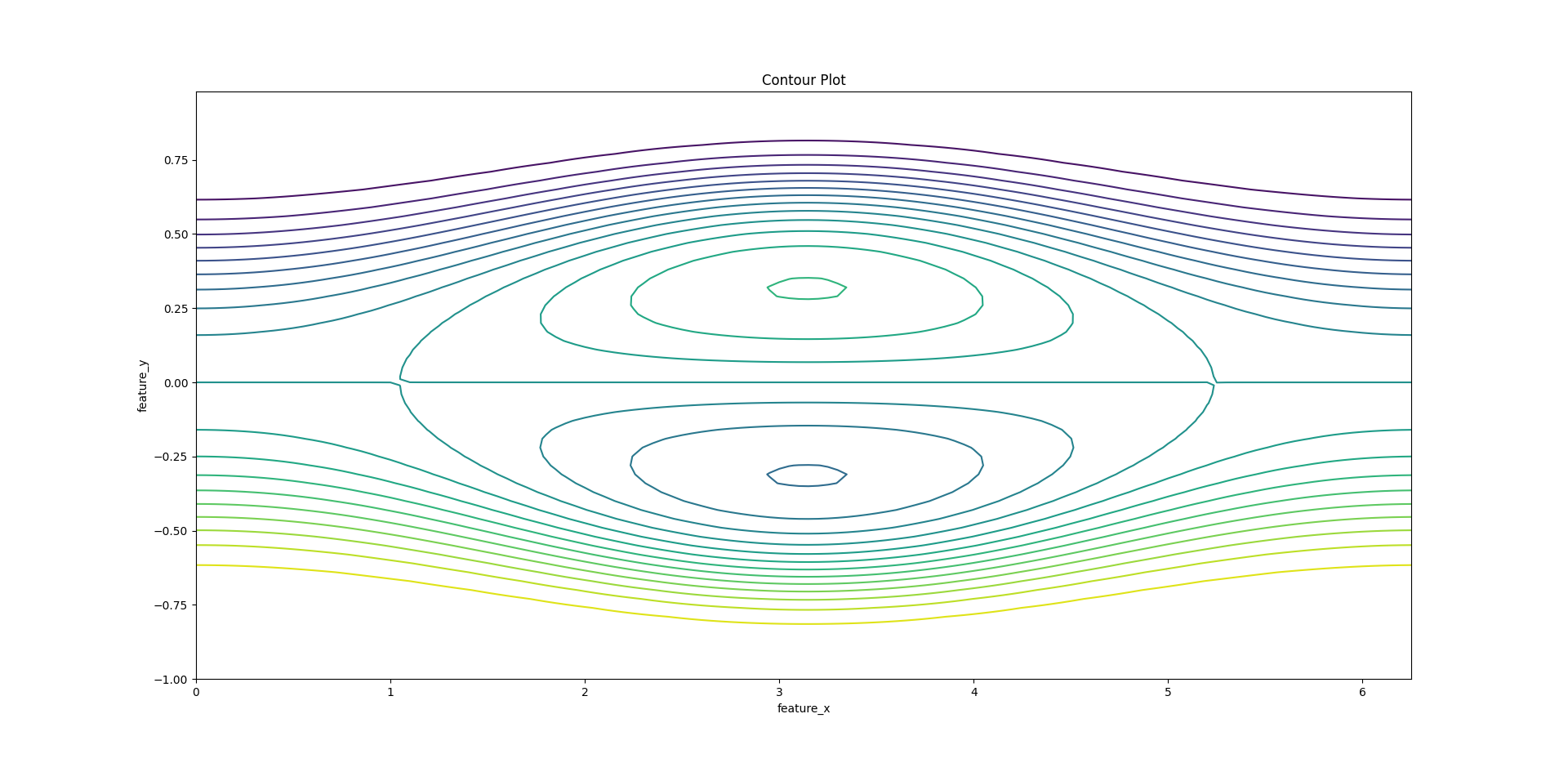}   
 \includegraphics[width=0.4\linewidth]{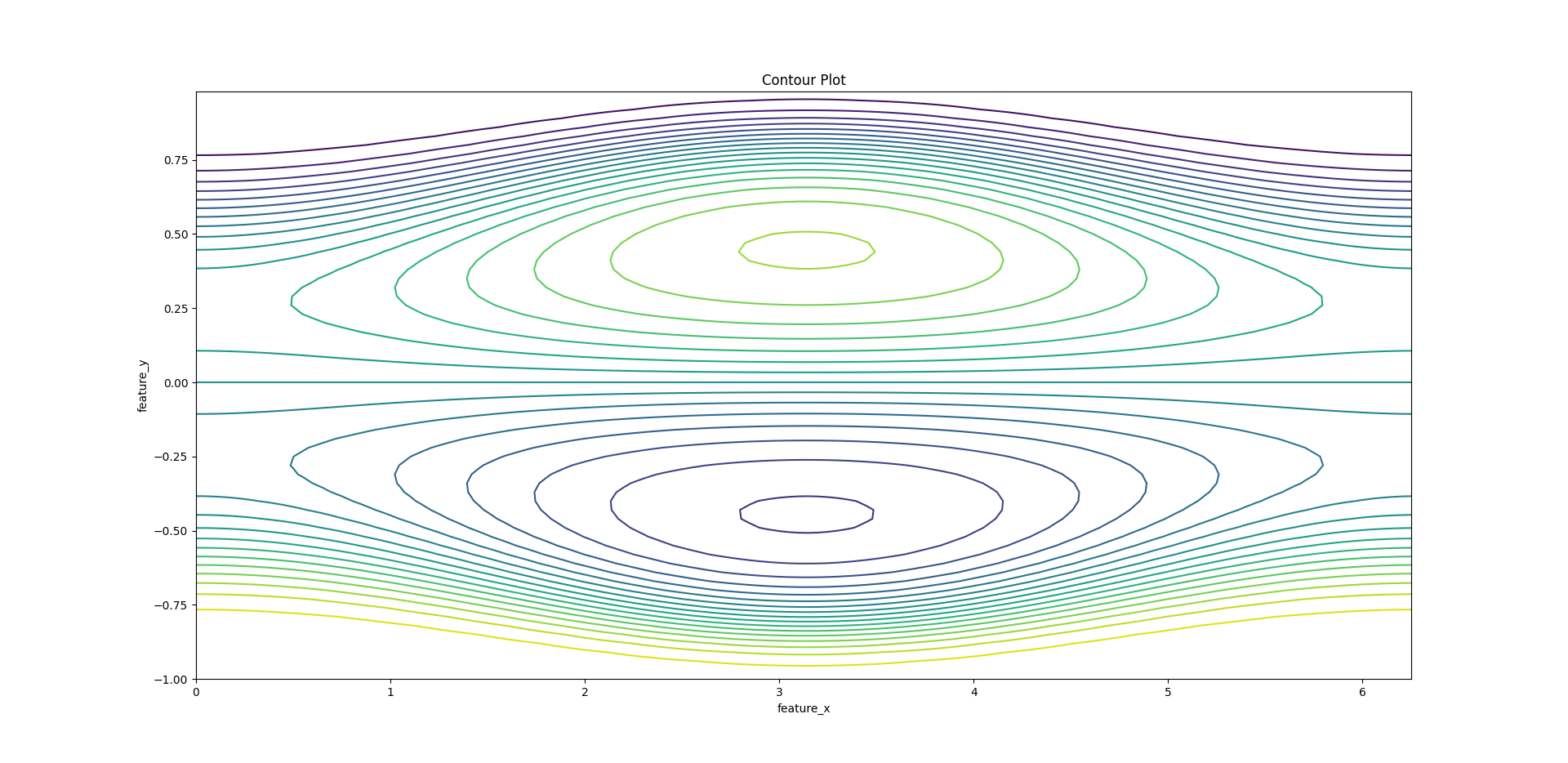}
\end{center}                

In particular, it is not possible to create a saddle reconnection, and meanders for $H_0$ cannot appear. 

\subsection{Study of $\hat{H}$}
As in the odd resonance case, we now study the truncation 
\begin{equation}
    \hat{H}(\hat{\varphi},\hat{I},\hat{T}):=h(\hat{I},\hat{T})+Z(\hat{I},\hat{T})+g_{res}(\hat{\varphi},\hat{I},\hat{T}).
\end{equation}
Notice that $\hat{T}$ is constant along the flow of $\hat{H}$. In particular, we'll write $\hat{H}=\hat{H}(\hat{\varphi},\hat{I})$, assuming $\hat{T}=0$. The following proposition holds. 
 \begin{proposition}\label{noMhatH} Suppose $\tilde H$ to be close to an even resonance. Then the approximate Hamiltonian $\hat{H}$ does not admit meanders.
 \end{proposition}
 \begin{proof} We split the proof into two parts. In the first part, we prove that if there exists a meander $\mathcal{M}$ for $\hat{H}$, it must cross $\{\hat{I}=0\}$. In the second part, we investigate the existence of meanders passing through $\{\hat{I}=0\}$.\\

 \textit{Case $1.$} Suppose by contradiction that there exists a meander $\mathcal{M}$ for $\hat{H}$, such that $\mathcal{M}\cap \{\hat{I}=0\}=\emptyset$. Then by the symmetry properties of $\hat{H}$, $J\mathcal{M}$ is also a meander for $\hat{H}$.\\
 In particular, there exists $\bar{\varphi}\in\mathbb{T}$, such that the vertical line $V_{\bar{\varphi}}$ behaves as follows: \begin{itemize}
         \item[-] $V_{\bar\varphi}\cap\mathcal{M}$ gives three distinct points;
         \item[-]  $V_{\bar\varphi}\cap J\mathcal{M}$ gives three distinct points.
     \end{itemize}
     Since $H$ is odd w.r.t.\ $J$, without loss of generality we can assume
     \begin{itemize}
         \item[-] $V_{\bar\varphi}\cap\mathcal{M}=(\bar{\varphi}, I_j)$ with $I_j>0$, $j=1,2,3$;
         \item[-] $V_{\bar\varphi}\cap\mathcal{M}=(\bar{\varphi}, -I_j)$, $j=1,2,3$.
     \end{itemize}
     The above condition guarantees that $\partial_{\hat{I}}^3\hat{H}$ has at least two zeros. Since $\partial_{\hat{I}}^3\hat{H}>0$ everywhere, we get the contradiction.\\

     \textit{Case $2.$} Suppose by contradiction that there exists a meander $\mathcal{M}$ for $\hat{H}$. We define
     \[P_3:=\{\varphi: \{\varphi=\bar{\varphi}\}\cap \mathcal{M} \text{ has $3$ distintct points}\}\ne \emptyset,\]
     since $\mathcal{M}$ is a meander. Moreover,
     $\inf_{\varphi}P_3:=\varphi''$ is such that $\{\varphi=\varphi''\}\cap \mathcal{M}$ has two intersections. Since $\mathcal{M}$ crosses $\hat{I}=0$, $\mathcal{M}=J\mathcal{M}$, so in particular, the points on $P_3$ are of the form $(\pm\bar{I},\bar{\varphi})$, $(0, \bar{\varphi})$. The invariance of $\hat{I}=0$ then implies that $\inf_{\varphi}P_3$ has one point, providing a contradiction. 
 \end{proof}

\subsection{Isoenergetic non degeneracy of $\hat{H}$}

\begin{remark}\label{RG}
    Notice that, by Proposition \ref{noMhatH}, if $\hat{H}$ admits a non-contractible invariant curve, such a curve satisfies the graph property.
\end{remark}
Given a non-contractible invariant curve $\Gamma$ for $\hat{H}$, we can define \[F:(\hat{\varphi},\hat{t};\hat{I},\hat{T})\to (\alpha_1,\alpha_2;J_1,J_2)\] to be the action-angle coordinate change, defined in a suitable neighbourhood of $ \Gamma$. The second action variable is exactly $\hat{T}$, so we'll denote $(J_1,J_2):=(J,\hat{T})$.\\
We introduce the small parameters $m,\delta>0$, such that
\begin{equation}\label{m}
    \delta:=e^{-Ksm/6}>\|R\|_{r/2,s/6},
\end{equation}
where $K$ and $s$ are defined in Lemma \ref{K-nr}.
\begin{lemma}\label{non-contractible}
    Let $\Gamma$ be a non-contractible invariant curve for $\hat{H}$. Suppose that 
    \begin{itemize}
        \item[$(i)$] $\|\nabla \hat{H}(x)\|>\delta$, for every $x\in\Gamma$;
        \item[$(ii)$] $|\hat I|>\delta$ for some $(\hat{\varphi},\hat{I})\in\Gamma$. 
    \end{itemize}
    Then the isoenergetic non-degeneracy condition holds for $\Gamma$, that is, there exists a coefficient $C>0$ such that
    \[\biggl|\det\begin{pmatrix}
    \hat H_{JJ} & \hat H_{J\hat{T}} & \hat H_J\\
    \hat H_{\hat TJ} & \hat H_{\hat T\hat{T}} & \hat H_{\hat{T}}\\
   \hat H_J & \hat H_{\hat{T}} &0
\end{pmatrix}(x)\biggr|>C K_3\delta^8\qquad \forall x\in\Gamma.\]
\end{lemma}
\begin{proof}
Following Lemma B.1 in \cite{KKP}, as in section \ref{oddIK}, the determinant in isoenergetic non-degeneracy condition reads as
\[\det\begin{pmatrix}
    \hat H_{JJ} & \hat H_{J\hat{T}} & \hat H_J\\
    \hat H_{\hat TJ} & \hat H_{\hat T\hat{T}} & \hat H_{\hat{T}}\\
   \hat H_J & \hat H_{\hat{T}} &0
\end{pmatrix}(x)=\frac{ J_{\hat T\hat T}(x)}{(J_{h}(x))^3}\]
for every $x\in \Gamma$, where $h$ is the energy level of $\Gamma$.  Notice that $J_h=\mathcal{T}$, is the period of $\Gamma$, and by assumption $(i)$, 
\[\mathcal{T}<1/\delta^2.\]
Therefore we can focus only on $J_{\hat
T\hat T}$. Notice that, given an energy level $h$ of $\hat{H}$ for a given $\hat T$, $J$ is the area below the non-contractible invariant curve $\hat{H}^{-1}(h, \hat{T})$. As a consequence of formulas \eqref{Lchat} and \eqref{alphabetagamma}, there exist $\alpha,\beta, \gamma\in \mathbb{R}$, such that for every $c\in\mathbb{R}$ 
    \[\hat{T}\to\hat{T}+\alpha c,\quad \hat{I}\to\hat I+\gamma c,\qquad \implies \hat{H}\to\hat H+\beta c.\]
    Since the shift in the $\hat{I}$ variable coincides with the vertical shift of the graph $\Gamma$, the area below it increases by the same amount, that is  
    \[J(h+\alpha c,\hat{T}+\beta c)=J(h,\hat{T})+\gamma c.\]
    Deriving first with respect to $c$, and then with respect to $\hat{T}$ and $h$, we get
    \[\alpha J_h+\beta J_{\hat{T}}=\gamma,\]
    \[\alpha J_{hh}+ \beta J_{h\hat{T}}=0\qquad and \qquad \alpha J_{\hat{T}h}+ \beta J_{\hat{T}\hat{T}}=0,\]
    \[\implies \alpha^2J_{hh}=\beta^2J_{\hat{T}\hat{T}}.\]
    In particular, the bound on $J_{\hat T \hat T}$ corresponds to a bound on $J_{hh}$. To study the quantity $J_{hh}$, we recall that
    \[J_{hh}=\frac{1}{2\pi}\int_0^{2\pi}\frac{\partial^2 \hat I}{\partial h^2}(\hat \varphi, h)d\hat{\varphi}.\]
    By direct computation, the following equality holds
    \[\frac{\partial^2 \hat I}{\partial h^2}=-\frac{\partial^2_{\hat{I}\hat{I}}\hat{H}}{(\partial_{\hat{I}}\hat{H})^3}.\]
    Notice that by assumption $(i)$, on $\Gamma$ there are no fixed points. Therefore, $\Gamma$ can not cross $\{\hat{I}=0\}$. In particular, $\Gamma$ is either contained in $\{\hat{I}>0\}$, or in $\{\hat{I}<0\}$. By symmetries, we know that $\partial^2_{\hat{I}\hat{I}}\hat{H}(\hat{\varphi},0)=0$, then for $\hat{I}>0$,
    \[\partial^2_{\hat{I}\hat{I}}\hat{H}=\int_0^{\hat{I}}\partial^3_{\hat{I}\hat{I}\hat{I}}\hat{H}(\hat{\varphi},I)dI\]
    and since $\partial^3_{\hat{I}\hat{I}\hat{I}}\hat{H}(\hat{\varphi},I)=O(1)$, 
    \[\partial^2_{\hat I\hat{I}}\hat{H}(\hat{\varphi},\hat{I})>\frac{K_3}{2} \hat{I}.\]
    Since our discussion holds inside the normal form domain $V_{r/2,s/6}$, $\hat{I}$ is bounded and
    \[|\partial_{\hat I}\hat H|<1.\]
    In particular, 
    \[|J_{hh}|>\frac{K_3}{4\pi}\int_0^{2\pi}\hat{I}d\hat\varphi.\]
    Let now $\hat{I}_M$ be the maximum $\hat{I}_M=\max_{(\hat{I},\hat{\varphi})\in\Gamma} \hat{I}$, $\hat{I}_M>\delta$. Therefore, there exists $\hat \varphi_M\in\mathbb{T}$ such that  $\partial_{\hat{\varphi}}\hat{H}(\hat{I}_M,\hat\varphi_M)=0$, and $(\hat{I}_M,\hat\varphi_M)\in\Gamma$. In particular, $|\partial_{\hat I}\hat{H}(x)|\ge\delta$. Then there exists a ball $B_{\delta}(\hat{I}_M,\hat\varphi_M)$, 
\[|\partial_{\hat\varphi} \hat H(x)|<\delta/3,\qquad|\partial_{\hat I} \hat H(x)|\ge \frac{2\delta}{3}.\]
Since on $\Gamma$, $H(\hat\varphi, \hat I(\hat\varphi))=const$, 
\[\partial_{\hat\varphi}\hat I=-\frac{\partial_{\hat{\varphi}} \hat H}{\partial_{\hat{I}} \hat H}, \]
and $|\partial_{\hat \varphi} \hat I|<1/2$. Then, in $(\hat \varphi_M-\delta/3, \hat \varphi_M+\delta/3)$, $\hat{I}>\hat{I}_M-\delta/6>\delta/2$. Therefore, 
\[|J_{hh}|>\frac{K_3}{4\pi}\int_0^{2\pi}\hat{I}d\hat\varphi>\frac{\delta^2 K_3}{24\pi}.\]
Since 
\[J_{\hat{T}\hat{T}}=\frac{\alpha^2}{\beta^2}J_{hh}\qquad \implies \qquad |J_{\hat T \hat T}|>\frac{\delta^2 K_3\alpha^2}{24\beta^2\pi},\]
and $J_h=\mathcal{T}<1/\delta^2$, the determinant 
\[\biggl|\det\begin{pmatrix}
    \hat H_{JJ} & \hat H_{J\hat{T}} & \hat H_J\\
    \hat H_{\hat TJ} & \hat H_{\hat T\hat{T}} & \hat H_{\hat{T}}\\
   \hat H_J & \hat H_{\hat{T}} &0
\end{pmatrix}(x)\biggr|>\frac{\delta^8 K_3\alpha^2}{24\beta^2\pi}.\]
\end{proof}
We now aim to prove the analogue result for contractible invariant curves.
\begin{lemma}\label{contractible}
    Let $\Gamma$ be a contractible invariant curve for $\hat{H}$. Suppose that 
    \begin{itemize}
        \item[$(i)$] $\|\nabla \hat{H}(x)\|>\delta$, for every $x\in\Gamma$;
        \item[$(ii)$] $|\hat I|>\delta$ for some $(\hat{\varphi},\hat{I})\in\Gamma$. 
    \end{itemize}
    Then there exist action-angle coordinates for $\Gamma$, $(\alpha_1,\alpha_2,J,\hat{T})$, and isoenergetic non-degeneracy condition holds, that is, there exists a coefficient $C>0$ such that 
    \[\biggl|\det\begin{pmatrix}
    \hat H_{JJ} & \hat H_{J\hat{T}} & \hat H_J\\
    \hat H_{\hat TJ} & \hat H_{\hat T\hat{T}} & \hat H_{\hat{T}}\\
   \hat H_J & \hat H_{\hat{T}} &0
\end{pmatrix}(x)\biggr|>C K_3\delta^8\qquad \forall x\in\Gamma.\]
\end{lemma}
\begin{proof} In order to deal with contractible invariant curves, we need to define action-angle coordinates. To do that, we first move to polar symplectic coordinates. Let $P$ be a point in the region surrounded by $\Gamma$, and $(r,\theta)$ be the polar coordinates centred at $P$. Then we can define the symplectic coordinates change,
\[(\hat{\varphi},\hat{t},\hat{I},\hat{T})\mapsto(\theta,\hat{t},R,\hat{T}), \qquad d\hat \varphi \wedge d\hat I=d\theta\wedge dR,\]
where $R=r^2/2$. In the new coordinates, $\Gamma$ is a non-contractible invariant curve for $\hat{H}$, and we can compute action variables as follows:
\[J_1=\frac{1}{2\pi}\int_0^{2\pi }Rd\theta, \qquad J_2=\frac{1}{2\pi}\int_0^{2\pi}\hat{T}d\hat{t}=\hat{T}.\]
Since $d\hat \varphi \wedge d\hat I=d\theta\wedge dR$, given $J:=J_1$, $|J|$ is precisely the area surrounded by $\Gamma$ in the original coordinates. 
Given $(J, \hat{T})$ the action coordinates, isoenergetic non-degeneracy condition reads as
\[\det\begin{pmatrix}
    \hat H_{JJ} & \hat H_{J\hat{T}} & \hat H_J\\
    \hat H_{\hat TJ} & \hat H_{\hat T\hat{T}} & \hat H_{\hat{T}}\\
   \hat H_J & \hat H_{\hat{T}} &0
\end{pmatrix}(x)=\frac{ J_{\hat T\hat T}(x)}{(J_{h}(x))^3}\]
for every $x\in \Gamma$, where $h$ is the energy level of $\Gamma$. Again $J_h=\mathcal{T}$ is the period in symplectic polar coordinates. Since it is equal to the period in original coordinates,  by assumption $(i)$, 
\[\mathcal{T}<1/\delta^2.\]
Moreover we can focus on $J_{\hat T\hat{T}}$. Similarly to the non-contractible case there exist $\alpha,\beta, \gamma\in \mathbb{R}$, such that for every $c\in\mathbb{R}$ 
    \[\hat{T}\to\hat{T}+\alpha c,\quad \hat{I}\to\hat I+\gamma c,\qquad \implies \hat{H}\to\hat H+\beta c.\]
    Since the shift in the $\hat{I}$ variable coincides with the vertical shift of $\Gamma$, the area surrounded by its shift does not change, and so 
    \[J(h+\alpha c,\hat{T}+\beta c)=J(h,\hat{T}).\]
    In particular,
\[\alpha^2 J_{\hat T\hat T}=\beta^2J_{hh},\]
and isoenergetic non degeneracy is equivalent to require $J_{hh}(x)\ne 0$ on $\Gamma$.\\
Consider now $\Gamma$ in the original coordinates system, $(\hat{\varphi},\hat t,\hat I,\hat T)$. In these coordinates, $\Gamma$ is the union of two graphs, $\Gamma^+$ and $\Gamma^-$. The area of the region surrounded by $\Gamma$ is 
\[J=\int_{\Gamma^+}\hat Id\hat\varphi-\int_{\Gamma^-}\hat Id\hat\varphi,\]
\[\implies J_{hh}=\int_{\Gamma^+}\frac{\partial^2 \hat I}{\partial h^2}d\hat\varphi-\int_{\Gamma^-}\frac{\partial^2 \hat I}{\partial h^2}d\hat\varphi.\]
Since
\[\frac{\partial^2 \hat I}{\partial h^2}=-\frac{\partial^2_{\hat{I}\hat{I}}\hat{H}}{(\partial_{\hat{I}}\hat{H})^3},\]
\[\int_{\Gamma^+}\frac{\partial^2 \hat I}{\partial h^2}d\hat\varphi-\int_{\Gamma^-}\frac{\partial^2 \hat I}{\partial h^2}d\hat\varphi=\int_{\Gamma^+}-\frac{\partial^2_{\hat{I}\hat{I}}\hat{H}}{(\partial_{\hat{I}}\hat{H})^3}d\hat\varphi-\int_{\Gamma^-}-\frac{\partial^2_{\hat{I}\hat{I}}\hat{H}}{(\partial_{\hat{I}}\hat{H})^3}d\hat\varphi.\]
Notice that by assumption $(i)$, on $\Gamma$ there are no fixed points. Therefore, $\Gamma$ can not cross $\{\hat{I}=0\}$. In particular, $\Gamma$ is either contained in $\{\hat{I}>0\}$, or in $\{\hat{I}<0\}$. By symmetries, we know that $\partial^2_{\hat{I}\hat{I}}\hat{H}(\hat{\varphi},0)=0$, then for $\hat{I}>0$,
    \[\partial^2_{\hat{I}\hat{I}}\hat{H}=\int_0^{\hat{I}}\partial^3_{III}\hat{H}(\hat{\varphi},I)dI\]
    and since $\partial^3_{III}\hat{H}(\hat{\varphi},I)=O(1)$, 
    \[\partial^2_{\hat I\hat{I}}\hat{H}(\hat{\varphi},\hat{I})>\frac{K_3}{2} \hat{I}.\]
    Since on $\Gamma^+$ and $\Gamma^-$, $\hat H=const$, and $\partial^2_{\hat I\hat I}\hat H>0$, $\partial_{\hat I} \hat H$ is positive on $\Gamma^+$ and negative on $\Gamma^-$. Moreover, 
    \[\left(\int_{\Gamma^+}-\frac{\partial^2_{\hat{I}\hat{I}}\hat{H}}{(\partial_{\hat{I}}\hat{H})^3}d\hat\varphi\right)\left(-\int_{\Gamma^-}-\frac{\partial^2_{\hat{I}\hat{I}}\hat{H}}{(\partial_{\hat{I}}\hat{H})^3}d\hat\varphi\right)>0.\]
    In particular, 
    \[|J_{hh}|>\left|\int_{\Gamma^+}\frac{\partial^2_{\hat{I}\hat{I}}\hat{H}}{(\partial_{\hat{I}}\hat{H})^3}d\hat\varphi\right|.\]
    Since our discussion holds inside the normal form domain $V_{r/2,s/6}$, $\hat{I}$ is bounded and
    \[|\partial_{\hat I}\hat H|<1.\]
    In particular 
    \[|J_{hh}|>\frac{K_3}{4\pi}\int_{\Gamma^+}\hat{I}d\hat\varphi.\]
    Let $\hat{I}_M$ be the maximum $\hat{I}_M=\max_{(\hat{I},\hat{\varphi})\in\Gamma^+} \hat{I}$, $\hat{I}_M>\delta$. Therefore, there exists $\hat\varphi_M\in\mathbb{T}$ such that $\partial_{\hat{\varphi}}\hat{H}(\hat\varphi_M,\hat{I}_M)=0$, and $(\hat\varphi_M,\hat{I}_M)\in\Gamma$. In particular, $|\partial_{\hat I}\hat{H}(x)|\ge\delta$. Then there exists a ball $B_{\delta}(\hat\varphi_M,\hat{I}_M)$, 
\[|\partial_{\hat\varphi} \hat H(x)|<\delta/3,\qquad|\partial_{\hat I} \hat H(x)|\ge \frac{2\delta}{3}.\]
Now, since on $\Gamma$, $H(\hat\varphi, \hat I(\hat\varphi))=const$,
\[\partial_{\hat \varphi} \hat I=-\frac{\partial_{\hat\varphi}\hat H}{\partial_{\hat I} \hat H}, \]
and $|\partial_{\hat\varphi}\hat I|<1/2$. Then, in $(\hat\varphi_M-\delta/3, \hat\varphi_M+\delta/3)$, $\hat{I}>\hat{I}_M-\delta/6>\delta/2$. Therefore, 
\[|J_{hh}|>\frac{K_3}{4\pi}\int_{\Gamma^+}\hat{I}d\hat\varphi>\frac{\delta^2 K_3}{24\pi}.\]
Since 
\[J_{\hat{T}\hat{T}}=\frac{\alpha^2}{\beta^2}J_{hh}\qquad \implies \qquad |J_{\hat T \hat T}|>\frac{\delta^2 K_3\alpha^2}{24\beta^2\pi},\]
and $J_h=\mathcal{T}<1/\delta^2$, 
\[\biggl|\det\begin{pmatrix}
    \hat H_{JJ} & \hat H_{J\hat{T}} & \hat H_J\\
    \hat H_{\hat TJ} & \hat H_{\hat T\hat{T}} & \hat H_{\hat{T}}\\
   \hat H_J & \hat H_{\hat{T}} &0
\end{pmatrix}(x)\biggr|>\frac{\delta^8 K_3\alpha^2}{24\beta^2\pi}.\]
\end{proof}
\subsection{Phase portraits of $\hat{H}$}
Let us now analyse the possible phase portraits of $\hat{H}$. In particular, we focus on the configurations of critical points. \\

\begin{lemma}\label{fixedpoints}
    $\hat{H}$ admits at most two fixed non elliptic points.
\end{lemma}
\begin{proof}
By means of Assumption \ref{cne0}, we know that $c\ne0$. Remark \ref{rkc} allows us to consider $c>0$. Critical points of $\hat{H}$ must satisfy
\[\begin{cases}
    \frac{\partial\hat H}{\partial\hat \varphi}=0\\
    \frac{\partial\hat H}{\partial\hat I}=0,
\end{cases}\qquad \frac{\partial\hat H}{\partial\hat \varphi}=-c\hat I\sin{\hat \varphi}+o(\hat I\sin{\hat \varphi})\implies \hat{I}=0\quad or \quad \hat{\varphi}=k\pi, \quad k\in\mathbb{Z}.\]
If $\hat{\varphi}=(2k+1)\pi$, $k\in\mathbb{Z}$, then given a critical point $x_o=((2k+1)\pi,\bar{I})$, if $\bar{I}\ne0$, $x_o$ satisfies
\[\partial^2_{\hat{I}\hat{\varphi}}\hat{H}(x_o)=0\]
because it involves just $\sin{(n\hat{\varphi})}$, $n\in\mathbb{N}$. Since
\[\partial^2_{\hat{I}\hat{I}}\hat{H}(x_o)\partial^2_{\hat{\varphi}\hat{\varphi}}\hat{H}(x_o)>0\quad \implies\quad \det Hess\, \hat{H}(x_o)>0\]
and therefore, $x_o$ is an elliptic point for $\hat{H}$.

Suppose now to have a critical point $\bar{x}=(\bar{\varphi},\bar{I})$. If $\bar{I}=0$, and $\bar{\varphi}\in[\pi,2\pi]$ since
\[\partial^2_{\hat{I}\hat{\varphi}}\hat{H}(x)>0,\qquad \forall x\in\{(\hat{\varphi},0):\hat{\varphi}\in(\pi,2\pi)\},\]
 on the line $\{(\hat{\varphi},0):\hat{\varphi}\in[\pi,2\pi]\}$ there can be only one critical point. By symmetry, $(-\bar{\varphi},0)$ is also a critical point. Let us now focus on the vertical lines $\hat\varphi=2k\pi$. Since 
\[\partial^2_{\hat{I}\hat{I}}\hat{H}(x)>0,\qquad \forall x\in\{(2k\pi,\hat{I}):\hat{I}>0\},\]
 on the union 
\[\{(\hat{\varphi},0):\hat{\varphi}\in[\pi,2\pi]\}\cup \{(2k\pi,\hat{I}):\hat{I}>0\},\] 
there can be only one critical point. This shows that we can have at most two fixed non-elliptic points, with either $\hat{I}=0$ or $\hat{\varphi}=2k\pi$, $k\in\mathbb{Z}$. 
\end{proof}
\begin{lemma}\label{ledelta}
    Assume that $\|\nabla \hat{H}(x)\|\le\delta$ for some point $x=(\hat{\varphi},\hat{I})$, with energy level $\hat{H}(x)=c$. Then either $|\hat{I}|\le\delta^{1/10}$ on the whole energy level $\hat{H}^{-1}(c)$, or $\|x-x^*\|\le\delta^{1/4}$, for some fixed point $x^*$. 
\end{lemma}
\begin{proof}
    Let us first notice that since 
    \[\frac{\partial\hat H}{\partial\hat \varphi}=-c\hat I\sin{\hat \varphi}+o(\hat I\sin{\hat \varphi}),\]
    for $x$ satisfying $|c\hat I\sin{\hat \varphi}|>\delta$, we get a contradiction. So we can now consider  $x=(\varphi, I)$ such that 
    \[|c I\sin{\varphi}|\le\delta.\]
    If $|I|\le\delta^{1/3}$, let us look at the projection on $\{\hat{I}=0\}$, $x_0=(\varphi, 0)$. For such a point $\partial_{\hat{\varphi}}\hat{H}(x_0)=0$. In particular, $\|\nabla\hat{H}(x_0)\|=|\partial_{\hat{I}}\hat{H}(x_0)|$, and 
    \[|\partial_{\hat{I}}\hat{H}(x_0)|\le|\partial_{\hat{I}}\hat{H}(x)|+|\partial^2_{\hat{I}\hat{I}}\hat{H}(x_0)||\hat{I|}\le \delta+\delta^{2/3}<2\delta^{2/3}.\]
    If $\partial_{\hat{I}}\hat{H}(x_0)=0$, we found a critical point, $\delta^{1/3}$-close to $x$.\\
    Let us now consider $\partial_{\hat I}\hat H(x_0)<0$. If $\varphi\in[\pi,2\pi]$, since $\partial_{\hat{I}\hat{\varphi}}\hat{H}(x)>0$ for every $x\in\{(\hat{\varphi},0):\hat{\varphi}\in(\pi,2\pi)\}$, and 
    \[\partial_{\hat{I}\hat{\varphi}}\hat{H}(x_0)\sim c\sin{\varphi}+o(c\sin{\varphi}),\]
    there exists a critical point $x^*=(\varphi^*,0)$ such that 
    \[|\varphi-\varphi^*|\le 2\delta^{1/3}\qquad \implies \qquad \|x-x^*\|\le3\delta^{1/3}.\]
    If $\varphi\in(0,\pi)$, $\partial_{\hat{I}\hat{\varphi}}\hat{H}(x)<0$ for every $x\in\{(\hat{\varphi},0):\hat{\varphi}\in(0,\pi)\}$. Then analogously, going backwards in $\hat\varphi$, we increase $\partial_{\hat I}\hat H$, as in the previous case. Therefore, there exists a critical point $x^*=(\varphi^*,0)$ such that 
    \[|\varphi-\varphi^*|\le 2\delta^{1/3}\qquad \implies \qquad \|x-x^*\|\le3\delta^{1/3}.\] 
    Finally we analyse the case $\partial_{\hat I}\hat H(x_0)>0$. Without loss of generality, we can assume $\varphi\in[\pi,2\pi]$. If $\partial_{\hat I}\hat H(\pi,0)\le0$, then there exists $x^*= (\varphi^*,0)$ critical point with $\varphi^*\in[\pi,\varphi)$. The last case we need to consider is $\partial_{\hat I}\hat H(\pi,0)>0$. Under such conditions, $\partial_{\hat I}\hat{H}>0$ on the whole normal form domain $V_{r/2,1/6}$, and
     \[\hat{H}(\varphi,I)=\hat{H}(\varphi,0)+\partial_{\hat I}\hat{H}(\varphi,0)\hat I+\partial_{\hat I\hat I}\hat{H}(\varphi,0)\hat I^2/2+\partial_{\hat I\hat I\hat I}\hat{H}(\varphi,\bar{I})\hat I^3/6\ge \partial_{\hat I\hat I\hat I}\hat{H}(\varphi,\bar{I})\hat I^3/6\ge K_3/12\hat{I}^3.\]
    Since $0<I\le\delta^{1/3}$, $\hat{H}(\varphi, I)\le C\delta^{1/3}$ for some constant $C>0$. Then for any $y=(\varphi_y,I_y)$ such that $\hat{H}(x)=\hat{H}(y)$, 
    \[K_3I_y^3\le 12C\delta^{1/3}.\]
    Therefore, for every $y$ in the same level set of $x$, $|I_y|\le \frac{12C}{K_3}\delta^{1/9}\le \delta^{1/10}$.
\end{proof}
\subsection{KAM curves for perturbations of $\hat{H}$} Finally, we can apply isoenergetic KAM Theorem, \cite{DG}[Theorem $E$], to prove the existence of KAM curves for $\hat{H}$.\\

We first recall that an invariant curve $\Gamma$ for $\hat{H}$ separates the phase space into two connected components, $U^+_{\Gamma}$ and $U^-_\Gamma$. To state the next propositions, we first introduce the following definition. 
\begin{definition}
    Let $E\in\mathbb{R}$ such that $|E|\le r$, with $r$ coming from Lemma \ref{nf}. Given the corresponding level set for $\mathcal{H}$, $\mathcal{H}^{-1}(E)$, we define the function
\[F_E:\mathbb{T}\times\mathbb{R}\times\mathbb{T}\to\mathbb{T}^2\times\mathbb{R}^2, \qquad (\varphi,I,t)\mapsto \hat L_c(\varphi,t,I,0)\]
such that $\mathcal{H}\circ L_c(\varphi,t,I,0)=E$.
\end{definition}
 We stress that in the definition of $F_E$, $c=c(\varphi,t, I,E)$.
\begin{proposition}\label{evenKAM}
    Let $\Gamma$ be an invariant curve for $\hat{H}$ satisfying the hypotheses of Lemma \ref{contractible} or the ones of Lemma \ref{non-contractible}. Then $\mathcal{H}=\hat{H}+R$ admits two KAM tori, $\mathcal{T}^+$ and $\mathcal{T}^-$ of energy level $\mathcal{H}^{-1}(E)$, for every $|E|\le r$, such that $\mathcal{T}^\pm\subset F_E(U^\pm_{\Gamma}\times\mathbb{T})$. Moreover 
    \[d_{H}(F_E(\Gamma\times\mathbb{T}),\mathcal{T}^\pm)\le\delta.\]
\end{proposition} 
\begin{proof}
 In order to prove the Proposition, we first need to verify the hypotheses of the isoenergetic KAM Theorem, \cite{DG}[Theorem $E$].\\

Let $(\alpha_1,\alpha_2,J,\hat{T})$ be the action-angle coordinates for $\hat{H}$, defined in a $b$-neighbourhood of $\Gamma$. For a non-contractible $\Gamma$, Section \ref{oddAA} holds, and 
\[b_{nc}=D_2 \frac{ w_{min}^6\rho^{11}}{\mathcal{T}^2C^8}\ge D_2 \frac{ \delta^{10}\rho^{11}}{C^8}\ge\delta^{11}.\]
When $\Gamma$ is contractible, as done in Lemma \ref{contractible}, we need to switch to symplectic polar coordinates. In particular,
\[\nabla_{(\hat{\varphi},\hat{I})}\hat{H}=A \nabla_{(\theta,R)}\hat{H},\]
where $A$ is the Jacobian of the coordinate change mapping $(\hat{\varphi},\hat{I})\mapsto(\theta,R)$. Then, defining $w_p(\alpha_{1,0}):=\|\partial_R\hat{H}(\theta_0,R_0),\partial_{\theta}\hat{H}(\theta_0,R_0)\|$, 
\[w(\alpha_{1,0})\le\|A\|w_p(\alpha_{1,0}). \]
Choosing the origin $P$ for the polar coordinates such that $P$ is the furthest point from $\Gamma$
 that is surrounded by $\Gamma$, we define 
 \[\rho:=\sqrt{2\,\text{dist}(P,\Gamma)}.\]
 In particular, 
 \[\|A\|\le\frac{4}{\rho^2} \implies w_p(\alpha_{1,0})\ge \frac{\rho^2}{4}w(\alpha_{1,0}),\]
and moreover, 
\[b_c=D_2 \frac{ w_{p,min}^6\rho^{11}}{\mathcal{T}^2C^8}\ge D_2 \frac{ w_{min}^6\rho^{23}}{\mathcal{T}^2C^8}\ge D_2 \frac{ \delta^{10}\rho^{23}}{C^8}.\]
To find a bound on $\rho$, we apply the Implicit Function Theorem. Given a point $x_0:=(\varphi_0,I_0)\in\Gamma$, we know that $\|\nabla\hat{H}(x_0)\|>\delta$. Suppose $\partial_{\hat\varphi}\hat{H}(x_0)=0$. Therefore, $|\partial_{\hat{I}}\hat{H}(x_0)|>\delta$. Suppose $\Gamma=\hat{H}^{-1}(H_0)$, and consider the function 
 \[F( \hat{I},\lambda):=
     \hat{H}(\varphi_0,\hat{I})-H_0-\lambda,\]
 \[F(I_0,\lambda_0)=0,\quad \lambda_0=0.\]
The derivative of $F$ in $\hat I$ is 
 \[\partial_{\hat{I}}F(\hat{I},\lambda)=\partial_{\hat{I}}\hat{H}(\varphi_0,\hat{I}), \qquad \nabla_{\hat{I}}F(I_0,\lambda_0)= \partial_{\hat{I}}\hat{H}(x_0).\]
 We define 
 \[M:=\|\partial_{\hat{I}} F(I_0,\lambda_0)^{-1}\|=|\partial_{\hat{I}}\hat{H}(x_0)^{-1}|\le1/\delta,\]
 and choose $d>0$ such that 
 \[\sup_{(\hat{I},\lambda)\in V_d}\|\mathbb{1}-\partial_{\hat{I}} F(I_0,\lambda_0)^{-1}\partial_{\hat{I}} F(\hat{I},\lambda)\|\le\frac{1}{2}.\]
 In particular, since each second derivative of $\hat{H}$ in $\bar x$ is smaller than $1$, 
    \[\|\partial_{\hat{I}}F(I_0,\lambda_0)^{-1}\|\|\partial_{\hat{I}}F(I_0,\lambda_0)-\partial_{\hat{I}} F(\hat{I},\lambda)\|\le\|\partial_{\hat{I}}F(I_0,\lambda_0)^{-1}\|\|\hat{I}-I_0\|\|\partial^2_{\hat{I}\hat{I}} F(\bar{I},\bar{\lambda})\|\le d M \le \frac{1}{2},\]
    for some $(\bar{I},\bar{\lambda})$, and we can choose $d:=\delta/2$. Now setting 
\[d_1=(2M)^{-1}d=\frac{\delta^2}{4},\]
on the set  $\{|\lambda|<d_1, $ $|\hat{I}|<d\}$, $F(\hat{I},\lambda)=0$ is a graph, $(g(\lambda),\lambda)$. \\
Therefore, choosing a $d$-neighbourhood $V_d(x_0)$, either the set $\{(\varphi_0, \hat I)\in V_d:\hat{I}>I_0\}$ is in the interior of $\Gamma$, or vice versa. Considering $\lambda=d_1/2$, then $\hat I=g(\lambda)\in V_d(I_0)$ and 
\[|\hat{H}(x_0)-\hat{H}(\varphi_0,\hat{I})|=|\lambda|.\]
Now given a point $y\in\Gamma$, and defining $\bar x=(\varphi_0,\hat I)$, since 
\[\text{dist}(\bar x,y)\ge\frac{|\hat{H}(\bar x)-\hat{H}(y)|}{\|\nabla \hat{H}(x)\|}\]
for some point $x$ on the segment connecting $\bar x$ and $y$, and $\|\nabla \hat{H}\|<1$, 
\[\text{dist}(\bar x,y)\ge |\lambda|\ge \frac{\delta^2}{8}.\]
In particular, $\rho\ge\delta/2$, and
\[b_c\ge \delta^{35}.\]    
From now on we consider $\Gamma$ an invariant curve for $\hat{H}$ satisfying either Lemma \ref{non-contractible}, or Lemma \ref{contractible}, and we set $b=b_{nc}$ or $b=b_c$ respectively.\\

Given $(\alpha_1,\alpha_2,J, \hat{T})$ the action-angle coordinates in a neighbourhood of $\Gamma$, $\mathcal{H}=\hat{H}(J,\hat{T})+R(\alpha_1,\alpha_2,J,\hat{T})$ is real analytic on the complex neighbourhood $\mathcal{D}_{(b/3,b/3)}(\mathcal{G})\subset\mathbb{C}^4$, where $\mathcal{G}:=B_\nu(0,0)\subset\mathbb{R}^2$, with $0<\nu<b/2$.\\
The gradient $\omega=\nabla \hat{H}$, and the Hamiltonian $\hat{H}$ satisfy the following inequalities:
\begin{itemize}
    \item[$(i)$] from Lemma \ref{nf}, and boundedness of the integrable $h$ on the normal form domain, \[\sup_{(J,\hat{T})\in B_{\nu+b/2}(0,0)}|\hat{H}(J,\hat{T})|\le \|h+Z+g_{res}\|_{V_{r/2}}=:K;\] 
    \item[$(ii)$] given $\omega_2:=\partial \hat{H}/\partial\hat{T}$,
    \[\inf_{I\in\mathcal{G}}|\omega_2(I)|\ge\biggl|\frac{a_1a_2(c_1-c_2)}{2(k_1a_1+k_2a_2)}\biggr|:=l,\] 
    provided $\varepsilon_1,\varepsilon_2$ small enough so that $|\partial_{\hat{I}}\hat{H}|<\biggl|\frac{a_1a_2(c_1-c_2)}{2(l_1a_1+l_2a_2)}\biggr|$, by Remark \eqref{dTH};
    \item[$(iii)$] by Cauchy estimates on $B_{\nu+b/2}(0,0)$,
    \[\|\omega\|_{\mathcal{G}}\le \frac{2K}{b}:=L,\qquad and \qquad \|\text{Hess}\hat{H}\|_{\mathcal{G},b/3}\le\frac{CK}{b^2}:= M,\]
    for some coefficient $C>0$.
\end{itemize}
We choose $0<\nu<\delta^{35}<b/2$, such that hypotheses of Lemma \ref{1-1} are satisfied. Therefore, by such a choice, given $a>0$, $\Omega_{\omega,h,a}$ is one-to-one in $B_\nu(0,0)$. For $\bar C$ given in Lemma \ref{non-contractible} and Lemma \ref{contractible} respectively, 
    \[\biggl|\det\begin{pmatrix}
    \hat H_{JJ} & \hat H_{J\hat{T}} & \hat H_J\\
    \hat H_{\hat TJ} & \hat H_{\hat T\hat{T}} & \hat H_{\hat{T}}\\
   \hat H_J & \hat H_{\hat{T}} &0
\end{pmatrix}(x)\biggr|=:L\mu\ge \bar{C} K_3\delta^8,\]
and $\omega$ is $\mu$-isoenergetically non degenerate on $\mathcal{G}$. In order to apply Theorem $E$ \cite{DG}, we set 
\[a=16M/l^2,\] 
and, as in the proof Proposition \ref{oddKAM},  $F:=\Omega_{\omega,\hat H,a}(\mathcal{G})$ is a $1$-set, that is 
\[\text{mes}[(F-b_1)\setminus(F-b_2)]\le b_2-b_1\qquad\forall0<b_1<b_2. \]
 Let $\tau>1,\gamma>0$ and $0<\zeta<1$. Then 
    \[\epsilon:=\|R\|_{\mathcal{G},\rho}\le \frac{\zeta^2l^6\mu^2\hat{\rho}^{2\tau+2}}{2^{4\tau+32}L^6M^3}\gamma^2,\qquad \gamma\le\min\biggl\lbrace\frac{8LMb}{3\zeta l\hat{\rho}^{\tau+1}},l\biggr\rbrace,\]
    where we write $\hat\rho:=\min\{\zeta b/36(\tau+2),1\}$. Since the terms involved in
    \[\|R\|_{\mathcal{G},\rho}\le \frac{\zeta^2l^6\mu^2\hat{\rho}^{2\tau+2}}{2^{4\tau+32}L^6M^3}\gamma^2\]
    are controlled by powers of $\delta$, we set $m$ in \eqref{m} small enough. Then choosing a small $\gamma$, the inequality holds. \\
    Defining the set 
    \[\hat{G}=\hat{G}_\gamma:=\biggl\lbrace (J,\hat{T})\in\mathcal{G}-\frac{2\gamma}{\mu}:\omega(J,\hat{T}) \text{ is }\tau,\gamma\text{-Diophantine} \biggr\rbrace,\]
on $W_{b/12}(\mathbb{T}^2)\times\hat{G}$, Theorem $E$ in \cite{DG} applies. Moreover, 
\[\text{mes}[(\mathbb{T}^2\times\mathcal{G})\setminus(\mathbb{T}^2\times\hat G)]\le\bar C\gamma,\]
where $\bar C$ is a constant depending polynomially on $\text{diam}F,\hat{\rho},D,M,L,l,\mu$, see \cite{DG}[Formula $(81)$]. Then for $\gamma$ and $m$ small enough, 
\begin{equation}\label{measures}\text{mes}(\hat{G})\ge (1-\delta)\text{mes}(\mathcal{G}).\end{equation}
By point $(a)$ of Theorem $E$ in \cite{DG}, there exists a real continuous map $\mathcal{T}:W_{b/12}
(\mathbb{T}^2)\times\hat G\to \mathcal{D}_{(b/3,b/3)}(\mathcal{G})$, analytic with respect to the angular variables, such that for every $(J,\hat T)\in\hat G$, the set $\mathcal{T}(\mathbb{T}^2\times(J,\hat T))$ is an invariant torus of $\mathcal{H}$, with frequency vector collinear to $\omega(J,\hat{T})$ and energy $\hat{H}(J,\hat T)$. Let us now separate the contractible and non-contractible cases.\\
 \indent If $\Gamma$ is contractible, then by proof of Lemma \ref{contractible}, 
 \[J(h+\alpha c,\hat{T}+\beta c)=J(h,\hat{T}).\]
In particular, every point $(0,\hat{T})\in\mathcal{G}$ belongs to some $\hat{L}_c(\Gamma)$, $c\in\mathbb{R}$. Consider a point $x^+=(J^+,T^+)\in\hat G$ such that $J^+>\nu/2$. The condition on the measures, \eqref{measures}, ensures that 
such a point exists. Now $\mathcal{T}^+:=\mathcal{T}(\mathbb{T}^2\times x^+)$ is an invariant torus for $H$, with energy $\hat H(x^+)$. Point $(b)$ of Theorem $E$ in \cite{DG} ensures that $\mathcal{T}$ is almost the identity. Therefore, $\mathcal{T}^+\subset\{(\alpha_1,\alpha_2,J,\hat T)\in\mathcal{D}_{(b/3,b/3)}(\mathcal{G}): J>0\}$. Analogously, we can find a torus $\mathcal{T}^-\subset\{(\alpha_1,\alpha_2,J,\hat T)\in\mathcal{D}_{(b/3,b/3)}(\mathcal{G}): J<0\}$.\\
\indent If $\Gamma$ is non-contractible, by proof of Lemma \ref{non-contractible}, 
 \[J(h+\alpha c,\hat{T}+\beta c)=J(h,\hat{T})+\gamma c.\]
Similarly to the previous case, we can find invariant tori contained on the left and on the right side of the line $\hat{T}=\beta J/\gamma$ respectively. 
\end{proof}
\begin{remark}
    The invariance of the behaviour of $H$ under the translation $\hat{L}_c$ ensures that the choice of the energy level in the previous statement is arbitrary. Moreover, the estimate on the distance $d_{H}(F_E(\Gamma\times\mathbb{T}),\mathcal{T}^\pm)$, involves not only the size of $\mathcal{G}$, but also the action-angle coordinate change.
\end{remark}
\begin{proposition}\label{notcross}
Suppose $\mathcal{M}$ is a $l$-wide meander for $\mathcal{H}$ with energy level $\mathcal{H}(\mathcal{M})=E$, and $l>\delta^{1/3}$. Let $\Gamma$ be an invariant curve for $\hat{H}$ satisfying the hypotheses of Lemma \ref{contractible} or the ones of Lemma \ref{non-contractible}. Then
\[\hat{\mathcal{M}}\cap F_E(\Gamma\times\mathbb{T})=\emptyset,\]
where $\hat{\mathcal{M}}=\hat{\Phi}^{-1}[\Psi^{-1}(\mathcal{M})].$
\end{proposition}
\begin{proof}
Given $\Gamma$, consider the KAM tori $\mathcal{T}^+$ and $\mathcal{T}^-$ of $\mathcal{H}$, given by Proposition \ref{evenKAM}. These tori split the energy level into three open invariant subregions: 
    \[\mathcal{U}\subset F_E(U^+\times\mathbb{T}), \qquad \mathcal{L}\subset F_E(U^-\times\mathbb{T}), \qquad \mathcal{B}\not\subset F_E(U^\pm\times\mathbb{T})\]
    \[V_{r/2,1/6}\cap H^{-1}(E)\subset\overline{\mathcal{U}\cup\mathcal{B}\cup\mathcal{L}}.\]
    Since we know that $F_E(\Gamma\times\mathbb{T})\subset\mathcal{B}$, suppose by contradiction that $\mathcal{M}\subset\mathcal{B}$. If $\Gamma$ is contractible, then by the definition of meanders, we get a contradiction. Suppose now $\Gamma$ is non-contractible. In particular, $\Gamma$ is a graph. By point $(iii)$ in Definition \ref{Meand}, for some $(\varphi_0,t_0)\in\mathbb{T}^2$ there exists a cylinder $\mathcal{C}_{(\varphi_0,t_0)}$ satisfying inequality \eqref{cylinder}, where $\varepsilon:=r$ given in Lemma \ref{nf}. This means that, given two connected components $\mathcal{M}_i$ and $\mathcal{M}_j$, $i\ne j$, of $\mathcal{M}$, and two points $x\in\mathcal{M}_i$ and $y\in\mathcal{M}_j$, 
\[\|x-y\|\ge l.\]
Moving to normal form coordinates, the cylinder $\mathcal{C}_{\varphi_0}$ is mapped to 
\[\hat {\mathcal{C}}_{(\varphi_0,t_0)}:=\hat{\Phi}^{-1}[\Psi^{-1}(\mathcal{C}_{(\varphi_0,t_0)})].\]
By the Normal form Lemma in \cite{Poschel}, $\Psi$ is $C^0$-close to the identity. Let $V_{(\varphi_0,t_0)}$ be the axis of the cylinder $\mathcal{C}_{(\varphi_0,t_0)}$, and $\hat V_{(\varphi_0,t_0)}=V_{(\varphi_0,t_0)}(\hat\varphi,\hat t,\hat{I},\hat T)$ be the same set in the normal form coordinates. If a point $x$ is $\varepsilon/2$-close to $\hat V_{(\varphi_0,t_0)}$, then its image $\Psi(x)$ is $\varepsilon$-close to $V_{(\varphi_0,t_0)}$, and therefore $\Psi(x)\in\mathcal{C}_{(\varphi_0,t_0)}$. In particular, $x\in\Psi^{-1}(\mathcal{C}_{(\varphi_0,t_0)})$. Since $\hat \Phi$ is a linear coordinate change, the structure of the cylinder is preserved. Therefore
\[\mathcal{C}_{(\hat{\varphi},\hat{t})}(r^2)\subset\hat {\mathcal{C}}_{(\varphi_0,t_0)},\]
where $\mathcal{C}_{(\hat{\varphi},\hat{t})}(r^2)$ is a cylinder of radius $r^2$ in the normal form coordinates.\\
The restrictions to the cylinder $\mathcal{C}_{(\varphi_0,t_0)}$ of the connected components $\mathcal{M}_i$ of $\mathcal{M}$, are mapped by $\hat{\Phi}^{-1}\circ\Psi^{-1}$ to $\hat{\mathcal{M}_i}\subset \mathcal{C}_{(\hat{\varphi},\hat{t})}(r^2)$. The $(\hat\varphi,\hat t)$-projections of $\hat{\mathcal{M}_i}$ are surjective, and since the coordinate change has bounded norm, the components are $l^2$-far. Since $\hat{\mathcal{M}}\subset\mathcal{B}$, and 
the distance between $\mathcal{T}^+$ and $\mathcal{T}^-$ satisfies
\[d_{H}(\mathcal{T}^+,\mathcal{T}^-)\le d_{H}(F_E(\Gamma\times\mathbb{T}),\mathcal{T}^+)+d_{H}(F_E(\Gamma\times\mathbb{T}),\mathcal{T}^-)\le2\delta,\]
and therefore,
\[d_{H}(\hat{\mathcal{M}},F_E(\Gamma\times\mathbb{T}))\le 2\delta.\]
This means that inside the cylinder $\mathcal{C}_{(\hat{\varphi},\hat{t})}(r^2)$, every point of $F_E(\Gamma\times\mathbb{T})$ is $\delta$-close to $\hat{\mathcal{M}_i}$ for some $i$. Since $\Gamma$ is a graph, then $\hat{\mathcal{M}_i}$ must be the same set for every point $F_E(\Gamma\times\mathbb{T})\cap \mathcal{C}_{(\hat{\varphi},\hat{t})}(r^2)$. Therefore, since for every $j\ne i$, $\hat{\mathcal{M}_j}$ is $l^2$-away from $\hat{\mathcal{M}_i}$,  $\hat{\mathcal{M}_j}$ is $l^2-2\delta$ away from $F_E(\Gamma\times\mathbb{T})$. Since $l^2-2\delta>2\delta$, we get the contradiction.
\end{proof}

\subsection{Moving to $2$ degrees of freedom} 
Let us first focus on $\tilde{H}$ outside the normal form region $V_{r/2,s/6}$. 
\begin{proposition}\label{MC}
    $\tilde{H}$ does not admit meanders outside $V_{r/2,s/6}$.
\end{proposition}
\begin{proof}
    Consider $\tilde H(\tilde\varphi,\tilde t;\tilde{I},\tilde T)$, with $(\tilde{I},\tilde{T})$ bounded by $r/4<a_1\tilde{I}+a_2\tilde{T}<R$. The upper bound $R$ comes from the fact that the original coordinate $I$ is bounded on the tank; see Remark \ref{Ibound}.\\
    Let us now focus on the Hamiltonian $\exp{\tilde{H}}$. The Hessian $Hess_{\tilde{I},\tilde{T}} \exp{\tilde{H}}$ is positive definite, since both its determinant and its trace are strictly positive. Consider an extension $H_{1,ext}$ of $\exp{\tilde{H}}$, such that $H_{1,ext}$ is convex on the whole plane, $(\tilde{I},\tilde{T})\in\mathbb{R}^2$.\\    
    To apply Theorem $1$ in \cite{MCA} to $H_{1,ext}$, we first need to check that the Hamiltonian $H_{1,ext}:T^*\mathbb{T}^2\to\mathbb{R}$ is superlinear in the fiber. Recall that the restriction of $H_{1,ext}$ to  $r/4<a_1\tilde{I}+a_2\tilde{T}<R$, is $\exp{\tilde{H}}$. On such a region both $\tanh{(a_1\tilde{I}+a_2\tilde{T})}$ and the perturbation $\varepsilon_1 f(\tilde{\varphi},\tilde{t};\tilde{I},\tilde{T})$ in the original Hamiltonian $\tilde{H}$ are bounded by $\pm1$. This implies that the linear contribution $c_1a_1\tilde{I}+c_2a_2\tilde{T}$ cannot vary by more than $4$ inside a meander. In particular, we can choose $B\ge{(R+4)}f(\beta)$, where $f(\beta)$ is a bounded function. By choosing $B$ bigger than such a bound, we get superlinearity inside the parallelogram defined by ${(R+4)}f(\beta)$. We can then modify $H_{1,ext}$ outside the parallelogram to guarantee convexity and superlinearity outside such a region. The new Tonelli Hamiltonian is denoted by $H_{2,ext}$.\\
    Then, by Theorem $1$ in \cite{MCA}, every invariant Lagrangian for $H_{2ext}$ is a Lagrangian graph. Therefore, if $\mathcal{M}$ was a meander for $\tilde H$, it is a meander also for $\exp{\tilde H}$ and for $H_{2,ext}$, and we get a contradiction. 
    \end{proof}
We can now focus on the normal form domain, and assume, without loss of generality, that $c$ in the definition of $H_0$ is $c>0$. From Lemma \ref{fixedpoints}, we know that $\hat{H}$ admits at most two hyperbolic points, $(\hat{\varphi},\hat{I})$, having either $\hat{I}=0$, or $\hat{\varphi}=2k\pi$, $k\in\mathbb{Z}$. \\
\begin{proposition}
    Assume $x^\pm=(2k\pi,\pm I)$ are hyperbolic points of $\hat{H}$, with $|I|>2\delta^{1/13}$. Then $\mathcal{H}$ does not admit $l$-wide meanders, with $l>\delta^{1/13}$.
\end{proposition} 
\begin{proof}
We first prove that if $\mathcal{H}$ admits a meander, it must stay close to the level set of a hyperbolic point.\\

On the vertical line $\{\hat{\varphi}=0\}$, for $\hat{I}\in[0,I)$, $\partial_{\hat I}\hat H<0$, which means that the energy $\hat{H}$ decreases. Consider the point $x_m:=(0,I_m)$, with $I_m\in(\delta^{1/13}/2,I-\delta^{1/13}/2)$ and the connected component $\Gamma_m$ of $\hat{H}(x_m)$ containing $x_m$. In particular, $\Gamma_m$ separates the hyperbolic $x^+$ from $\{\hat{I}=0\}$. We now aim to prove that $\|\nabla \hat H(x)\|>\delta$ on $\Gamma_m$. To do that, it is sufficient to find a contradiction to Lemma \ref{ledelta}. In particular, since $I_m>\delta^{1/10}$, we just need to prove that $d(\Gamma_m, x^+)>\delta^{1/4}$.\\
Notice that for $x$ in the ball $\|x-x^+\|\le\delta^{1/4}$, since $\|\nabla \hat H\|<1$, the energy $\hat{H}(x)$ satisfies 
\[|\hat{H}(x)-\hat{H}(x^+)|\le\delta^{1/4}.\]
By Taylor expansion,
\[\hat{H}(x_m)=\hat{H}(x^+)+\partial_{\hat{I}\hat{I}}^2\hat{H}(\bar x)\frac{(I-I_m)^2}{2}\]
for some $\bar x=(0,\bar I)$, with $\bar I\in [I_m,I]$.
Since $\partial_{\hat{I}\hat{I}}^2\hat{H}(0,\bar I)>K_3\bar I/2\ge K_3 I_m/2$, 
\[|\hat{H}(x_m)-\hat{H}(x^+)|\ge K_3 I_m(I-I_m)^2/4>\delta^{1/4}.\]
In particular, $\Gamma_m$ cannot cross the ball $\|x-x^+\|\le \delta^{1/4}$. This gives the contradiction to Lemma \ref{ledelta}, and implies that on $\Gamma_m$ the gradient $\|\nabla \hat{H}\|>\delta$. By Proposition \ref{notcross}, meanders cannot cross $F_{E}(\Gamma_m\times\mathbb{T})$. \\
Applying the analogous argument for $x_M:=(0,I_M)$ with $I_M-I>\delta^{1/13}/2$, and the connected component $\Gamma_M\ni x_M$ of $\hat{H}(x_M)$, we get that meanders cannot cross $F_{E}(\Gamma_M\times\mathbb{T})$.\\
Consider a point $x=(\hat{\varphi},\hat{I})$ such that $|\hat{I}|>\delta^{1/10}$ and separated from $x^\pm$ by some $\Gamma_m$ or $\Gamma_M$. Then the corresponding $\Gamma_x$ is also separated from $x^\pm$ and their $\delta^{1/4}$-neighbourhood by the same connected component. Combining Lemma \ref{ledelta} and Proposition \ref{notcross}, this shows that meanders cannot cross $F_{E}(\Gamma_x\times\mathbb{T})$. Then, given a point $x$ on a meander $\hat{\mathcal{M}}$ that is separated from both $x^\pm$ and their $\delta^{1/4}$-neighbourhood by $\Gamma_m$ or $\Gamma_M$, $d(x,\{\hat{I}=0\})\le \delta^{1/10}$. Therefore, $\mathcal{M}$ cannot be an $l$-wide meander, with $l>\delta^{1/13}$. \\

Suppose now to have a $l$-wide meander $\hat{\mathcal{M}}$ for $\mathcal{H}$, with $l>\delta^{1/13}$, such that for every $\hat{\mathcal{M}}\subset\{\hat{I}>\delta^{1/10}\}$. By the same argument as in Proposition \ref{MC}, since $\partial^2_{\hat{I}\hat{I}}\hat{H}>K_3\delta^{1/10}/2$, we get convexity and superlinearity for a suitable extension of $\mathcal{H}$. Therefore, $\hat{\mathcal{M}}$ must be a Lagrangian graph. From the same argument as in the proof of Proposition \ref{notcross}, we get a contradiction to the existence of an $l$-wide meander.
 \end{proof}
This proves that the only case in which $\mathcal{H}$ can admit $l$-wide meanders, with $l>\delta^{1/13}$, is for $\hat{H}$ having non-elliptic critical points $(\hat \varphi_j,\hat I_j)$ , such that $|\hat I_j|<2\delta^{1/13}$, for $j=1,2$. In such a case, we define the region 
\begin{equation}\label{region}
\mathcal{D}:=\bigcup_{|E|\le\delta^{1/13}}\hat{H}^{-1}(E).
\end{equation}
\begin{lemma}\label{greenred}
Suppose that $(\varphi^+,I^+)$ is an hyperbolic point for $\hat{H}$, with $0<I^+<2\delta^{1/13}$. Then, given the positive vertical line $V_{\bar \varphi}:=\{(\bar \varphi,\hat{I}),\hat{I}\in\mathbb{R}_{>0}\}$, with $|\varphi^+-\bar\varphi|>\varepsilon_1^{|k_1|/3}\varepsilon_2^{|k_2|/3} $,
\begin{itemize}
    \item[$(a)$] if $\partial_{\hat{I}}\hat{H}(\bar\varphi,0)>0$, $V_{\bar \varphi}\cap\mathcal{D}$ consists of one segment $S^+$ of length at most $\delta^{1/14}$, containing $(\bar\varphi,0)$;
    \item[$(b)$] if $\partial_{\hat{I}}\hat{H}(\bar\varphi,0)<0$, $V_{\bar \varphi}\cap\mathcal{D}$ consists of two segments $S^-_1,S^-_2$ of lengths at most $\delta^{1/14}$, with $(\bar\varphi,0)\in S_1^-$. 
\end{itemize}
Moreover, on $S^+$ and on $S^-_2$,  $\partial_{\hat{I}}\hat{H}>\varepsilon_1^{3|k_1|}\varepsilon_2^{3|k_2|}$, while on $S^-_1$, $\partial_{\hat{I}}\hat{H}<-\varepsilon_1^{3|k_1|}\varepsilon_2^{3|k_2|}$.
\end{lemma}
\begin{proof}
     Notice that, on the vertical line $V_{\bar \varphi}$, $\hat{H}\mid_{V_{\bar \varphi}}$ is a convex function in $\hat{I}$ with $\hat{H}(\bar\varphi,0)=0$. Since $\partial_{\hat{I}}\hat{H}(\varphi^+,I^+)=0$ and $\partial_{\hat{I}}\hat{H}$ is monotone in $\hat{\varphi}$, the derivative $|\partial_{\hat{I}}\hat{H}(\bar\varphi,0)|>\varepsilon_1^{2|k_1|}\varepsilon_2^{2|k_2|}$. \\
     
     \textit{Case a.} If $\partial_{\hat{I}}\hat{H}(\bar\varphi,0)>\varepsilon_1^{2|k_1|}\varepsilon_2^{2|k_2|}$, then for $\hat{I}>0$, $\hat{H}(\bar\varphi, \hat I)>\varepsilon_1^{2|k_1|}\varepsilon_2^{2|k_2|}\hat{I}$ and $\hat{H}\mid_{V_{\bar\varphi}}$ is monotone in $\hat{I}$. Monotonicity ensures that the intersection  $V_{\bar \varphi}\cap\mathcal{D}$ consists only of one segment $S^+$ containing $(\bar\varphi,0)$. The length of $S^+$ is such that 
     \[\varepsilon_1^{2|k_1|}\varepsilon_2^{2|k_2|}\hat{I}<\hat{H}(\bar\varphi,\hat I)\le\delta^{1/13},\]
     and therefore, on $S^+$, $\hat I\le\delta^{1/14}$.\\

     \textit{Case b.}  If $\partial_{\hat{I}}\hat{H}(\bar\varphi,0)<-\varepsilon_1^{2|k_1|}\varepsilon_2^{2|k_2|}$, on $\hat{I}=\delta^{1/14}$, $\partial_{\hat{I}}\hat{H}(\bar\varphi,\delta^{1/14})<-\varepsilon_1^{2|k_1|}\varepsilon_2^{2|k_2|}/2$. By convexity, for $0<\hat{I}<\delta^{1/14}$, the derivative $\partial_{\hat{I}}\hat{H}(\bar\varphi,\hat I)<-\varepsilon_1^{2|k_1|}\varepsilon_2^{2|k_2|}/2$. Therefore, analogously to case $a$, it follows that there exists a segment $S^-_1\subset V_{\bar \varphi}\cap\mathcal{D}$ such that $(\bar\varphi,0)\in S^-_1$ and its length is bounded by $\delta^{1/14}$. The strict convexity of $\hat H$ in $\hat{I}$ on $ V_{\bar \varphi}$, ensures that if another segment $S^-_2\subset (V_{\bar \varphi}\cap\mathcal{D})\setminus S^-_1$, $S^-_2$ is unique.\\ 
     Let $I_m$ be the minimum point of $\hat{H}(\bar\varphi, \hat{I})$. Since $\partial_{\hat{I}}\hat{H}(\bar\varphi,0)<-\varepsilon_1^{2|k_1|}\varepsilon_2^{2|k_2|}$, $I_m>\varepsilon_1^{3|k_1|}\varepsilon_2^{3|k_2|}$ and $\hat{H}(\bar\varphi,I_m)<-\varepsilon_1^{6|k_1|}\varepsilon_2^{6|k_2|}$.
     Consider the point $(\bar\varphi,\bar I)$ with $\bar I=I_m+\varepsilon_1^{6|k_1|} \varepsilon_2^{6|k_2|}$. For such a point, the value $\hat{H}(\bar\varphi,\bar I)\le-\delta^{1/14}$ and $\partial_{\hat{I}}\hat{H}(\bar\varphi,\bar I)=(\bar I-I_m)\partial^2_{\hat{I}\hat I}\hat{H}(\bar\varphi,I)$ for some $I\in(I_m,\bar I)$. Since the second derivative \[\partial^2_{\hat{I}\hat I}\hat{H}(\bar\varphi,I)\ge K_3 I/2\ge K_3 I_m/2\ge \varepsilon_1^{3|k_1|}\varepsilon_2^{3|k_2|},\] 
    $\partial_{\hat I}\hat{H}(\bar\varphi,\bar I)\ge\varepsilon_1^{9|k_1|}\varepsilon_2^{9|k_2|}$. Then there exists a segment $S^-_2\subset (V_{\bar \varphi}\cap\mathcal{D})\setminus S^-_1$, whose length is bounded by 
    \[\frac{2\delta^{1/13}}{\partial_{\hat I}\hat{H}(\bar\varphi,\bar I)}\le\delta^{1/14}.\]
    \end{proof}
\begin{proposition}\label{2segments}
    Assume that only case $(a)$ in Lemma \ref{greenred} happens. Then $l$-wide meanders, with $l>\delta^{1/15}$, cannot appear. 
\end{proposition}
\begin{proof}
If only case $(a)$ in Lemma \ref{greenred} happens, for every $\bar\varphi$ such that $|\varphi^+-\bar\varphi|>\varepsilon_1^{|k_1|/3}\varepsilon_2^{|k_2|/3}$, $V_{\bar \varphi}\cap\mathcal{D}$ consists of one segment $S^+$ of length at most $\delta^{1/14}$, containing $(\bar\varphi,0)$. Therefore, if a $l$-wide meander with $l>\delta^{1/15}$ appears, the corresponding three intersections cylinder $\mathcal{C}_{(\hat \varphi,\hat t)}(\rho)$, is such that $\rho\le \varepsilon_1^{|k_1|/3}\varepsilon_2^{|k_2|/3}$. This contradicts the definition of $l$-wide meander, since $\varepsilon:=r\ge \varepsilon_1^{|k_1|/3}\varepsilon_2^{|k_2|/3}$.
\end{proof}
This proposition shows that if a $l$-wide meander, with $l>\delta^{1/15}$ appears, there exists $\bar \varphi$ satisfying the hypotheses of case $(b)$ in Lemma \ref{greenred}. Moreover, for some of these $\bar\varphi\in\mathbb{T}$, the cylinder $\mathcal{C}_{(\hat \varphi,\hat t)}(r^2)$ contains the corresponding $S_1^-$ and $S_2^-$.
\begin{corollary}
    If $\hat{\mathcal{M}}$ is a $l$-wide meander for $H$ with $l>\delta^{1/15}$, then, given $\Gamma_0:=\{(\hat{\varphi},0):\hat{\varphi}\in\mathbb{T}\}$, $\hat{\mathcal{M}}\cap F_E(\Gamma_0\times\mathbb{T})\ne\emptyset$.
\end{corollary}
\begin{proof}
    Suppose by contradiction $\hat{\mathcal{M}}\cap F_E(\Gamma_0\times\mathbb{T})=\emptyset$. By Proposition \ref{2segments}, there exists $\bar \varphi\in\mathbb{T}$ such that the cylinder $\mathcal{C}_{(\hat \varphi,\hat t)}(r^2)$ contains the corresponding segments $S^-_1$ and $S^-_2$. Moreover, without loss of generality, we can assume that two of the three intersection points for $\hat\varphi=\bar\varphi$ belong to $S_1^-$. Since the length of this segment is shorter than $\delta^{1/14}$, this contradicts the definition of $l$-wide meander. 
\end{proof}
\subsection{Obstruction to the existence of wide meanders.} Let us now denote the involution $J$ in slow fast action angle coordinates by $\hat J$. We recall that this involution ensures that if $\hat{\mathcal{M}}$ is a meander for $\mathcal{H}$, $\hat J\hat{\mathcal{M}}$ is also a meander for $\mathcal{H}$. Without loss of generality, we can assume $\hat{\mathcal{M}}\subset\mathcal{H}^{-1}(0)$. Then, also $\hat J\hat{\mathcal{M}}\subset\mathcal{H}^{-1}(0)$. In particular,
\[(\hat
\varphi,\hat t;\hat I,\hat T)\in \hat{\mathcal{M}}\iff (\hat
\varphi,\pi+\hat t;-\hat I,-\hat T)\in \hat J\hat{\mathcal{M}}.\]
\begin{proposition}
    Suppose $\mathcal{M}$ is an $l$-wide meander for $\tilde{H}$, with $l>\delta^{1/15}$ and $\hat{\mathcal{M}}\subset\mathcal{H}^{-1}(0)$. Then $\hat{\mathcal{M}}= \hat J \hat{\mathcal{M}}$.
\end{proposition}
\begin{proof}
In order to prove that $\hat{\mathcal{M}}=\hat J\hat{\mathcal{M}}$, it suffices to show that  $\hat{\mathcal{M}}\cap\hat J\hat{\mathcal{M}}\ne \emptyset$.\\

Let us first notice that both $\hat{\mathcal{M}}$ and $\hat J\hat{\mathcal{M}}$ are $2$-dimensional surfaces, belonging to the $3$-dimensional energy level $\mathcal{H}^{-1}(0)$. Considering $T_0(\hat{\varphi},\hat{t};\hat{I})$ the solution of
\[\mathcal{H}(\hat{\varphi},\hat{t};\hat{I},T_0(\hat{\varphi},\hat{t};\hat{I}))=0,\]
the points in $\hat{\mathcal{M}}$ and $\hat J\hat{\mathcal{M}}$ will be, respectively, of the form 
\[ (\hat{\varphi},\hat{t};\hat{I},T_0(\hat{\varphi},\hat{t};\hat{I}))\in\hat{\mathcal{M}} \qquad \iff \qquad (\hat{\varphi},\hat{t}+\pi;-\hat{I},T_0(\hat{\varphi},\hat{t}+\pi;-\hat{I}))\in \hat J\hat{\mathcal{M}}.\] 
Given $\hat{\mathcal{M}}$, let $\mathcal{C}_{(\hat\varphi_0,\hat t_0)}(r^2)$ be its three intersections cylinder. Fixing a value of $\hat{t}=\hat t_0$, we now work on the surface \[\pi_0:=\mathcal{H}^{-1}(0)\cap \{\hat{t}=\hat t_0\}\ni(\hat{\varphi}, \hat{t}_0;\hat{I}, T_0(\hat{\varphi},\hat{t}_0,\hat{I})).\] 
The intersection $\pi_0\cap\hat{\mathcal{M}}$ consists of curves. In fact, this is the intersection of the $2$-dimensional manifold $\hat{\mathcal{M}}$ with the $3$-dimensional one, $\{\hat{t}=\hat t_0\}$. Since the normal to $\{\hat{t}=\hat t_0\}$ is not normal to the meander $\hat{\mathcal{M}}$, the intersection is transverse. This happens because $\hat{t}$ is the fast angle for $\mathcal{H}$. \\
Assume now that some of the curves $\Gamma_c$ in $\pi_0\cap\hat{\mathcal{M}}$ are contractible. Since the return map, from $t_0$ to $t_0+2\pi$, is continuous, contractible connected components must be mapped into contractible connected components. Since the dynamics on the meander is minimal, the orbits are dense, and therefore they visit each connected component. The same argument applies in the case where $\pi_0\cap\hat{\mathcal{M}}$ consists of multiple non-contractible curves which are all invariant under the return map. If a non-contractible curve is not invariant, this contradicts the exactness of the return map. Then $\pi_0\cap\hat{\mathcal{M}}$ is a non-contractible curve, separating $\pi_0$ in two connected components, $\mathcal{V}^\pm(\hat{\mathcal{M}})$. 

Consider $\bar\varphi\in\mathbb{T}$ such that $(\bar\varphi,\hat{t}_0)\in\mathcal{C}_{(\hat\varphi_0,\hat t_0)}(r^2)$, and that the corresponding segments $S_1^-,S_2^-$ exist and belong to the cylinder. Then the points between  $S_1^-$ and $S_2^-$, belong to $\mathcal{V}^-(\hat{\mathcal{M}})$. Therefore, for all $\hat\varphi\in \mathbb{T}$ for which $S_1^-$ and $S_2^-$ exist, the region between these two segments is contained in $\mathcal{V}^-(\hat{\mathcal{M}})$. We refer to the union over $\hat\varphi$ of such regions as the \emph{upper pocket}. Analogously, we can define the \emph{lower pocket}, for $\hat{I}<0$. Given $\bar{\varphi}\in\mathbb{T}$ for which $S_1^-,S_2^-$ exist and belong to the cylinder, as in the proof of Lemma \ref{greenred}, there exists $I_m>0$ in between $S_1^-$ and $S_2^-$ such that $\hat{H}(\bar\varphi,I_m)<-\varepsilon_1^{6|k_1|}\varepsilon_2^{6|k_2|}$. Since $\mathcal{H}-\hat{H}=R$ is exponentially small in $\varepsilon_1,\varepsilon_2$, $\hat{H}$ is almost preserved by the flow of $\mathcal{H}$. Therefore, the point $p=(\bar\varphi,t_0,I_m,T_0(\bar\varphi,t_0,I_m))$ and its evolution $\Phi^\tau(p)$, for $|\tau|<(\varepsilon_1\varepsilon_2)^{-1}$, remains in the same connected component of $F_0(\mathcal{D}^c\times\mathbb{T})$. Therefore, for $\hat t=\hat t_0+\pi$, the points between $S_1^-$ and $S_2^-$ are still in $\mathcal{V}^-(\hat{\mathcal{M}})$.\\
We denote the connected components of $\mathcal{D}^c$, $U,L, D_U$ and $D_L$ such that given $P=(\varphi_P,I_P)$:
\begin{itemize}
    \item[$(i)$] if $I_P>>1$, $P\in U$;
    \item[$(ii)$] if $I_P<<-1$, $P\in L$;
    \item[$(iii)$] if $I_P>0$ and between some $S^-_1$ and $S^-_2$, $P\in D_U$;
    \item[$(iv)$] if $I_P<0$ and between $S^-_1$ and $S^-_2$ for some negative line $V_{\bar\varphi}$, $P\in D_L$.
\end{itemize}
Since the $D_U$ is contained in $\mathcal{V}^-(\hat{\mathcal{M}})$, we can consider a path $\gamma_+$ in $\mathcal{V}_{t_0}^-(\hat{\mathcal{M}})$ connecting $P\in D_U$ to a point $Q\in\partial L$. A symmetric path $\gamma_-$ in $\mathcal{V}^+_{t_0+\pi}(\hat J\hat{\mathcal{M}})$ connects $(\varphi_P,-I_P)\in D_L$ to a point $(\varphi_Q,-I_Q)\in\partial U$. Assume that these two paths cross each other at an odd number of points. Considering the flow evolution $\Phi^\pi(F_0(\gamma_+\times\{\hat t_0\}))\subset\mathcal{V}^-_{\hat t_0+\pi}(\hat{\mathcal{M}})$ and it is homotopic to $F_0(\gamma_+\times\{\hat t_0\})$ in $\mathcal{D}$. Therefore 
\[\Phi^\pi(F_0(\gamma_+\times\{\hat t_0\}))\cap F_0(\gamma_-\times\{\hat t_0+\pi\})\ne\emptyset.\] 
This shows that $\mathcal{V}^+(\hat J\hat{\mathcal{M}})\cap\mathcal{V}^-(\hat{\mathcal{M}})\ne\emptyset$, so $\hat J\hat{\mathcal{M}}$ cannot be above $\hat{\mathcal{M}}$.
By the symmetric argument, $\hat J\hat{\mathcal{M}}$ cannot be below $\hat{\mathcal{M}}$. Therefore, they must cross, and this implies $\hat J\hat{\mathcal{M}}=\hat{\mathcal{M}}$.
\end{proof}
In order to conclude the proof of Theorem \ref{even}, it is sufficient to show the following corollary. 
\begin{corollary}
     Suppose $\mathcal{M}$ is an $l$-wide meander for $\tilde{H}$, with $l>\delta^{1/15}$ and $\hat{\mathcal{M}}\subset\mathcal{H}^{-1}(0)$. Then $\hat J\hat{\mathcal{M}}\ne\hat{\mathcal{M}}$.
\end{corollary}
\begin{proof}
    Since $\mathcal{V}^+(\hat J\hat{\mathcal{M}})\cap\mathcal{V}^-(\hat{\mathcal{M}})\ne\emptyset$, if by contradiction $\hat J\hat{\mathcal{M}}=\hat{\mathcal{M}}$, then $\mathcal{V}^+(\hat{\mathcal{M}})=\mathcal{V}^+(J\hat{\mathcal{M}})$, implying $\mathcal{V}^+(\hat{\mathcal{M}})\cap\mathcal{V}^-(\hat{\mathcal{M}})\ne\emptyset$. Since a meander separates the phase space, we get a contradiction.
\end{proof}

\end{document}